\documentclass[11pt, reqno]{amsart}
\usepackage[a4paper,margin=30mm]{geometry}
\usepackage{amsmath,amssymb,amsthm,mathtools,enumitem}
\usepackage[T1]{fontenc}
\usepackage{lmodern}
\usepackage[colorlinks=true,linkcolor=blue,citecolor=blue,urlcolor=blue]{hyperref} 
\newtheorem{theorem}{Theorem}[section]
\newtheorem{proposition}[theorem]{Proposition}
\newtheorem{lemma}[theorem]{Lemma}
\newtheorem{corollary}[theorem]{Corollary}
\theoremstyle{definition}

\theoremstyle{remark}
\newtheorem{remark}[theorem]{Remark}

\newcommand{\norm}[1]{\left\lVert#1\right\rVert} 
\newcommand{\M}{\mathcal M}
\newcommand{\A}{\mathcal A}
\newcommand{\U}{\mathcal U}
\newcommand{\C}{\mathbb C}

\newcommand{\cM}{{\mathcal M}}

\newcommand{\cA}{{\mathcal A}}

\DeclareMathOperator{\Tr}{Tr}
\DeclareMathOperator{\dist}{dist} 
\title[Derivations into Haagerup and weak $L_p$-spaces]{Derivations with values into Haagerup $L_p$-spaces and noncommutative weak $L_p$-spaces, $0<p<\infty$}
\author[Y. Gao]{Yi Gao} 
     \address{Institute for  Advanced Study in  Mathematics, Harbin Institute of Technology, Harbin, 150001, China}  \email{{\color{blue}yi.gao@stu.hit.edu.cn}}
\author[J. Huang]{Jinghao Huang}\thanks{Jinghao Huang was supported by the NNSF of China  (No.12031004, 12301160, 12471134 and 12671159).}
    \address{Institute for  Advanced Study in  Mathematics, Harbin Institute of Technology, Harbin, 150001, China}
\email{{\color{blue}jinghao.huang@hit.edu.cn}}   
    \author[R. Xu]{Ran Xu}
     \address{Institute for  Advanced Study in  Mathematics, Harbin Institute of Technology, Harbin, 150001, China}   \email{{\color{blue}xxurann@stu.hit.edu.cn}}
\author[Y. Zhu]{Yunpeng Zhu}
\address{Institute for  Advanced Study in  Mathematics, Harbin Institute of Technology, Harbin, 150001, China}  
 \email{{\color{blue}24s012030@stu.hit.edu.cn}}

\begin{document}
	\begin{abstract}
		For $0<p<1$, we prove that every derivation from a
		$C^*$-subalgebra of an arbitrary von Neumann algebra $\M$
		into its Haagerup space $L_p^H(\M)$ is inner. We also prove innerness for noncommutative
		symmetric spaces obtained by real interpolation from symmetric
		quasi-Banach spaces satisfying lower $q_j$-estimates,
		$0<q_j<\infty$, $j=0,1$. 
        In particular, any derivation from a $C^*$-subalgebra into noncommutative Lorentz spaces $L_{p,s}(\M,\tau)$, $0<p<\infty$, $0<s\leq\infty$, is inner.
  %       This includes all Lorentz spaces
		% $L_{p,s}(\M,\tau)$, $0<p<\infty$, $0<s\leq\infty$, and in
		% particular noncommutative weak $L_p$, including weak $L_1$.
		The tracial $L_p$-result for $0<p<1$ answers a question in
		\cite{HuangSukochev2024}.
	\end{abstract}
	\maketitle
	
	\section{Introduction}\label{sec:introduction}
	Let \(\M\) be a von Neumann algebra (not necessarily
	semifinite) on a Hilbert space $H$,  let \(\A\subseteq\M\) be a \(C^*\)-subalgebra 
	and let \(X\) be an
	\(\A\)-bimodule. 
	A {\it derivation} $\delta:\A\to X$ is a complex-linear map
	satisfying the Leibniz rule, i.e.,  $\delta(ab)=\delta(a)b+a\delta(b)$ for all
	\(a,b\in\A\). 
	It is clear that each element  $k\in X$ defines a derivation $\delta_k$ from $\A$ into $X$ by 
	\[
	\delta_k(a):=[k,a]=ka-ak, \quad a\in\A.
	\]
	A derivation $\delta:\A\to X$ is {\it inner} if $\delta=\delta_k$
	for some $k\in X$. 
	The question of  {\it whether every derivation from \(\A\) into
		\(X\) is necessarily inner}  has attracted
	considerable attention in operator algebra theory.

	For an arbitrary von Neumann algebra $\M$, the Haagerup spaces
	$L_p^H(\M)$, $0<p<\infty$, are natural $\M$-bimodules.
    % under left
	% and right multiplication.
	Johnson  proved that every bounded
	derivation from a $C^*$-algebra into a reflexive Banach bimodule
	is inner \cite[Theorem~3.4]{Johnson1972}. 
    For $1\le p<\infty$, Hoover \cite{Hoover1977} proved that every
derivation from a $C^*$-subalgebra $\A\subseteq B(H)$ into  the
Schatten $p$-class 
$S_p(H)$ is inner. 
Applying Hoover's innerness
theorem \cite{Hoover1977} to the derivations $a\mapsto[T,a]$, 
% Hoover's innerness
% theorem \cite{Hoover1977} gives, 
we obtain that
for every $C^*$-subalgebra
$\A\subseteq B(H)$ and every $1\le p<\infty$,
\[
\{T\in B(H):[T,a]\in S_p(H)\text{ for every }a\in\A\}
=\A'+S_p(H).
\]

In the semifinite setting, Kaftal and Weiss 
proved that every derivation from an abelian or properly
infinite von Neumann subalgebra $\A\subseteq\M$ into
$L_p(\M,\tau)\cap\M$ is inner for $1\le p<\infty$ \cite{KaftalWeiss1985}.
Ber, Huang, Levitina, and Sukochev
\cite[Theorem~3.5]{BerHuangLevitinaSukochev2017} allowed
$\A$ to be an arbitrary $C^*$-subalgebra of $\M$ and replaced
$L_p(\M,\tau)\cap\M$ by $E(\M,\tau)\cap\M$, where $E$ is a
fully symmetric Banach function space with the Fatou property
and order continuous norm.
 %    Since $L_p^H(\M)$ is reflexive for $1<p<\infty$,
	% this theorem applies to derivations into $L_p^H(\M)$ without
	% any semifiniteness assumption on $\M$.
	% At $p=1$, the canonical identification $L_1^H(\M)\cong\M_*$
	% allows one to apply the theorem of Bader, Gelander, and Monod
	%   on derivations into
	% von Neumann algebra preduals \cite[Corollary~C]{BaderGelanderMonod2012}.
	% Together with Ringrose's automatic continuity theorem
	% \cite[Theorem~2]{Ringrose1972}, these results give innerness for derivations into $L_p^H(\M)$
	% for every $1\le p<\infty$.
	
	For a symmetric function space $E\subseteq S_0(0,\infty)$,
	Huang and Sukochev 
	proved that every derivation from $\A$ into $ E(\M,\tau)$ is inner for all
	semifinite $(\M,\tau)$ and all $C^*$-subalgebras
	$\A\subseteq\M$ if and only if $E$ has the Levi property \cite[Corollary~7]{HuangSukochev2023}. 
    % where $\mathcal M$ is a semifinite vonNeumann algebra equipped with a faithful normal semifinite trace $\tau$ and $\mathcal A\subset \mathcal{M}$ is a $C^*$-subalgebra.
	However, these Banach space results do not directly apply to
	nonlocally convex target spaces. In particular, they do not
	settle innerness for Haagerup $L_p$-spaces with $0<p<1$ or
	for general symmetric quasi-Banach spaces.
	
	% Noncommutative weak $L_p$-spaces are important in noncommutative
	% geometry. Weak Schatten ideals express summability conditions for
	% spectral triples and occur in quantized calculus
	% \cite[Chapter~IV]{Connes1994}. The weak trace-class ideal
	% $L_{1,\infty}$ is particularly significant: singular traces on $L_{1,\infty}$ provide noncommutative integrals and enter Connes' trace
	% theorem \cite{SemenovSukochevUsachevZanin2015}.

Recently, used the reflexivity of $L_p(\mathcal{M},\tau)$ for $1<p<\infty$
to show that every derivation $\delta\colon\mathcal{A}\to L_p(\mathcal{M},\tau)$
from a unital $C^*$-subalgebra $\mathcal{A}\subseteq\mathcal{M}$
is implemented by an operator $S\in L_p(\mathcal{M},\tau)$ with
$\|S\|_p\leq\|\delta\|_{\mathcal{A}\to L_p(\mathcal{M},\tau)}$ and asked the corresponding question \cite{HuangSukochev2024}:
    \begin{quote}
        It is an open question whether derivations from a $C^*$-/von Neumann
subalgebra $A$ into $L_p (\cM, \tau)$ is inner when $0 < p < 1$.
    \end{quote}
	
	\subsection{Main results}\label{sec:main-results}
	
	% Definitions and notation are fixed in Section~\ref{sec:preliminaries}.
	
	% Our first theorem concerns real interpolation spaces of
	% noncommutative symmetric quasi-Banach spaces. 

		For an interpolation couple $(E_0,E_1)$ of symmetric quasi-Banach
	function spaces, $t>0$ and 
	$f\in E_0+E_1$, the {\it $K$-functional} is given by 
	\begin{align}\label{eq:k-functional}
	K(t,f;E_0,E_1)
	=\inf_{\substack{f=f_0+f_1\\ f_0\in E_0,\ f_1\in E_1}}
	\bigl(\|f_0\|_{E_0}+t\|f_1\|_{E_1}\bigr).
	\end{align}
    When no confusion arises, we write $K(t,f)$ for
$K(t,f;E_0,E_1)$.
	For $0<\theta<1$ and $0<s\le\infty$, the real interpolation
	space $(E_0,E_1)_{\theta,s}$ consists of all $f\in E_0+E_1$
	such that
	\begin{align}\label{definterplodef}
	\|f\|_{(E_0,E_1)_{\theta,s}}
	:=
    \begin{cases}
        \left(\int_0^\infty (t^{-\theta}K(t;f))^s\frac{dt}{t}\right)^{\frac 1s},  & 0<s<\infty;\\
        \sup_{t>0} t^{-\theta}K(t;f), &s=\infty,
    \end{cases}
	% \left\|t\mapsto t^{-\theta}K(t,f;E_0,E_1)\right\|_
	% {L_s
	% 	\left(
	% 	(0,\infty),\frac{dt}{t}
	% 	\right)}<\infty;  
	\end{align}
	see e.g.,  \cite[Chapter~3]{BerghLofstrom1976}, \cite[Subsection~7.5]{DPS}.

	For nonnegative real numbers $x$ and $y$, we write
	$x\lesssim_{a,b}y$ if $x\le Cy$ for some constant $C>0$
	depending only on $a,b$.  

    The following theorem is the first main result of this paper.
	\begin{theorem}\label{thm:interpolation-innerness}
		For $j=0,1$, let $E_j$ be a symmetric quasi-Banach function space
		satisfying a lower $q_j$-estimate for some $0<q_j<\infty$.
		Let $E:=(E_0,E_1)_{\theta,s}$, where $0<\theta<1$ and $0<s\le\infty$. 
		Let $(\M,\tau)$ be a semifinite von Neumann algebra and let
		$\A\subseteq\M$ be a $C^*$-subalgebra. 
        Then, for any derivation $\delta:\A\to E(\M,\tau)$, there exists $S\in E(\M,\tau)$ such that
		\[
		\delta=\delta_S,\qquad
		\|S\|_{E(\M,\tau)} \lesssim_{E_0,E_1,\theta,s}  \|\delta\|_{\A\to E(\M,\tau)}.
		\] 
	\end{theorem}

	Taking $E_0=E_1$, the above result is applicable to any symmetric quasi-Banach space
	with a lower $q$-estimate for some $0<q<\infty$.
	% No order-continuity assumption is imposed on $E$.
	Note that the space $L_{p,\infty}(0,\infty)$, $0<p<\infty$, is not order continuous and
	hence, satisfies no lower $q$-estimate with $q<\infty$ by
	Lemma~\ref{lem:lower-q-reduction}.
	% Applying Theorem~\ref{thm:interpolation-innerness} to Lebesgue
	% endpoints gives the following Lorentz-space corollary.

    Applying Theorem \ref{thm:interpolation-innerness} to $E_0=L_{\frac p2}(\cM,\tau)$, $E_1=L_{2p}(\cM,\tau)$ and $\theta=\frac23$, we obtain the following important result.

	\begin{corollary}
	    Assume that $0<p<\infty$ and $0<s\le \infty$.
        Let $\cM$ be a semifinite von Neumann algebra equipped with a faithful normal semifinite trace $\tau$ and $\mathcal A\subset \mathcal{M}$ be a $C^*$-subalgebra.
        Then, any derivation $\delta:\cA\to L_{p,s}(\cM,\tau)$, there exists $S\in L_{p,s}(\M,\tau)$ such that
		\[
		\delta=\delta_S,\qquad
		\|S\|_{L_{p,s}(\M,\tau)} \lesssim_{p,s}  \|\delta\|_{\A\to L_{p,s}(\M,\tau)}.
		\] 
	\end{corollary}
	
 % Its $L_p$ case for $0<p<1$
 This
 gives an affirmative answer to the
	question posed by Huang and Sukochev \cite{HuangSukochev2024}
	of whether every derivation into $L_p(\M,\tau)$ is inner.

	We next consider Haagerup spaces associated with arbitrary
	von Neumann algebras. The following theorem establishes
	innerness in the range $0<p<1$.
	
	\begin{theorem}\label{thm:haagerup-innerness}
		Let $\M$ be a von Neumann algebra, let $\A\subseteq\M$ be a
		$C^*$-subalgebra, and let $0<p<1$.
		Then, any derivation $\delta:\A\to L_p^H(\M)$ is continuous and inner.
	\end{theorem}
	
	A combination of Theorem~\ref{thm:haagerup-innerness}, \cite[Corollary~C]{BaderGelanderMonod2012} and \cite[Theorem~3.4]{Johnson1972}
 %    the known
	% results
    % for $1\le p<\infty$ 
    yields the following corollary.
	
	\begin{corollary}\label{cor:haagerup-all-p}
		Let $\M$ be a von Neumann algebra, let $\A\subseteq\M$ be a
		$C^*$-subalgebra, and let $0<p<\infty$.
		Then, any derivation $\delta:\A\to L_p^H(\M)$ is continuous and inner.
	\end{corollary}
	
	\begin{proof}
        The case when $0<p<1$ follows from  Theorem~\ref{thm:haagerup-innerness}.
		For $p=1$, noting that $L_1^H(\M)\cong\M_*$ \cite[Proposition~1.5]{Haagerup1979},
        by \cite[Corollary~C]{BaderGelanderMonod2012} and \cite[Theorem~2]{Ringrose1972}, we obtain the desired result.
  %       use $L_1^H(\M)\cong\M_*$ and
		% \cite[Corollary~C]{BaderGelanderMonod2012}.
		For $1<p<\infty$, by \cite[Theorem 1.19]{Haagerup1979},
        $L_p^H(\M)$ is a reflexive Banach $\mathcal A$-bimodule.
        This together with \cite[Theorem~3.4]{Johnson1972} and \cite[Theorem~2]{Ringrose1972} completes the proof.
		% so innerness follows from
		% \cite[Theorem~3.4]{Johnson1972}.
		% Continuity in the Banach cases is automatic.
	\end{proof}
	
	% \subsection{Proof strategy}
 
	% {\color{blue}(hide)}
	% For Theorem~\ref{thm:haagerup-innerness}, we first obtain a
	% trace-compact measurable implementer in the continuous core.
	% A discrete correction and a suspension reduce the remaining
	% homogeneity condition to a continuous circle cocycle in a
	% Haagerup space. We construct a primitive for every such compact-group
	% cocycle using geometric barycenters and rational weights.
	% The resulting primitive is measurable and exactly homogeneous,
	% which gives membership in $L_p^H$.

 %    {\color{blue}(tidy up)}
	% The Levi property remains necessary for universal innerness.
	% The final section constructs a symmetric quasi-Banach space
	% with the Fatou property and a bounded outer derivation from a
	% commutative von Neumann subalgebra. Thus, in contrast to the
	% Banach case, the Levi property is not sufficient.
	\section{Preliminaries}\label{sec:preliminaries}

		We use $\mathbb N=\left\{1,2,\ldots\right\}$. 
	For vector spaces $X$ and $Y$, we write $X\cong Y$ if there exists
	a linear bijection from $X$ onto $Y$.
	For quasi-normed spaces $X$ and $Y$, we write $X\simeq Y$ if
	$X=Y$ as sets and there exist constants $c,C>0$ such that
	\[
	c\|x\|_X\le \|x\|_Y\le C\|x\|_X
	\qquad(x\in X).
	\]
	For nonnegative quantities $A,B$, write $A\asymp B$ if
	$cA\le B\le CA$ for some $c,C>0$.

	For a quasi-normed space $(X,\norm{\cdot}_X)$, a nonempty
	subset $Y\subseteq X$, and $x\in X$, set
	\begin{align}\label{defdistance}
	\dist_X(x,Y)=\inf_{y\in Y}\norm{x-y}_X.
\end{align}
	If $Y$ is a closed linear subspace of $X$, the quotient
	$X/Y$ is equipped with the quasi-norm
	\begin{equation}\label{defquotientnorm}
		\norm{x+Y}_{X/Y}=\dist_X(x,Y)
		\qquad(x\in X).
	\end{equation}
	This is a norm whenever $\norm{\cdot}_X$ is a norm.
	If $X$ is complete, then so is $X/Y$
 	\cite[p.~646]{KaltonRoberts1981}.

	\subsection{Measurable operators and symmetric spaces}
    Throughout, $(\M,\tau)$ denotes a von Neumann algebra with a faithful
	normal semifinite trace. We write $\mathbf1$ for its identity and
	$\norm{\cdot}_{\infty}$  for its operator norm. A $C^*$-subalgebra
	$\A\subseteq\M$ carries the operator norm
	inherited from $\M$ and need not be unital.	
	For a quasi-normed space $X$, write $B_X$ and $S_X$ for its closed
	unit ball and unit sphere. We write $\mathcal L(\A,X)$ for the space of all bounded linear maps from $\A$ to $X$. For a bounded linear map $T:\A\to X$,
\[
\|T\|_{\mathcal L(\A,X)}
=\|T\|_{\A\to X}
=\sup\limits_{a\in B_\A}\|T(a)\|_X
.
\]  When $X$ is a quasi-normed space of operators or measurable functions,
we write $X_+$ for its positive cone and $X_{\rm sa}$ for its
selfadjoint part.

	A closed and densely defined linear  operator $x$ is affiliated with $\M$
	if $x$ commutes with all unitaries in the commutant
	$\M'=\left\{a\in B(H):ab=ba\text{ for all }b\in\M\right\}$ of $\M$. 
Such an operator is   said to be {\it $\tau$-measurable},  if
$\tau(e ^{|x|}(s,\infty))<\infty$ for sufficiently large $s$, where $e ^{|x|}(\cdot)$ denotes  the {\it spectral measure} of $|x|$.
Denote by 	$S(\mathcal{M},\tau)$  the $^*$-algebra of all $\tau$-measurable operators \cite{LSZ,DPS}.

 For $x\in S(\M,\tau)$, we write
 \[
 \Re x=\frac{x+x^*}{2},\qquad
 \Im x=\frac{x-x^*}{2i}.
 \]
 For a net $(x_\alpha)$ in $S(\M,\tau)_{\rm sa}$, we write
 $x_\alpha\uparrow x$ if $(x_\alpha)$ is increasing and
 $\sup_\alpha x_\alpha=x$. Similarly, we write $x_\alpha\downarrow 0$
 if $(x_\alpha)$ is decreasing and $\inf_\alpha x_\alpha=0$.

	For $x\in S(\M,\tau)$, the \emph{spectral distribution function}
of $|x|$ and the \emph{singular value function}
$\mu(x)=\mu(\cdot;x)$ are given by
\[
\begin{aligned}
d(s;|x|) = \tau\bigl(e^{|x|}(s,\infty)\bigr), \quad 
\mu(t;x) = \inf\{s\ge 0 : d(s;|x|)\le t\}, && s,t\ge 0.
\end{aligned}
\]
For $x\in S(\M,\tau)_+$, the extended trace satisfies
\cite[Proposition~3.3.3]{DPS}
\[
\tau(x)=\int_0^\infty \mu(t;x)\,dt.
\] 
	We use
	$$ S_0(\M,\tau):=\left\{ x\in S(\M,\tau):  \lim\limits_{t\to \infty}\mu(t;x)=0
	\right\}$$ 
	for the set of {\it $\tau$-compact operators}  and $C_0(\M,\tau)=S_0(\M,\tau)\cap\M$.
	Equivalently, $x\in S_0(\M,\tau)$ if $d(s;|x|)<\infty$ for every $s>0$.

For all $x, y\in S(\mathcal{M}, \tau)$,  $x$ is said to be {\it submajorized} by $y$ (in the sense of Hardy, Littlewood and P\'olya) and written  
$x\prec\prec y$  if
$$\int_{0}^s \mu(t;x)dt\le \int_{0}^s \mu(t;y)dt$$ for all  $s>0$. In particular, $x\prec\prec y$ is   
equivalent to $\mu(x)\prec \prec \mu(y)$ \cite[Section 3.3]{LSZ}.

	Let $I=(0,a)$ with $0<a\le\infty$, and let $\Sigma$ and $m$ denote
the Lebesgue $\sigma$-algebra and Lebesgue measure on $I$.
Write $L(I)$ for the space of complex-valued measurable functions
on $I$, identified up to equality almost everywhere, and $1_A$ for
the indicator of $A\in\Sigma$. 
For $0<p<\infty$, let $L_p(I)$ denote  the space of all $p$-integrable complex-valued  
	$\Sigma$-measurable functions on $I
	$  
	and by  $L_{\infty}(I)
	$  
	the space
	of all $m$-essentially bounded complex-valued  $\Sigma$-measurable functions on $I
	$, 
	equipped with the usual norms
	$$\norm{f}_{L_p}=\left( \int_{I} |f|^{p} dm \right)^{\frac{1}{p}}, \quad 0 <p<\infty, \quad   \norm{f}_{L_{\infty}}= \operatorname*{ess\,sup}_{t\in I}|f(t)|.   
	$$

	We identify $L_\infty(I)$ with the abelian von Neumann algebra of
multiplication operators on $L_2(I)$. Its canonical faithful normal
semifinite trace $\tau$ is given by
\[
   \tau(f)=\int_I f\,dm, \qquad f\in L_\infty(I)_+.
\]
	The algebra of all \( \tau \)-measurable operators affiliated with \(L_\infty (I) \) can be identified with the   linear subspace \( S(I) \)  of \( L(I) \) consisting of all complex-valued measurable  functions \( f \) for which there exists some \( s > 0 \) such that
	$
	m(\{ t \in I : |f(t)| > s \}) < \infty
	$~\cite{LSZ, LindenstraussTzafriri1979}.

	\subsection{Construction of symmetric operator spaces}  
    A quasi-normed space $E\subseteq S(I)$ is \emph{solid} if $g\in E$, $f\in S(I)$ and
$|f|\le |g|$ imply $f\in E$ and $\|f\|_E\le\|g\|_E$.
For either ambient space $S=S(I)$ or $S=S(\M,\tau)$, the symmetry
condition on a quasi-Banach space $X\subseteq S$ is
\[
x\in S,\quad y\in X,\quad \mu(x)\le\mu(y)
\quad\Longrightarrow\quad x\in X,\quad\|x\|_X\le\|y\|_X.
\]
A \emph{symmetric quasi-Banach function space} is a complete quasi-normed
ideal in $S(I)$ satisfying the symmetry
condition  and containing indicators
of finite-measure sets. A \emph{symmetric quasi-Banach operator space}
is a quasi-Banach subspace of $S(\M,\tau)$ satisfying the same condition.
When the quasi-norm is a norm, we call these \emph{symmetric function spaces}
and \emph{symmetric operator spaces}, respectively.

In either setting, a symmetric Banach space $X$ is \emph{strongly symmetric}
if $\|x\|_X\le\|y\|_X$ whenever $x,y\in X$ and $x\prec\prec y$.
\emph{Full symmetry} requires that for every $y\in X$ and $x\in S$,
$x\prec\prec y$ implies both $x\in X$ and $\|x\|_X\le\|y\|_X$.

	Each symmetric quasi-Banach function space $E$ on $(0,\tau(\mathbf1))$
induces a symmetric quasi-Banach operator space \cite{LSZ} by
\begin{align*}
  E(\M,\tau)&:=\{x\in S(\M,\tau):\mu(x)\in E\},&
  \|x\|_{E(\M,\tau)}&:=\|\mu(x)\|_E.
	\end{align*} 
	For $0<p\le\infty$, taking $E=L_p(0,\tau(\mathbf1))$ gives the
noncommutative $L_p$-space $L_p(\M,\tau)$, with $L_\infty(\M,\tau)=\M$ \cite[Remark 3.4.15]{DPS}.  When $\M=B(H)$ and $\tau=\Tr$ is the usual trace,
$L_p(B(H),\Tr)$ coincides with the Schatten class $S_p(H)$
for $0<p<\infty$.

For $0<p<\infty$ and $0<s\le\infty$, the {\it   Lorentz space} 
$L_{p,s}(0,\infty)$ consists of all $f\in S(0,\infty)$ for which
\[
\|f\|_{L_{p,s}}
:=\bigl\|t\mapsto t^{1/p}\mu(t;f)\bigr\|_{L_s((0,\infty),dt/t)}
<\infty.
\]
In particular, $L_{p,p}=L_p$ isometrically, and $L_{p,\infty}$
is the weak $L_p$ space (see \cite[Sections~1.3 and~5.2]{BerghLofstrom1976}).     
The associated {\it noncommutative Lorentz space} is
\[
L_{p,s}(\M,\tau)
=\left\{
x\in S(\M,\tau):\mu(x)\in L_{p,s}(0,\infty)
\right\},
\]
with quasi-norm $\|x\|_{L_{p,s}(\M,\tau)}=\|\mu(x)\|_{L_{p,s}}$.
%For $s=\infty$, this gives \[ \|x\|_{L_{p,\infty}(\M,\tau)} =\sup_{t>0}t^{1/p}\mu(t;x).\]

	Let $E$ be a symmetric quasi-Banach function space on $(0,\infty)$.
	The quasi-norm of $E$ is \emph{order continuous} if
	$\|f_\alpha\|_E\to0$ for every net $(f_\alpha)$ in $E_+$
	such that $f_\alpha\downarrow0$.
	For each increasing net $(f_\alpha)$ in $E_+$ satisfying
	$\sup_\alpha\|f_\alpha\|_E<\infty$, set
	$f:=\operatorname*{ess\,sup}_\alpha f_\alpha$.
	The space $E$ has the \emph{Levi property} if $f\in E$ for every
	such net. 
    It has the \emph{Fatou property} if, in addition,
	$\|f\|_E=\sup_\alpha\|f_\alpha\|_E$ for every such net.
	By \cite[Lemma~A.5]{ErikssonBiqueSoultanis2024}, it suffices
	in the Levi and Fatou properties to consider increasing sequences. A Banach function lattice with the Fatou property and an order
	continuous norm is a   \emph{KB-space}.

	If $E$ is an order continuous symmetric Banach function space, then $E$
is fully symmetric (see, e.g., \cite[Theorem 4.5.8 and  Proposition 5.1.13]{DPS}).
However, an order continuous symmetric quasi-Banach function space
need not be fully symmetric. For example, let $E=L_p(0,\infty)$ with
$0<p<1$. Then $f=\tfrac12\mathbf{1}_{(0,2)}$ and $g=\mathbf{1}_{(0,1)}$
satisfy $f\prec\prec g$, yet $\|f\|_{L_p}=2^{1/p-1}>1=\|g\|_{L_p}$.

	For $c>0$,  the {\it dilation operator}  is   defined by 
	\[
	D_c:S(0,\infty)\to S(0,\infty),\qquad
	(D_cf)(t)=f(t/c)\quad(t>0).
	\] 	
	For convenience, we collect If $E$ is an order continuous symmetric Banach function space, then $E$
is fully symmetric (see, e.g., \cite[Theorem 4.5.8 and  Proposition 5.1.13]{DPS}).
However, an order continuous symmetric quasi-Banach function space
need not be fully symmetric. For example, let $E=L_p(0,\infty)$ with
$0<p<1$. Then $f=\tfrac12\mathbf{1}_{(0,2)}$ and $g=\mathbf{1}_{(0,1)}$
satisfy $f\prec\prec g$, yet $\|f\|_{L_p}=2^{1/p-1}>1=\|g\|_{L_p}$.  following dilation estimates from \cite[p.~260]{KaltonSukochevZanin2010}
	and \cite[Lemma~2.2]{Dirksen2015}, respectively. 
	\begin{lemma}	\label{estimatedilation}\cite{KaltonSukochevZanin2010, Dirksen2015} For $c>0$, the following dilation estimates hold.  
		\begin{enumerate}
			\item  If
			$E\subseteq S(0,\infty)$ is a symmetric function space, then  $D_c$ is  
			bounded on $E$ and
			\begin{align}\label{normDc}
				\| D_c\|_{E\to E} \leq  \max\{1, c\}; 
			\end{align}  
			\item   Let $E$ be a symmetric quasi-Banach function space on $(0,\infty)$. Then, $D_c$ defines a bounded linear operator on $E$; 
			\item    For $0<p<\infty$,   \begin{equation}\label{DcnormLp}
				\|D_c\|_{L_p\to L_p}=c^{1/p}.
			\end{equation}	
		\end{enumerate} 
		 
	\end{lemma}

	Let $E$ be a symmetric quasi-Banach function space on $(0,\infty)$.
Its fundamental function is defined by
$\varphi_E(s)=\|\mathbf1_{(0,s)}\|_E$ for $s>0$.
	For $x\in E(\M,\tau)$ and $s>0$, the monotonicity of $\mu(x)$ gives
$\mu(s;x)\mathbf1_{(0,s)}\le\mu(x)$. Hence
\[
   \mu(s;x)\varphi_E(s)\le\|x\|_{E(\M,\tau)}.
\]
By Lemma \ref{estimatedilation}, $D_{1/s}$ is bounded on $E$.  
	Since $D_{1/s}{\bf1}_{(0,s)}={\bf1}_{(0,1)}$, it follows that 
	\begin{align}\label{varphi1D}
		\varphi_E(1)\le\|D_{1/s}\|_{E\to E}\,\varphi_E(s).
	\end{align}
	Combining the above  two inequalities gives
	\begin{equation}\label{eq:mu-dilation-bound}
		\mu(s;x)
		\le \frac{\|D_{1/s}\|_{E\to E}}{\varphi_E(1)}
		\|x\|_{E(\M,\tau)}
		\qquad(s>0).
	\end{equation}

A pair $(X_0,X_1)$ of quasi-normed spaces is called a \emph{compatible couple}
if both spaces admit continuous linear injections into a common Hausdorff
topological vector space.	
For such a couple, $x\in X_0+X_1$, and $t>0$,
the $K$-functional is defined by 
\begin{align*}%\label{eq:k-functional}
	K(t,f;E_0,E_1)
	=\inf_{\substack{f=f_0+f_1\\ f_0\in E_0,\ f_1\in E_1}}
	\bigl(\|f_0\|_{E_0}+t\|f_1\|_{E_1}\bigr).
\end{align*}
Throughout, for $t>0$, the notation $X_0+tX_1$ denotes the sum space
$X_0+X_1$ endowed with the quasi-norm $K(t,\cdot;X_0,X_1)$  \cite[Chapter~3]{BerghLofstrom1976}.

For $0<a<b<\infty$, Holmstedt's formula
\cite[Theorem~4.1]{Holmstedt1970} and
\cite[Proposition~2.12]{Cadilhac2019} give, for every
$y\in S(\M,\tau)$ and $s>0$, 
		\begin{equation}\label{eq:sum-implementer-norm}
			\begin{aligned}
				& \quad\quad  K\bigl(s^{1/a-1/b},y;L_a(\M,\tau),L_b(\M,\tau)\bigr)\\
				&
				\asymp_{a,b}
				\left(\int_0^s\mu(t;y)^a\,dt\right)^{1/a}
				+s^{1/a-1/b}
				\left(\int_s^\infty\mu(t;y)^b\,dt\right)^{1/b}.
			\end{aligned}
		\end{equation}

	\subsection{Powers of symmetric spaces}
	Let $E$ be a symmetric quasi-Banach function space on $(0,\infty)$.
For $0<p<\infty$, its \emph{$1/p$-th power space} is
	\[
	E^{(p)}=\{f\in S(0,\infty): |f|^p\in E\},
	\qquad
	\|f\|_{E^{(p)}}=\||f|^p\|_E^{1/p}.
	\]

For every $x\in S(\M,\tau)$ and $p>0$, we have
$\mu(|x|^p)=\mu(x)^p$ by \cite[Lemma~2.5(iv)]{FackKosaki1986}. 
	 The {\it $\frac{1}{p}$-th power
	of $E(\M, \tau)$}  is defined by 
	\[
	\begin{aligned}
		E^{(p)}(\M,\tau)
		&=\{x\in S(\M,\tau): |x|^p\in E(\M,\tau)\},\\
		\|x\|_{E^{(p)}(\M,\tau)}
		&=\||x|^p\|_{E(\M,\tau)}^{1/p}
		=\|\mu(x)^p\|_E^{1/p}.
	\end{aligned}
	\]

	If \(E\) is a symmetric function  space, then
	\(E^{(p)}(\mathcal M,\tau)\) is {\it \(p\)-convex} 
	\cite[Proposition~3.1]{DoddsDoddsSukochev2014}, that is, there exists a constant \(C>0\)
	such that for any finite sequence
	\(\{x_k\}_{k=1}^{n}\subseteq E^{(p)}(\mathcal M,\tau)\), we have
	\[
	\left\|
	\left(\sum_{k=1}^{n}|x_k|^{p}\right)^{1/p}
	\right\|_{E^{(p)}(\mathcal M,\tau)}
	\le C
	\left(\sum_{k=1}^{n}\|x_k\|_{E^{(p)}(\mathcal M,\tau) }^{p}\right)^{1/p}.
	\]
	
Let \(E\) be a fully symmetric  function space.
 For $0<p\le1$, the
quasi-norm  \(\norm{\cdot}_{E^{(p)}(\mathcal M,\tau) }\) on $E^{(p)}(\M,\tau)$ is a $p$-norm
\cite[Theorem~8.10]{KaltonSukochev2008}.
For $1\le p<\infty$, $E^{(p)}$ is itself fully symmetric.
Indeed, if $g\in E^{(p)}$ and $f\prec\prec g$, then 
$\mu(f)^p\prec\prec\mu(g)^p$ by \cite[Proposition~2.4]{HSZ2020}.  Since \(|g|^p\in E\) and
\(E\) is fully symmetric, it follows that \(|f|^p\in E\) and
\[
\|f\|_{E^{(p)}}^p
= \bigl\||f|^p\bigr\|_E
\le \bigl\||g|^p\bigr\|_E
= \|g\|_{E^{(p)}}^p.
\]
If $E$ has the Fatou property, then  $E^{(p)}(\M,\tau)$ also has the Fatou
	property by \cite[Section~2.2]{BerHuangLevitinaSukochev2022}. 
	Moreover, $E^{(p)}\subseteq S_0(0,\infty)$ if and only if
	$E\subseteq S_0(0,\infty)$.

	Let $E$ be a symmetric function space and let $0<r<1$. 
	For $a,b\in E^{(r)}(\M,\tau)$ and $t>0$,   
	the singular-value sum 
	inequality and the scalar inequality $(s+q)^r\le s^r+q^r$ for
	$s,q\ge0$ give
	\[
	\mu(t;a+b)^r\le \left( \mu(t/2;a)+\mu(t/2;b)
	\right)^r \leq  \mu(t/2;a)^r+\mu(t/2;b)^r.
	\]
	Taking $E$-norms and using \eqref{normDc}, we obtain
	\begin{align}\label{arbitraryab}
		\|a+b\|_{E^{(r)}(\M,\tau)}^r
		&=\|\mu(a+b)^r\|_E \notag\\
		&\le \|D_2(\mu(a)^r)\|_E+\|D_2(\mu(b)^r)\|_E \notag\\
		&\le 2\left(
		\|a\|_{E^{(r)}(\M,\tau)}^r+
		\|b\|_{E^{(r)}(\M,\tau)}^r
		\right).
	\end{align}

Let $F_0,F_1$ be Banach function spaces on $(0,\infty)$ and
let $0<r<1$. Equip $F_j^{(r)}$ with its power quasi-norm.
By \cite[Theorem~1 and Remark~2]{Maligranda2013}, applied to
the couple $(F_0^{(r)},F_1^{(r)})$ with $p=1/r$, we have
\begin{equation*}%\label{eq:power-sum-membership}
	F_0^{(r)}+F_1^{(r)}=(F_0+F_1)^{(r)}
\end{equation*}
as sets. Moreover, for every $f\in F_0^{(r)}+F_1^{(r)}$ and $t>0$,
\begin{equation}\label{eq:sum-power}
	K(t,f;F_0^{(r)},F_1^{(r)})^r
	\asymp_r K(t^r,|f|^r;F_0,F_1).
\end{equation}

\subsection{Power representations under lower $q$-estimates}
	Let $E\subseteq S(0,\infty)$ be a symmetric quasi-Banach function
	space. A finite family $f_1,\ldots,f_n\in E$ is called \emph{pairwise disjoint}
	if $|f_j||f_k|=0$ almost everywhere whenever $j\ne k$. 
	For $0<q<\infty$, $E$ has a {\it lower $q$-estimate}  if some $C\ge1$ satisfies 
	\begin{equation}\label{eq:main-lower-q} 
		\left(\sum_{j=1}^n\left\|f_j\right\|_E^q\right)^{1/q}
		\le C\left\|\sum_{j=1}^n f_j\right\|_E  
	\end{equation}   
	for every $n\in\mathbb N$ and every disjoint family $f_1,\ldots,f_n\in E$.

%	Since $(\cE, \norm{\cdot}_{\cE})$   is 	order continuous,   it follows from  \cite[Theorem 6.1.7  and Lemma  5.5.2]{DPS} that 	$	\cE \stackrel{\mbox{\tiny \cite[Lem.5.5.2]{DPS}}}{\subseteq} 	S_0(\cM, \tau)$ 

Recall that $\ell_\infty$ is {\it lattice finitely representable} in $E$
if, for every $\varepsilon>0$ and every $n\in\mathbb N$, there exist
pairwise disjoint functions $f_1,\ldots,f_n\in E_+$ with
$\|f_j\|_E=1$ for all $j$ such that
\begin{align}\label{lfr}
\left\|\sum_{j=1}^n a_j f_j\right\|_E
\le (1+\varepsilon)\max_{1\le j\le n}|a_j|
\qquad\text{for all } a_1,\ldots,a_n\in\mathbb R.
\end{align}
Following \cite[p.~142]{Kalton1984}, we say that $E$ is
\emph{$L$-convex} (or \emph{lattice-convex})  if there exists $\varepsilon\in(0,1)$ such that,
for every $n\ge1$, every $u\in E_+$ with $\|u\|_E=1$, and every
$f_1,\ldots,f_n\in E$ satisfying $0\le f_j\le u$ for all $j$,
\[
\frac{1}{n}\sum_{j=1}^n f_j \ge (1-\varepsilon)u
\quad\Longrightarrow\quad
\max_{1\le j\le n}\|f_j\|_E \ge \varepsilon.
\]

	\begin{lemma}\label{lem:lower-q-reduction}
		Let \(E\) be a symmetric quasi-Banach function space satisfying
		a lower \(q\)-estimate for some \(0<q<\infty\). Then, 
	for every sufficiently small \(r>0\), there exists  an order continuous
symmetric  function space $F$ with the Fatou property 
			such that \(E\simeq F^{(r)}\) and \(F\) satisfies a lower
			\(q/r\)-estimate with constant one. 
	\end{lemma} 
	\begin{proof}
	Let $C$ be the constant in the lower $q$-estimate
	\eqref{eq:main-lower-q}. For any pairwise disjoint
	$f_1,\ldots,f_n\in E_+$ with $\|f_j\|_E=1$, we have
	\[
	\left\|\sum_{j=1}^n f_j\right\|_E 
	\stackrel{	\eqref{eq:main-lower-q}}{\ge}  C^{-1}n^{1/q}.
	\]
If $\ell_\infty$ were lattice finitely representable in $E$, then,
for every $n\in\mathbb N$, taking $\varepsilon=1$ in the definition \eqref{lfr} 
would yield pairwise disjoint $f_1,\ldots,f_n\in E_+$ of norm one
such that, with $a_1=\cdots=a_n=1$,
\[
\left\|\sum_{j=1}^n f_j\right\|_E\le 2.
\]
This contradicts the lower bound $C^{-1}n^{1/q}$ for $n>(2C)^q$.
Thus $\ell_\infty$ is not lattice finitely
representable in $E$, and $E$ is $L$-convex by
\cite[Theorem~4.1]{Kalton1984}.
By the Aoki--Rolewicz theorem, $E$ is $p$-normable for some
$0<p\le1$
and hence satisfies an upper $p$-estimate (see \cite[p.~141]{Kalton1984}). 
	It follows from \cite[Theorem~2.2]{Kalton1984} that $E$ is
	$r$-convex for every $0<r<p$.

Fix $0<r<\min\{p,q\}$. Since $E$ is $r$-convex, $E^{(1/r)}$
is $1$-convex and hence normable
\cite[Lemma~2.11 and the paragraph following it]{KusraevKusraeva2021}.
Its Banach envelope norm is therefore equivalent to  the power quasi-norm
\[
\|h\|_{E^{(1/r)}}=\bigl\||h|^{1/r}\bigr\|_E^r,
\qquad h\in E^{(1/r)}.
\] and is symmetric by
\cite[Lemma~2.1]{KaminskaMastylo2007}.

For pairwise disjoint $h_1,\ldots,h_n\in E^{(1/r)}$, we have
\begin{align*}
	\left(\sum_{j=1}^n \|h_j\|_{E^{(1/r)}}^{q/r}\right)^{r/q}
	&=
	\left(\sum_{j=1}^n
	\bigl\||h_j|^{1/r}\bigr\|_E^q\right)^{r/q} \overset{\eqref{eq:main-lower-q}}{\le}
	C^r \left\|\sum_{j=1}^n |h_j|^{1/r}\right\|_E^r \\
	&=
	C^r \left\|
	\left|\sum_{j=1}^n h_j\right|^{1/r}
	\right\|_E^r 
	=
	C^r \left\|\sum_{j=1}^n h_j\right\|_{E^{(1/r)}},  
\end{align*} 
which implies that  the Banach
envelope norm satisfies a lower $(q/r)$-estimate.

By \cite[Lemma~2.4.1]{Said2014}, we may equip $E^{(1/r)}$ with
an equivalent symmetric lattice norm $\norm{\cdot}_F$ satisfying the
lower $(q/r)$-estimate with constant one. 
Set
\[
F=\bigl(E^{(1/r)},\norm{\cdot}_F\bigr).
\]
Since $F$ satisfies a lower $(q/r)$-estimate, it contains no
closed sublattice isomorphic as a Banach lattice to $c_0$
\cite[p.~798]{HernandezKalton1996}. Hence $F$ is a KB-space by
\cite[Theorem~4.61]{AliprantisBurkinshaw2006}.   
By construction, $E=F^{(r)}$ as sets and
\[
\|f\|_E \asymp \bigl\||f|^r\bigr\|_F^{1/r}
= \|f\|_{F^{(r)}} \qquad (f\in E).
\]
	\end{proof}
	
Combining Lemma~\ref{lem:lower-q-reduction} with the sum-space
property stated after~(1.6) in \cite[p.~482]{Sharpley1972}
gives the following result. 
	
\begin{lemma}\label{lem:weighted-sums}
	Let $E_j$ be a symmetric quasi-Banach function space with a
	lower $q_j$-estimate, $0<q_j<\infty$, for $j=0,1$.
	For every sufficiently small $r>0$, choose $F_0,F_1$ as in
	Lemma~\ref{lem:lower-q-reduction} and equip each
	$E_j=F_j^{(r)}$ with its power quasi-norm.
	Then, for every $t>0$, the weighted sum
	$\mathcal F_t=F_0+t^rF_1$ is a fully symmetric Banach function
	space with the Fatou property.
\end{lemma}  
	
\subsection{Haagerup spaces}
	We now turn to Haagerup \(L_p\)-spaces. Let \(\M\) be an arbitrary
	von Neumann algebra and fix a faithful normal semifinite weight
	\(\varphi\) on \(\M\). Let \(\sigma^\varphi\) be its modular
	automorphism group and let
	\[
	\mathcal R:=\M\rtimes_{\sigma^\varphi}\mathbb R
	\]
	be the continuous core. We denote by \(\tau\) the canonical faithful
	normal semifinite trace on \(\mathcal R\) and by \(\theta\) the dual
	action. For \(0<p<\infty\), the Haagerup space is
	\[
	L_p^H(\M)
	:=\{x\in S(\mathcal R,\tau):
	\theta_t(x)=e^{-t/p}x \text{ for every }t\in\mathbb R\}.
	\]
	We set \(L_\infty^H(\M)=\M\).

We identify \(\M\) with the fixed-point algebra
\(\mathcal R^\theta\). The canonical trace \(\tau\) on
\(\mathcal R\) satisfies
\[
\tau\circ\theta_t=e^{-t}\tau
\qquad (t\in\mathbb R).
\]
Up to canonical isometry, \(L_p^H(\M)\) is independent of the
choice of \(\varphi\) \cite[Section~1.2]{HaagerupJungeXu2010}.

For \(0<p<\infty\) and \(x\in L_p^H(\M)\), the distribution
function of \(|x|\) with respect to the trace on \(\mathcal R\)
satisfies \cite[Lemma~4.8]{FackKosaki1986}
\begin{equation}\label{eq:homogeneous-distribution}
	\tau\bigl(e^{|x|}(s,\infty)\bigr)
	=s^{-p}\|x\|_{L_p^H(\M)}^p
	\qquad (s>0).
\end{equation}
Consequently,
\[
\mu(t;x)=t^{-1/p}\|x\|_{L_p^H(\M)}
\qquad (t>0).
\]
In particular, \(L_p^H(\M)\) embeds isometrically into
\(L_{p,\infty}(\mathcal R,\tau)\).

	For bounded positive block operators, we use the Schur-complement
	criterion and the contraction factorization
	\cite[Theorems~5.1 and~5.11]{MoslehianKianXu2019}; the latter
	follows from Douglas's theorem \cite[Theorem~1]{Douglas1966}.
	For $A,D\in S(\M,\tau)_+$ and $B\in S(\M,\tau)$ with
	$\left(\begin{smallmatrix}A&B\\B^*&D\end{smallmatrix}\right)\ge0$,
	the polar decompositions of the columns of its positive square
	root give $B=A^{1/2}TD^{1/2}$ with $T\in\M$ and $\|T\|_\M\le1$.
	The zero-diagonal-block criterion follows from this factorization,
	and the Schur-complement criterion follows by triangular congruence.
	
	For $0<p,q,r\le\infty$ with $1/r=1/p+1/q$, where $1/\infty=0$,
	noncommutative H\"older's inequality
	\cite[Theorem~4.2(i)]{FackKosaki1986} gives
	\[
	\|xy\|_{L_r(\M,\tau)}
	\le\|x\|_{L_p(\M,\tau)}\|y\|_{L_q(\M,\tau)}
	\]
	for $x\in L_p(\M,\tau)$ and $y\in L_q(\M,\tau)$.
	For Haagerup spaces, the corresponding inequality follows from
	\cite[Theorem~4.9(i)]{FackKosaki1986}; see also
	\cite[Section~1.2]{HaagerupJungeXu2010}:
	\[
	\|xy\|_{L_r^H(\M)}
	\le\|x\|_{L_p^H(\M)}\|y\|_{L_q^H(\M)}
	\]
	for $x\in L_p^H(\M)$ and $y\in L_q^H(\M)$.

	The trace $\tau$ on the core is distinct from the canonical
	functional used to identify $L_1^H(\M)$ with the predual $\M_*$.
	The predual is the Banach space of normal linear functionals on $\M$.
	Automorphisms of $\M$ extend canonically to trace-preserving
	automorphisms of the core commuting with $\theta$.
	We use the standard construction described in
	\cite[Section~1.2]{HaagerupJungeXu2010}.

	\section{Innerness of derivations into symmetric operator spaces in the semifinite setting}
	\label{sec:semifinite-proof}
	Throughout this section,  $(\M,\tau)$ is a semifinite von Neumann algebra with identity  ${\bf 1}$.  We write $\mathcal P(\M)=\{e\in\M:e=e^*=e^2\}$ for the set of
	orthogonal projections in $\M$. 
	For $x\in S(\M,\tau)_{\rm sa}$, set
	$\operatorname{sgn}(x)=e^x(0,\infty)-e^x(-\infty,0)$. 
	%In particular, 	\[	\begin{aligned}	\operatorname{sgn}(x)^2	=e^x(0,\infty)+e^x(-\infty,0)=e^{|x|}(0,\infty)	\end{aligned}	\]
	
	\subsection{Uniform norm control for implementers of inner derivations}
	\label{sec:power-convexification}

	%Let $E$ be a fully symmetric function space with the Fatou property.	For $0<r<1$, we compare the selfadjoint unit spheres of	$E^{(r)}(\M,\tau)$ and $E^{(rm)}(\M,\tau)$, where $m\ge3$ is an	odd integer with $rm\ge1$. This comparison allows us to transfer	a distance estimate from the Banach space $E^{(rm)}(\M,\tau)$ 	to $E^{(r)}(\M,\tau)$. 

	In their study of operator $\theta$-H\"older functions
	on powers of fully symmetric  spaces,
	Huang, Sukochev and Zanin
	\cite[Theorem~6.1 and (6.5)]{HSZ2022}
	obtained the following submajorization inequality. 
	
	\begin{proposition}\cite[(2.1), Theorem~6.1  and (6.5)]{HSZ2022}
		\label{cor:hsz-holder}
		Let $1\le p<\infty$ and $0<\theta<1$.
		Let $f:\mathbb R\to\mathbb C$ be continuous and have four
		continuous derivatives on $\mathbb R\setminus\{0\}$.
		Suppose that
		\[
		\max_{0\le k\le4}
		\sup_{t\in\mathbb R\setminus\{0\}}
		|t|^{k-\theta}|f^{(k)}(t)|<\infty,
		\]
		where $f^{(0)}=f$ and $f^{(k)}$ denotes the $k$th derivative
		for $1\le k\le4$.
		Then there exists $C_{p,\theta,f}>0$, depending only on
		$p,\theta,f$, such that, for all
		$x,y\in S(\M,\tau)_{\rm sa}$,
		\[
		\mu\bigl(f(x)-f(y)\bigr)^p
		\prec\prec
		C_{p,\theta,f}\mu(x-y)^{p\theta}.
		\]
	\end{proposition}

	\begin{lemma}\label{lem:power-spheres}
		Let $E$ be a fully symmetric function space
		with the Fatou property. Let $0<r<\infty$ and let $m\ge3$ be an odd integer such that $rm\ge1$. 
		Define
		\[
		\begin{aligned}
			\Phi:\ E^{(r)}(\M,\tau)_{\rm sa}
			&\to E^{(rm)}(\M,\tau)_{\rm sa},
			&&z\mapsto\operatorname{sgn}(z)|z|^{1/m},\\
			\Phi^{-1}:\ E^{(rm)}(\M,\tau)_{\rm sa}
			&\to E^{(r)}(\M,\tau)_{\rm sa},
			&&z\mapsto z^m.
		\end{aligned}
		\]
		There exists $C_{r,m}\ge1$, depending only on $r,m$, such that,
		for $x,y\in S_{E^{(r)}(\M,\tau)_{\rm sa}}$,
		\begin{align}\label{Phiineq1}
			\|\Phi(x)-\Phi(y)\|_{E^{(rm)}(\M,\tau)}
			\le C_{r,m}\|x-y\|_{E^{(r)}(\M,\tau)}^{1/m},
		\end{align}
		and, for $u,v\in S_{E^{(rm)}(\M,\tau)_{\rm sa}}$,
		\begin{align}\label{Phiineq2}
			\left\|u^m-v^m\right\|_{E^{(r)}(\M,\tau)}
			\le C_{r,m}\|u-v\|_{E^{(rm)}(\M,\tau)}.
		\end{align}
	\end{lemma}
	\begin{proof}

		Set
		\[
		f:\mathbb R\to\mathbb R,\qquad
		f(t)=\operatorname{sgn}(t)|t|^{1/m}.
		\]
		By functional calculus, for $x\in E^{(r)}(\M,\tau)_{\rm sa}$
		and $u\in E^{(rm)}(\M,\tau)_{\rm sa}$, the operators
		$\Phi(x)=f(x)$ and $u^m$ are selfadjoint and satisfy
		\[
		|\Phi(x)|^{rm}
		=\bigl(|x|^{1/m}\bigr)^{rm}
		=|x|^r\in E(\M,\tau),
		\qquad
		|u^m|^r=|u|^{rm}\in E(\M,\tau).
		\]
		Hence $\Phi(x)\in E^{(rm)}(\M,\tau)_{\rm sa}$ and
		$u^m\in E^{(r)}(\M,\tau)_{\rm sa}$.
		
		Since $m$ is odd, $f(t)^m=\bigl(\operatorname{sgn}(t)|t|^{1/m}\bigr)^m=t$ and $f(t^m)=t$ for every
		$t\in\mathbb R$. Functional calculus therefore gives
		\[
		\Phi(x)^m=x,\qquad \Phi(u^m)=u.
		\]
		The first identity shows that $\Phi$ is injective on
		$E^{(r)}(\M,\tau)_{\rm sa}$, and the second 
		shows that $\Phi$ is surjective onto $E^{(rm)}(\M,\tau)_{\rm sa}$.
		Thus $\Phi$ is a bijection with inverse
		$\Phi^{-1}(u)=u^m$.
		
		We now estimate $\Phi(x)-\Phi(y)$ for
		$x,y\in E^{(r)}(\M,\tau)_{\rm sa}$.
		The function $f$ is continuous on $\mathbb R$ and has four
		continuous derivatives on $\mathbb R\setminus\{0\}$. 
		For $t\ne0$ and $0\le k\le4$, we have 
		\[
		|f^{(k)}(t)|
		=
		\left|\prod_{j=0}^{k-1}\left(\frac1m-j\right)\right|
		|t|^{1/m-k},
		\]  
		where $\prod$ denotes multiplication over the indicated index range and $ 
		\mathop{\prod}\limits_{j=0}^{-1}\left(\frac1m-j\right):=1.
		$  
		Consequently, 
		\[
		\max_{0\le k\le4}
		\sup_{t\in\mathbb R\setminus\{0\}}
		|t|^{k-1/m}|f^{(k)}(t)|
		=\max_{0\le k\le4} 
		\left|\prod_{j=0}^{k-1}\left(\frac1m-j\right)\right|
		<\infty.
		\]
		Taking $p=rm\geq 1$ and $\theta=1/m<1$ in
		Proposition  \ref{cor:hsz-holder}, we obtain
		\[
		\begin{aligned}
			\mu\bigl(\Phi(x)-\Phi(y)\bigr)^{rm}
			=\mu\bigl(f(x)-f(y)\bigr)^{rm} \prec\prec A_{r,m}\mu(x-y)^r,
		\end{aligned}
		\]
		where $A_{r,m}>0$ depends only on $r,m$.
		Full symmetry of $E$ therefore gives
		\[
		\begin{aligned}
			\|\Phi(x)-\Phi(y)\|_{E^{(rm)}(\mathcal M,\tau)}^{rm}
			&=\bigl\|\mu\bigl(\Phi(x)-\Phi(y)\bigr)^{rm}\bigr\|_E\\
			&\le A_{r,m}\|\mu(x-y)^r\|_E\\
			&=A_{r,m}\|x-y\|_{E^{(r)}(\mathcal M,\tau)}^r,
		\end{aligned}
		\] 
		which implies that  \[
		\|\Phi(x)-\Phi(y)\|_{E^{(rm)}(\mathcal M,\tau)}
		\le A_{r,m}^{1/(rm)}
		\|x-y\|_{E^{(r)}(\mathcal M,\tau)}^{1/m}.
		\]

		For $u,v\in S_{E^{(rm)}(\M,\tau)_{\rm sa}}$, write
		\[
		u^m-v^m=\sum_{j=0}^{m-1}u^{m-1-j}(u-v)v^j.
		\]
		For $t>0$,  we have 
		\begin{eqnarray}\label{umvmmu}
			\mu(t;u^m-v^m)
			&\notag 
			\overset{\text{\cite[Lemma 2.5(v)]{FackKosaki1986}}}{\le } & 
			\sum_{j=0}^{m-1}
			\mu\bigl(t/m;u^{m-1-j}(u-v)v^j\bigr) 
			\\
			&  \le  & m\cdot \max_{0\le j\le m-1}
			\mu\bigl(t/m;u^{m-1-j}(u-v)v^j\bigr),  
		\end{eqnarray}
		and  	for $0\le j\le m-1$,
		\begin{eqnarray}\label{mumineq}
			& \notag & \mu(t;u^{m-1-j}(u-v)v^j)\\ 
			& \overset{\text{\cite[Lemma 2.5(vii)]{FackKosaki1986}}}{\le } &
			\mu(t/m;u) ^{m-1-j} \,
			\mu(t/m;u-v)\, \mu(t/m;v) ^{j}
			. 
		\end{eqnarray}

		We claim that 	for $0\le j\le m-1$,	we have 	 
		\begin{align}\label{Dmineq2}
			&\notag \quad 	\left\|	D_m(\mu(u)^{rm})^{(m-1-j)/m}
			D_m(\mu(u-v)^{rm})^{1/m}
			D_m(\mu(v)^{rm})^{j/m}
			\right\|_E 
			\\ & 	\le
			\|D_m(\mu(u)^{rm})\|_E^{(m-1-j)/m}
			\|D_m(\mu(u-v)^{rm})\|_E^{1/m}
			\|D_m(\mu(v)^{rm})\|_E^{j/m}.
		\end{align}
		Indeed, 		
		for $1\le j\le m-2$, apply
		\cite[Proposition~1.d.2(i)]{LindenstraussTzafriri1979}
		to obtain
		\begin{align}\label{Dmmuu-v1}
			&\notag \quad 	\left\|
			D_m(\mu(u)^{rm})^{(m-1-j)/(m-j)}
			D_m(\mu(u-v)^{rm})^{1/(m-j)}
			\right\|_E
			\\ & 	\le
			\|D_m(\mu(u)^{rm})\|_E^{(m-1-j)/(m-j)}
			\|D_m(\mu(u-v)^{rm})\|_E^{1/(m-j)}, 
		\end{align}
		apply
		\cite[Proposition~1.d.2(i)]{LindenstraussTzafriri1979} again 
		to obtain 
		\begin{eqnarray*}
			& &\notag \left\|
			D_m(\mu(u)^{rm})^{(m-1-j)/m}
			D_m(\mu(u-v)^{rm})^{1/m}
			D_m(\mu(v)^{rm})^{j/m}
			\right\|_E
			\\ & \notag  = &
			\left\|
			\left(
			D_m(\mu(u)^{rm})^{(m-1-j)/(m-j)}
			D_m(\mu(u-v)^{rm})^{1/(m-j)}
			\right)^{(m-j)/m}  	D_m(\mu(v)^{rm})^{j/m} 
			\right\|_E
			\\
			& \notag\le&
			\left\|
			D_m(\mu(u)^{rm})^{(m-1-j)/(m-j)}
			D_m(\mu(u-v)^{rm})^{1/(m-j)}
			\right\|_E^{(m-j)/m}
			\|D_m(\mu(v)^{rm})\|_E^{j/m}\\
			&
			\overset{\eqref{Dmmuu-v1}}{\le} &
			\|D_m(\mu(u)^{rm})\|_E^{(m-1-j)/m}
			\|D_m(\mu(u-v)^{rm})\|_E^{1/m}
			\|D_m(\mu(v)^{rm})\|_E^{j/m}.
		\end{eqnarray*}
		The cases $j=0$ and $j=m-1$ follow by the same argument,
		with a single application of
		\cite[Proposition~1.d.2(i)]{LindenstraussTzafriri1979}.
		
		For   $0\le j\le m-1$,  	we obtain  
		\begin{eqnarray}\label{um-1-ju-vnorm}
			&\notag &  \bigl\|u^{m-1-j}(u-v)v^j\bigr\|_{E^{(r)}(\mathcal M,\tau)}^r
			\\ & \notag 
			\overset{\eqref{mumineq}}{\le} & 
			\|D_m(\mu(u)^{rm})^{(m-1-j)/m}  \cdot
			D_m(\mu(u-v)^{rm})^{1/m} \cdot
			D_m(\mu(v)^{rm})^{j/m}
			\|_E
			\\ & \notag 
			\overset{\eqref{Dmineq2}}
			{\le} & 
			\|D_m(\mu(u)^{rm})\|_E^{(m-1-j)/m}
			\|D_m(\mu(u-v)^{rm})\|_E^{1/m}
			\|D_m(\mu(v)^{rm})\|_E^{j/m}\\
			&\overset{\eqref{normDc}}{\le} &
			m\,
			\left(\|u-v\|_{E^{(rm)}(\mathcal M,\tau)}^{rm}\right)^{1/m}
			=m\, \|u-v\|_{E^{(rm)}(\mathcal M,\tau)}^r.
		\end{eqnarray}
		Hence,
		we conclude that 
		\begin{eqnarray*}
			\|u^m-v^m\|_{E^{(r)}(\M,\tau)}^r
			&= &  \notag \bigl\|\mu(u^m-v^m)^r\bigr\|_E\\
			&
			\overset{\eqref{umvmmu}}{\le } & \notag   m^r 
			\left\| \max_{0\le j\le m-1}
			\mu\bigl(t/m;u^{m-1-j}(u-v)v^j\bigr)^r 
			\right\|_E
			\\ & 
			\leq  &   \notag  
			m^r \left\|  \sum_{j=0}^{m-1}
			\mu\bigl(t/m;u^{m-1-j}(u-v)v^j\bigr)^r 
			\right\|_E
			\\ & \le  &  \notag  
			m^r\sum_{j=0}^{m-1}
			\left\|D_m\!\left(\mu\bigl(u^{m-1-j}(u-v)v^j\bigr)^r\right)\right\|_E\\
			&\overset{\eqref{normDc}}{\le } &  \notag 
			m^{r+1}\sum_{j=0}^{m-1}
			\left\|u^{m-1-j}(u-v)v^j\right\|_{E^{(r)}(\M,\tau)}^r\\
			&
			\overset{\eqref{um-1-ju-vnorm}}{\le} &
			m^{r+3}\|u-v\|_{E^{(rm)}(\M,\tau)}^r.
		\end{eqnarray*}

		Since $m^{1+3/r}>1$, the choice
		\[
		C_{r,m}=\max\left\{A_{r,m}^{1/(rm)},\,m^{1+3/r}\right\}
		\]
		gives both estimates \eqref{Phiineq1} and  \eqref{Phiineq2} with the same constant $C_{r,m}\ge1$.
	\end{proof}

Let $\A\subseteq\M$ be a $C^*$-subalgebra, and let
$X\subseteq S(\M,\tau)$ be a quasi-normed operator $\M$-bimodule.
For each $x\in X$, we denote by $\delta_x:\A\to X$ the inner
derivation given by
\[
  \delta_x(a)=[x,a]=xa-ax \qquad(a\in\A).
\]	
	
	Throughout the paper, set $\widetilde\A=\A+\mathbb C\mathbf1$, and denote its unitary
group by $\U(\widetilde\A)$.  
	The distance estimate below involves
commutators with unitaries in $\widetilde\A$. We therefore first
record how to extend a bounded derivation to $\widetilde\A$ and bound the
norm of its extension.

Let  $\delta:\A\to X$ be a bounded derivation  into a quasi-normed
	operator $\M$-bimodule.   Its extension
	$\widetilde\delta:\widetilde\A\to X$ is given by
	\[
	\widetilde\delta(a+\lambda{\bf1})=\delta(a)
	\qquad(a\in\A,\ \lambda\in\C).
	\] 
	Then, 
	\begin{align}\label{normdeltaextend}
		\|\widetilde\delta\|_{\widetilde\A\to X}
		\le 2\|\delta\|_{\A\to X}.
	\end{align}
	Indeed,   if $\mathbf1\in\A$, then $\delta(\mathbf1)=0$ by the
Leibniz rule, so $\widetilde\A=\A$ and $\widetilde\delta=\delta$.
If $\mathbf1\notin\A$, then   the map
	$\chi:\widetilde\A\to\C$ given by $\chi(a+\lambda{\bf1})=\lambda$
	is a $*$-homomorphism. By \cite[Theorem~2.1.7]{Murphy1990},
	it is contractive, so $|\lambda|\le\|a+\lambda{\bf1}\|_\M$. Hence
	\begin{align}\label{normextensiona}		
		\|a\|_\M = \|a+\lambda{\bf1}-\lambda{\bf1}\|_\M
		\leq\|a+\lambda{\bf1}\|_\M+|\lambda|
		\le 2\|a+\lambda{\bf1}\|_\M.	
	\end{align} 
	Combining this with
	$\|\widetilde\delta(a+\lambda{\bf1})\|_X
	\le \|\delta\|_{\A\to X}\|a\|_\M$ gives \eqref{normdeltaextend}.

For an inner derivation $\delta_x$, the same $x$ implements
its extension $\widetilde\delta_x:\widetilde\A\to X$, since
\[
  \widetilde\delta_x(a+\lambda\mathbf1)
  =[x,a+\lambda\mathbf1]=[x,a]=\delta_x(a)
  \qquad(a\in\A,\ \lambda\in\mathbb C).
\]
We now describe all elements of $X$ that implement $\delta_x$.

	For a linear subspace $Y\subseteq S(\M,\tau)$ and a subset
$\mathcal B\subseteq S(\M,\tau)$, write
\[
  Y^{\mathcal B}
  =\{y\in Y: yb=by \text{ for every } b\in\mathcal B\}. 
\]

	Since $[y,a+\lambda{\bf 1}]=[y,a]$ for $y\in X$,
	$a\in\A$, and $\lambda\in\mathbb C$, it follows that 
	\begin{align}\label{commutantcoincide}
		X^{\widetilde\A}=X^\A. 
	\end{align} 
	If $X$ is a symmetric quasi-Banach operator space, then
	$X^\A$ is closed in $X$, since $x\mapsto[x,a]$ is continuous
	on $X$ for every $a\in\A$. By symmetry of $X$ and
	$\A=\A^*$, we also have $x^*\in X^\A$ whenever $x\in X^\A$.

    For $x,z\in X$, we have
\[
  \delta_z=\delta_x
  \quad\Longleftrightarrow\quad
  [x-z,a]=0 \text{ for every } a\in\A
  \quad\Longleftrightarrow\quad
  x-z\in X^\A.
\]
Thus, 
the implementers of $\delta_x$ in $X$ are precisely the elements
$x-y$ with $y\in X^\A$. In particular,  \begin{equation*}%\label{eq:implementer-infimum}
		\inf_{\substack{z\in X\\ \delta_z=\delta_x}}\|z\|_X
		=\inf_{y\in X^\A}\|x-y\|_X
		\stackrel{\eqref{defdistance}}{=}
        \dist_X(x,X^\A).
	\end{equation*}

Our aim is to choose an
implementer $z\in X$ of 
$\delta_x$ such
that $\|z\|_X\le C\|\delta_x\|_{\A\to X}$, 
with $C$ independent
of $x$. 
In Proposition~\ref{prop:power-distance}, we obtain such an estimate
for the power spaces $X=E^{(r)}(\M,\tau)$ considered in
Lemma~\ref{lem:power-spheres}, under the additional assumption
that $E^{(r)}\subseteq S_0(0,\infty)$.

We first recall two results used in the proof
(see \cite[Theorem~3.1]{BerChilinLevitina2015} and
\cite[Theorem~6]{HuangSukochev2023}). 
	
	\begin{proposition}\label{combinationinner}	\cite{BerChilinLevitina2015, HuangSukochev2023} 
		\begin{enumerate}
			\item  Let $\mathcal{A}$ be a unital $C^*$-algebra and let
			$(X,\norm{\cdot}_X)$ be a quasi-normed   $\mathcal{A}$-bimodule.
			Then every derivation $\delta\colon\mathcal{A}\to X$  
			is automatically continuous.  
			\item  Let   $(\M, \tau)$ be a semifinite von Neumann algebra, let  	$\A\subseteq\M$ be a $C^*$-subalgebra,  and let 
			$X\subseteq S_0(\M,\tau)$ be a strongly symmetric operator space
			with the Fatou property.
			Then  every derivation $\delta:\A\to X$ is inner.  Moreover, if ${\bf 1}\in\A$,
			there exists $T\in X$ such that 
			\[
			\delta(a)=[T,a]\quad(a\in\A),
			\qquad
			\|T\|_X\le \|\delta\|_{\A\to X}.
			\]          
		\end{enumerate}

	\end{proposition}

\begin{lemma}\label{lem:banach-commutant-distance}
Let $X\subseteq S_0(\M,\tau)$ be a strongly symmetric  
operator space with the Fatou property, and let $\A\subseteq\M$
be a $C^*$-subalgebra. For every $y\in X$, there exists $v\in X^\A$
such that
\begin{equation}\label{eq:power-F-distance}
  \|y-v\|_X
  \le \|\widetilde{\delta_y}\|_{\widetilde\A\to X}
  = \sup_{u\in\U(\widetilde\A)}\|y-uyu^*\|_X.
\end{equation}
If $y$ is selfadjoint, then $v$ can be chosen selfadjoint.
\end{lemma} 
	\begin{proof} 
    %For $y\in X$, let $\widetilde{\delta_y}:\widetilde\A\to X$ denote the extension of $\delta_y:\A\to X$ given by \[ \widetilde{\delta_y}(a+\lambda\mathbf1)  =[y,a+\lambda\mathbf1]=[y,a]=\delta_y(a)  \qquad(a\in\A,\ \lambda\in\mathbb C).\] 
	    	Since $\mathbf1\in\widetilde\A$, Proposition~\ref{combinationinner}(2)
gives an implementer $b\in X$ of $\widetilde{\delta_y}$ satisfying
\[
  \|b\|_X\le \|\widetilde{\delta_y}\|_{\widetilde\A\to X} . 
\]  
	Both $y$ and $b$ implement the same derivation on $\widetilde\A$,
so $v:=y-b$ commutes with $\A$.  Since $\|y-v\|_X=\|b\|_X$,
this gives the inequality in \eqref{eq:power-F-distance}. 
	 The equality in \eqref{eq:power-F-distance} follows from the Russo--Dye theorem \cite{RussoDye1966}
and the identity
\[
  \|\widetilde{\delta_y}(u)\|_X
  =\|[y,u]u^*\|_X
  =\|y-uyu^*\|_X
  \qquad(u\in\U(\widetilde\A)).
\]

If $y$ is selfadjoint, then $\Re v\in X^\A$ and
\[
  \|y-\Re v\|_X
  =\|\Re(y-v)\|_X
  \le\|y-v\|_X.
\]
Thus $\Re v$ has the required properties. 
	\end{proof}
	
	\begin{proposition}\label{prop:power-distance}
			Let $E$ be a fully symmetric function space
		with the Fatou property. Let $0<r<\infty$ and let $m\ge3$ be an odd integer such that $rm\ge1$. Suppose that $E^{(r)}\subseteq S_0(0,\infty)$. 
		For every $C^*$-subalgebra $\A\subseteq\M$ and every $x\in E^{(r)}(\M,\tau)$,
		\begin{align}\label{estimatedis}
			\dist_{E^{(r)}(\M,\tau)}(x,E^{(r)}(\M,\tau)^\A)
			\le D_{r,m} 
             \|\widetilde\delta_x\|_{\widetilde\A\to E^{(r)}(\M,\tau)}         %\sup\limits_{u\in\U(\widetilde\A)}\|\widetilde\delta_x(u)\|_{E^{(r)}(\M,\tau)}
			,
		\end{align}
		where	the constant $D_{r,m}>0$ depends only on $r,m$.
	\end{proposition}
	\begin{proof}  
		Since \eqref{estimatedis} is immediate when its left-hand side
		is zero, we may assume that
		$
		\dist_{E^{(r)}(\M,\tau)}
		\bigl(x,E^{(r)}(\M,\tau)^\A\bigr)>0.
		$		
		To prove  estimate \eqref{estimatedis}, we consider the cases $r\ge 1$
		and $0<r<1$ separately.

		{\bf  The case $r\ge1$.}  	
		Apply Lemma~\ref{lem:banach-commutant-distance}
with $X=E^{(r)}(\M,\tau)$ and $y=x$ to choose 
		$v\in E^{(r)}(\M,\tau)^\A$ such that  
		\[
		\begin{aligned}
			\dist_{E^{(r)}(\M,\tau)}
			\bigl(x,E^{(r)}(\M,\tau)^\A\bigr)
			&\, \, \le \|x-v\|_{E^{(r)}(\M,\tau)}\\
			&\stackrel{\eqref{eq:power-F-distance}}{\le}  \sup_{u\in\U(\widetilde\A)}
			\|x-uxu^*\|_{E^{(r)}(\M,\tau)}.
		\end{aligned}
		\]
		Thus \eqref{estimatedis} holds with $D_{r,m}=1$.

		{\bf 	
			The case $0<r<1$.}	  
		We first prove the desired  estimate \eqref{estimatedis} for selfadjoint operators.

		Let $x\in S_{E^{(r)}(\M,\tau)_{\rm sa}}$. Then
		$\Phi(x)\in S_{E^{(rm)}(\M,\tau)_{\rm sa}}$.   
		Apply \eqref{eq:power-F-distance} with $p=rm\geq 1$ to $\Phi(x)$
		and choose $v\in E^{(rm)}(\M,\tau)^\A_{\rm sa}$ such that
		\begin{align}\label{step3ineq1}
			\|\Phi(x)-v\|_{E^{(rm)}(\M,\tau)}
			\le \sup_{u\in\U(\widetilde\A)}
			\|\Phi(x)-u\Phi(x)u^*\|_{E^{(rm)}(\M,\tau)}.
		\end{align} 
		With $C_{r,m}\ge1$ as in Lemma~\ref{lem:power-spheres},  which depends only on $r$ and $m$,  
		we claim that
		\begin{align}\label{claimstep3}
			\dist_{E^{(r)}(\M,\tau)}
			\bigl(x,E^{(r)}(\M,\tau)^\A_{\rm sa}\bigr)
			\le 2C_{r,m}\|\Phi(x)-v\|_{E^{(rm)}(\M,\tau)}.
		\end{align}
		Indeed, if $v=0$, then
		\begin{align*}
			\dist_{E^{(r)}(\M,\tau)}
			\bigl(x,E^{(r)}(\M,\tau)^\A_{\rm sa}\bigr)
			& \le \|x-0\|_{E^{(r)}(\M,\tau)}
			=1
			\\ &  =\|\Phi(x)-v\|_{E^{(rm)}(\M,\tau)}
			\\ &   \le 2C_{r,m}\|\Phi(x)-v\|_{E^{(rm)}(\M,\tau)}.
		\end{align*}
		If $v\ne0$, take $$ w=v/\|v\|_{E^{(rm)}(\M,\tau)}.$$ Since
		$\|\Phi(x)\|_{E^{(rm)}(\M,\tau)}=1$,  it follows that 
		\[
		\begin{aligned}
			\|\Phi(x)-w\|_{E^{(rm)}(\M,\tau)}
			&\le \|\Phi(x)-v\|_{E^{(rm)}(\M,\tau)}
			+\bigl|\|v\|_{E^{(rm)}(\M,\tau)}-1\bigr|\\
			&\le 2\|\Phi(x)-v\|_{E^{(rm)}(\M,\tau)}.
		\end{aligned}
		\]
		Since $w^m\in E^{(r)}(\M,\tau)^\A_{\rm sa}$,
		Lemma~\ref{lem:power-spheres} gives  \[
		\begin{aligned}
			\dist_{E^{(r)}(\M,\tau)}
			\bigl(x, E^{(r)}(\M,\tau)^\A_{\rm sa}\bigr)
			&\,\, \le \|x-w^m\|_{E^{(r)}(\M,\tau)}\\
			&\,\, =\|\Phi^{-1}(\Phi(x))-\Phi^{-1}(w)\|_{E^{(r)}(\M,\tau)}\\
			&\stackrel{\eqref{Phiineq2}}{\le}  C_{r,m}\|\Phi(x)-w\|_{E^{(rm)}(\M,\tau)}\\
			&\,\, \le 2C_{r,m}\|\Phi(x)-v\|_{E^{(rm)}(\M,\tau)}.
		\end{aligned}
		\]

		For $u\in\U(\widetilde\A)$, we have
		$uxu^*\in S_{E^{(r)}(\M,\tau)_{\rm sa}}$ and
		$\Phi(uxu^*)=u\Phi(x)u^*$, and so, 
		\begin{align}\label{seifadjointestimate}
			\dist_{E^{(r)}(\M,\tau)}
			\bigl(x,E^{(r)}(\M,\tau)^\A_{\rm sa}\bigr)
			& \notag \stackrel{\eqref{claimstep3}}{\le} 2C_{r,m}\|\Phi(x)-v\|_{E^{(rm)}(\M,\tau)}\\
			& \notag 
			\stackrel{\eqref{step3ineq1}}{\le} 2C_{r,m}\sup_{u\in\U(\widetilde\A)}
			\|\Phi(x)-\Phi(uxu^*)\|_{E^{(rm)}(\M,\tau)}\\
			&  
			\stackrel{\eqref{Phiineq1}}{\le }
			2C_{r,m}^{\,2}
			\sup_{u\in\U(\widetilde\A)}
			\|x-uxu^*\|_{E^{(r)}(\M,\tau)}^{1/m}
			.
		\end{align}

		Let $x\in E^{(r)}(\M,\tau)_{\rm sa}$. 
		For every $v\in E^{(r)}(\M,\tau)^\A_{\rm sa}\overset{\eqref{commutantcoincide}}{=}
		E^{(r)}(\M,\tau)^{\widetilde\A}_{\rm sa}$, we have
		\[
		\frac{x-v}{\|x-v\|_{E^{(r)}(\M,\tau)}}
		\in S_{E^{(r)}(\M,\tau)_{\rm sa}} 
		\]
		and 
		\[
		\dist_{E^{(r)}(\M,\tau)}
		\left(
		\frac{x-v}{\|x-v\|_{E^{(r)}(\M,\tau)}},
		E^{(r)}(\M,\tau)^\A_{\rm sa}
		\right)
		=
		\frac{\dist_{E^{(r)}(\M,\tau)}
			\bigl(x,E^{(r)}(\M,\tau)^\A_{\rm sa}\bigr)}
		{\|x-v\|_{E^{(r)}(\M,\tau)}}.
		\]
		In particular, for $u\in\U(\widetilde\A)$, we have $uvu^*=v$, so
		\[
		(x-v)-u(x-v)u^*=x-uxu^*.
		\]
		Applying \eqref{seifadjointestimate} to the normalized operator $	\frac{x-v}{\|x-v\|_{E^{(r)}(\M,\tau)}}$, we obtain
		\[
		\begin{aligned}
			&\quad\quad  \dist_{E^{(r)}(\M,\tau)}
			\bigl(x,E^{(r)}(\M,\tau)^\A_{\rm sa}\bigr)\\
			&\quad\le 2C_{r,m}^{\,2}
			\|x-v\|_{E^{(r)}(\M,\tau)}^{1-1/m}
			\sup\limits_{u\in\U(\widetilde\A)}
			\|x-uxu^*\|_{E^{(r)}(\M,\tau)}^{1/m}.
		\end{aligned}
		\]
		Taking  the infimum over
		$v\in E^{(r)}(\M,\tau)^\A_{\rm sa}$ gives 
		\[
		\begin{aligned}
			&\quad\quad  \dist_{E^{(r)}(\M,\tau)}
			\bigl(x,E^{(r)}(\M,\tau)^\A_{\rm sa}\bigr)^m\\
			&\quad\le (2C_{r,m}^{\,2})^m
			\dist_{E^{(r)}(\M,\tau)}
			\bigl(x,E^{(r)}(\M,\tau)^\A_{\rm sa}\bigr)^{m-1}
			\sup\limits_{u\in\U(\widetilde\A)}
			\|x-uxu^*\|_{E^{(r)}(\M,\tau)}.
		\end{aligned}
		\]
		Hence,  we obtain
		\begin{align}\label{seifadjointestimate2}
			\dist_{E^{(r)}(\M,\tau)}
			\bigl(x,E^{(r)}(\M,\tau)^\A_{\rm sa}\bigr)
			\le (2C_{r,m}^{\,2})^m
			\sup\limits_{u\in\U(\widetilde\A)}
			\|x-uxu^*\|_{E^{(r)}(\M,\tau)}
			.
		\end{align}

		Now consider  $x\in E^{(r)}(\M,\tau)$ with $x\ne x^*$.  
		For $v,w\in E^{(r)}(\M,\tau)^\A_{\rm sa}$, the operator $v+iw$
		belongs to $E^{(r)}(\M,\tau)^\A$. Since
		$x-(v+iw)=(\Re x-v)+i(\Im x-w)$, the quasi-triangle inequality gives
		\[
		\begin{aligned}
			\dist_{E^{(r)}(\M,\tau)}
			\bigl(x,E^{(r)}(\M,\tau)^\A\bigr)^r
			&\,\,  \le \|x-(v+iw)\|_{E^{(r)}(\M,\tau)}^r\\
			&
			\stackrel{\eqref{arbitraryab}}{\le}
			2\left(\|\Re x-v\|_{E^{(r)}(\M,\tau)}^r
			+\|\Im x-w\|_{E^{(r)}(\M,\tau)}^r\right).
		\end{aligned}
		\]
		Taking the infimum over $v$ and $w$ proves \begin{align*}%\label{distReIm}
			& \notag \qquad  \dist_{E^{(r)}(\M,\tau)}
			\bigl(x,E^{(r)}(\M,\tau)^\A\bigr)^r\\
			& \notag \quad\le 2\biggl(
			\dist_{E^{(r)}(\M,\tau)}
			\bigl(\Re x,E^{(r)}(\M,\tau)^\A_{\rm sa}\bigr)^r
			+\dist_{E^{(r)}(\M,\tau)}
			\bigl(\Im x,E^{(r)}(\M,\tau)^\A_{\rm sa}\bigr)^r
			\biggr). 
		\end{align*} 
		Since  for $a\in E^{(r)}(\M,\tau)$, \begin{align}\label{ReImrineq}
			\|\Re a\|_{E^{(r)}(\M,\tau)}^r
			&\notag =2^{-r}\|a+a^*\|_{E^{(r)}(\M,\tau)}^r
			\stackrel{\eqref{arbitraryab}}{\le}  2^{2-r}\|a\|_{E^{(r)}(\M,\tau)}^r,\\
			\|\Im a\|_{E^{(r)}(\M,\tau)}^r
			&=2^{-r}\|a-a^*\|_{E^{(r)}(\M,\tau)}^r
			\stackrel{\eqref{arbitraryab}}{\le}   2^{2-r}\|a\|_{E^{(r)}(\M,\tau)}^r, 
		\end{align}
		it follows that 
		\begin{align*}%\label{distReIm}
			& \notag \quad \quad  
			\dist_{E^{(r)}(\M,\tau)}
			\bigl(\Re x,E^{(r)}(\M,\tau)^\A_{\rm sa}\bigr)^r
			+\dist_{E^{(r)}(\M,\tau)}
			\bigl(\Im x,E^{(r)}(\M,\tau)^\A_{\rm sa}\bigr)^r
			\\
			& \notag		\stackrel{  \eqref{seifadjointestimate2}}{\le} 
			(2C_{r,m}^{\,2})^{mr} 
			\biggl(
			\sup_{u\in\U(\widetilde\A)}
			\|\Re(x-uxu^*)\|_{E^{(r)}(\M,\tau)}^r
			+
			\sup_{u\in\U(\widetilde\A)}
			\|\Im(x-uxu^*)\|_{E^{(r)}(\M,\tau)}^r
			\biggr)\\
			& \notag 
			\stackrel{\eqref{ReImrineq}}{\le} 
			(2C_{r,m}^{\,2})^{mr}
			\biggl( 
			\bigl(2^{2-r}+2^{2-r}\bigr)
			\sup_{u\in\U(\widetilde\A)}
			\|x-uxu^*\|_{E^{(r)}(\M,\tau)}^r
			\biggr)
			\\
			& \notag \,\, =
			2^{3+(m-1)r}C_{r,m}^{\,2mr} 
			\sup_{u\in\U(\widetilde\A)}
			\|x-uxu^*\|_{E^{(r)}(\M,\tau)}^r, 
		\end{align*} 
		where we used the fact that  for  $u\in\U(\widetilde\A)$, 
		\[
		\Re x-u(\Re x)u^*=\Re(x-uxu^*),
		\qquad
		\Im x-u(\Im x)u^*=\Im(x-uxu^*), 
		\]
		Hence, we conclude that 
		\begin{align*}
			\dist_{E^{(r)}(\M,\tau)}
			\bigl(x,E^{(r)}(\M,\tau)^\A\bigr)^r \leq 
			2^{4+(m-1)r}C_{r,m}^{\,2mr}
			\sup_{u\in\U(\widetilde\A)}
			\|x-uxu^*\|_{E^{(r)}(\M,\tau)}^r, 
		\end{align*}
		which proves
		\eqref{estimatedis} with
		\[
		D_{r,m}=2^{4/r+m-1}C_{r,m}^{\,2m}.
		\]
	\end{proof}

	\begin{corollary}\label{cor:power-inner-closed}
		Let $E,r,m$ satisfy the hypotheses of Lemma~\ref{lem:power-spheres},
		and suppose that $E^{(r)}\subseteq S_0(0,\infty)$.
		Let $\A\subseteq\M$ be a $C^*$-subalgebra.  
		Then the space 	$
		\left\{\delta_x:x\in E^{(r)}(\M,\tau)\right\}
		$   of inner derivations 
		is a closed linear subspace of $\mathcal L(\A,E^{(r)}(\M,\tau))$. 
	\end{corollary}

	\begin{proof}
		Define a linear map
		\[
		\begin{aligned}
			T:\ E^{(r)}(\M,\tau)/E^{(r)}(\M,\tau)^\A
			&\longrightarrow \mathcal L(\A,E^{(r)}(\M,\tau)),\\
			x+E^{(r)}(\M,\tau)^\A&\longmapsto\delta_x.
		\end{aligned}
		\]
		To prove that $\operatorname{ran}T
		=\left\{\delta_x:x\in E^{(r)}(\M,\tau)\right\}$ is closed,
		we first show that $T$ is bounded and then show that it is
		bounded below. For $x,y\in E^{(r)}(\M,\tau)$,
		\[
		\delta_x=\delta_y
		\quad\Longleftrightarrow\quad
		x-y\in E^{(r)}(\M,\tau)^\A,
		\]
		so $T$ is well defined and injective.

		Fix $x\in E^{(r)}(\M,\tau)$,  let
		$v\in E^{(r)}(\M,\tau)^\A$ and $a\in\A$.
		Note that  $\delta_x=\delta_{x-v}$.
		If $r\ge1$, then
		\[
		\begin{aligned}	\|\delta_{x-v}(a)\|_{E^{(r)}(\M,\tau)}
			&	\le \|(x-v)a\|_{E^{(r)}(\M,\tau)}
			+\|a(x-v)\|_{E^{(r)}(\M,\tau)}\\
			&\le 2\|a\|_\M\|x-v\|_{E^{(r)}(\M,\tau)}.
		\end{aligned}
		\]
		If $0<r<1$, then
		\[
		\begin{aligned}
			\|\delta_{x-v}(a)\|_{E^{(r)}(\M,\tau)}^r
			&\overset{\eqref{arbitraryab}}{\le}
			2\left(
			\|(x-v)a\|_{E^{(r)}(\M,\tau)}^r
			+\|a(x-v)\|_{E^{(r)}(\M,\tau)}^r
			\right)\\
			&\,\,  \le 4\|a\|_\M^r\|x-v\|_{E^{(r)}(\M,\tau)}^r.
		\end{aligned}
		\]
		Combining the two estimates, we obtain that   for every $0<r<\infty$ and every $a\in\A$,  
		\[ 
		\|\delta_{x}(a)\|_{E^{(r)}(\M,\tau)}=\|\delta_{x-v}(a)\|_{E^{(r)}(\M,\tau)}
		\le \max\{2,2^{2/r}\}\|a\|_\M
		\|x-v\|_{E^{(r)}(\M,\tau)}.
		\]
		Taking the supremum over $a\in B_\A$ and then the infimum over
		$v\in E^{(r)}(\M,\tau)^\A$, we obtain
		\[
		\begin{aligned}
			&\qquad \left\|T\bigl(x+E^{(r)}(\M,\tau)^\A\bigr)\right\|_{
				\mathcal L(\A,E^{(r)}(\M,\tau))}=\|\delta_x\|_{\A\to E^{(r)}(\M,\tau)}\\
			&\quad\le \max\{2,2^{2/r}\}
			\inf\limits_{v\in E^{(r)}(\M,\tau)^\A}
			\|x-v\|_{E^{(r)}(\M,\tau)}\\
			&\quad=\max\{2,2^{2/r}\}
			\left\|x+E^{(r)}(\M,\tau)^\A\right\|_{
				E^{(r)}(\M,\tau)/E^{(r)}(\M,\tau)^\A}, 
		\end{aligned}
		\]
		which implies that  $\|T\|\le \max\{2,2^{2/r}\}$.

		Let $\widetilde\delta_x$ be the extension of $\delta_x$ to
		$\widetilde\A$. For $u\in\U(\widetilde\A)$, we have
		\[
		x-uxu^*=[x,u]u^*=\widetilde\delta_x(u)u^*,
		\qquad
		\|x-uxu^*\|_{E^{(r)}(\M,\tau)}
		=\|\widetilde\delta_x(u)\|_{E^{(r)}(\M,\tau)}.
		\]
		Thus,   for every $0<r<\infty$, 
		\begin{eqnarray*}
			&&   \left\|x+E^{(r)}(\M,\tau)^\A\right\|_{
				E^{(r)}(\M,\tau)/E^{(r)}(\M,\tau)^\A}\\
			& \overset{\eqref{defquotientnorm}}{=} & 
			\dist_{E^{(r)}(\M,\tau)}
			\bigl(x,E^{(r)}(\M,\tau)^\A\bigr)\\
			& \overset{\eqref{estimatedis}}{\le} & 
			D_{r,m}\sup\limits_{u\in\U(\widetilde\A)}
			\|\widetilde\delta_x(u)\|_{E^{(r)}(\M,\tau)}\\
			& \le
			& D_{r,m}\|\widetilde\delta_x\|_{\widetilde\A\to E^{(r)}(\M,\tau)}\\
			& \overset{\eqref{normdeltaextend}}{\le}
			& 2D_{r,m}\|\delta_x\|_{\A\to E^{(r)}(\M,\tau)}\\
			&=
			&2D_{r,m}\left\|T\bigl(x+E^{(r)}(\M,\tau)^\A\bigr)\right\|_{
				\mathcal L(\A,E^{(r)}(\M,\tau))}, 
		\end{eqnarray*} 
		which implies that 
		the inverse map
		\[
		T^{-1}:\operatorname{ran}T\longrightarrow
		E^{(r)}(\M,\tau)/E^{(r)}(\M,\tau)^\A
		\]
		is bounded, with $\|T^{-1}\|\le 2D_{r,m}$.

		Since $T$ and $T^{-1}$ are bounded, it follows that $T$ is a linear homeomorphism
		from the complete quotient $E^{(r)}(\M,\tau)/E^{(r)}(\M,\tau)^\A$ (see \cite[p.~646]{KaltonRoberts1981}) onto $\operatorname{ran}T$.
		Thus,  $\operatorname{ran}T$ is complete in the inherited quasi-norm $\norm{\cdot}_{\mathcal L(\A,E^{(r)}(\M,\tau))}$ 
		by \cite[Section~1.25(c)]{R91}, and hence, $\operatorname{ran}T$ is   closed in
		$\mathcal L(\A,E^{(r)}(\M,\tau))$ by \cite[Theorem~1.27]{R91}.
	\end{proof}

	\subsection{A fixed-point theorem for isometric actions on the positive cone}
	In a metric space $(X,d)$, a geodesic from $P\in X$ to $Q\in X$
	is a path $\gamma:[0,1]\to X$ satisfying
	\[
	\gamma(0)=P,\qquad \gamma(1)=Q,\qquad
	d\bigl(\gamma(s),\gamma(t)\bigr)=|s-t|\,d(P,Q)
	\quad(s,t\in[0,1]).
	\] 
    The space $(X,d)$ is called geodesic  if every pair of
	points $P,Q\in X$ can be joined by a geodesic in $X$. 
	A geodesic metric space is called a \emph{CAT(0) space}
	(Cartan--Alexandrov--Toponogov) if the distance between any two
	points on a geodesic triangle is at most the distance between
	the corresponding points on the Euclidean comparison triangle
	with the same side lengths
	\cite[Definition~II.1.1]{BridsonHaefliger1999}.

	Let $(X,d)$ be a metric space, and let $G$ be a group acting on $X$.
The action is called \emph{isometric} if
	\[
	d(g\cdot P,g\cdot Q)=d(P,Q), \quad 
	\forall g\in G,\ P,Q\in X.
	\]
	The orbit of $P$ is $\{g\cdot P:g\in G\}$, and $P$ is a fixed point
if $g\cdot P=P$ for every $g\in G$.

	Let $G$ act by isometries on a complete $\operatorname{CAT}(0)$
	space $(X,d)$. 
	If there exists $P\in X$ such that 
	\[
	\sup\limits_{g\in G} d(P,\, g\cdot P)<\infty,
	\]
	then the action has a fixed point 
	\cite[Corollary~II.2.8(1)]{BridsonHaefliger1999}.

	For $2\le b<\infty$, set
	\[
	\mathcal P_b
	=\left\{\exp(h):h\in L_b(\M,\tau)_{\rm sa}\right\}. 
	\] 
	Let $P,Q\in\mathcal P_b$ and set $V:=P^{-1/2}QP^{-1/2}$. 
	\begin{align}\label{defdbPQ}
		d_b(P,Q)
		=\left\|\ln V \right\|_{L_b(\M,\tau)}.  
	\end{align}

	For a semifinite von Neumann algebra $(\M,\tau)$ acting on a separable Hilbert
space,
	Bowen, Hayes, and Lin proved that $(\mathcal P_2,d_2)$ is a
	complete $\operatorname{CAT}(0)$ space  \cite[Proposition~5.19]{BowenHayesLin2021}. %Consequently, by \cite[Corollary~II.2.8(1)]{BridsonHaefliger1999},	every isometric group action on $(\mathcal P_2,d_2)$ with a	bounded orbit has a fixed point.  
	
	Here we work with an arbitrary semifinite von Neumann algebra
$(\M,\tau)$ and an exponent $2\le b<\infty$. We first  prove that
	$(\mathcal P_b,d_b)$ is a complete metric space
(Lemma~\ref{lem:positive-lb-complete}) and use the midpoint
inequality \eqref{eq:lb-cone-midpoint} in Lemma \ref{lem:positive-lb-cone}   to show that every isometric
group action on $(\mathcal P_b,d_b)$ with a bounded orbit has a
fixed point (Corollary~\ref{cor:positive-lb-fixed-point}).

	\begin{lemma}\label{lem:log-product-majorant}
		%Let $P,Q\in\mathcal P_b$ and set $V=P^{-1/2}QP^{-1/2}$.
		For every $\lambda>0$,
		\begin{equation}\label{eq:log-product-majorant}
			\begin{aligned}
				d(\lambda;|\ln V|)
				&=d(e^\lambda;V)+d(e^\lambda;V^{-1})\\
				&\le 4d(2\lambda/3;|\ln P|)
				+2d(\lambda/3;|\ln Q|).
			\end{aligned}
		\end{equation} 
		Moreover, $\ln V \in L_b(\M,\tau)$ and
		\[
		d_b(P,Q)^b=\left\|\ln V \right\|_{L_b(\M,\tau)}^b
		\le 4(3/2)^b\|\ln P\|_{L_b(\M,\tau)}^b
		+2\cdot 3^b\|\ln Q\|_{L_b(\M,\tau)}^b.
		\] 
	\end{lemma}
	
	\begin{proof}
		Since 
		$P^{-1/2}=\exp(-\tfrac12\ln P)$ and $Q=\exp(\ln Q)$, it follows that  	for $\lambda>0$,   
		\begin{align*}
			d(e^{\lambda/3};P^{-1/2})
			&  \notag 
			=
			\tau\!\left(e^{P^{-1/2}}(e^{\lambda/3},\infty)\right)
			=
			\tau\!\left(e^{\ln P}(-\infty,-2\lambda/3)\right)\\
			&=\tau\!\left(e^{-\ln P}(2\lambda/3,\infty)\right)
			\le \tau\!\left(e^{|\ln P|}(2\lambda/3,\infty)\right)
			=d(2\lambda/3;|\ln P|),\\
			d(e^{\lambda/3};Q)
			& =\tau\!\left(e^{\ln Q}(\lambda/3,\infty)\right)
			\le \tau\!\left(e^{|\ln Q|}(\lambda/3,\infty)\right)
			=d(\lambda/3;|\ln Q|),
		\end{align*} 
		which implies that 	\begin{eqnarray*} 
			d(e^\lambda;V) 
			& \stackrel{\text{	\cite[Prop.4.3]{BowenHayesLin2021}}}
			{\le} & \notag  2d(e^{\lambda/3};P^{-1/2})
			+d(e^{\lambda/3};Q)
			\\ &	\le  &  2d(2\lambda/3;|\ln P|)+d(\lambda/3;|\ln Q|).
		\end{eqnarray*} 
		Similarly, we obtain 
		\[
		\begin{aligned}
			d(e^\lambda;V^{-1})
			\le  2d(2\lambda/3;|\ln P|)
			+d(\lambda/3;|\ln Q|), 
		\end{aligned}
		\] 
		which shows that 
		\begin{equation}\label{eq:log-product-majorantlemma1}
			\begin{aligned}
				d(\lambda;|\ln V|)
				&=d(e^\lambda;V)+d(e^\lambda;V^{-1})\\
				&\le 4d(2\lambda/3; |\ln P| )+2d(\lambda/3; |\ln Q| ), 
				\qquad \lambda>0.
			\end{aligned}
		\end{equation}	
		For Borel sets $B\subseteq(0,\infty)$, set
		$\nu(B)=\tau(e^{|\ln V|}(B))$.
		Since \[
		\begin{aligned}
			\tau\bigl(|\ln V|^b\bigr)
			&=\int_{0}^{\infty} t^b\,d\nu(t)=\int_{0}^{\infty} \int_{0}^{t} b   \lambda^{b-1}\,d \lambda  
			\,d\nu(t) 
			\\
			&=\int_{0}^{\infty}
			\left(\int_0^\infty b\lambda^{b-1}
			\mathbf 1_{\{\lambda<t\}}\,d\lambda\right)d\nu(t)\\
			&=\int_0^\infty b\lambda^{b-1}
			\left(\int_{(0,\infty)}
			\mathbf 1_{\{\lambda<t\}}\,d\nu(t)\right)d\lambda\\
			&=\int_0^\infty b\lambda^{b-1}\nu(\lambda,\infty)\,d\lambda
			\\
			& =\int_0^\infty b\lambda^{b-1}\tau(e^{|\ln V|}(\lambda,\infty))\,d\lambda
			\\
			&=b\int_0^\infty \lambda^{b-1}
			d(\lambda;|\ln V|)\,d\lambda, 
		\end{aligned}
		\] 
		it follows that 
		\begin{align}\label{intergraldbp}
			d_b(P,Q)^b 
			&\notag \,\,  =	
			\|\ln V\|_{L_b(\M,\tau)}^b 
			=\tau\bigl(|\ln V|^b\bigr)
			=b\int_0^\infty \lambda^{b-1}
			d(\lambda;|\ln V|)\,d\lambda
			\\ & \stackrel{\eqref{eq:log-product-majorantlemma1}}{	\le } 4(3/2)^b\|\ln P\|_{L_b(\M,\tau)}^b
			+2\cdot 3^b\|\ln Q\|_{L_b(\M,\tau)}^b<\infty.
		\end{align}
	\end{proof} 
	
	For $P\in\mathcal P_b$ and $n\in\mathbb N$, define
	\begin{align}\label{defPn}
		P_n:=\exp\!\left((\ln P)e^{|\ln P|}[1/n,n]\right).
	\end{align}
	
	\begin{lemma}\label{lem:log-truncation-lb}
		For every $P\in\mathcal P_b$,
		\begin{equation}\label{eq:log-truncation-lb}
			\ln P_n
			\longrightarrow\ln P
			\quad\text{in }L_b(\M,\tau)\text{ as }n\to\infty,
		\end{equation} 
		and hence in measure. 
	\end{lemma}
	
	\begin{proof}
		By spectral functional calculus,
		\[
		\begin{aligned}
			\left\|\ln P-\ln P_n
			\right\|_{L_b(\M,\tau)}^b
			&=\tau(|\ln P|^b)
			-\tau\!\left(|\ln P|^b e^{|\ln P|}[1/n,n]\right).
		\end{aligned}
		\]
		Since $|\ln P|^b e^{|\ln P|}[1/n,n]\uparrow|\ln P|^b$ and
		$\tau(|\ln P|^b)<\infty$, the right-hand side tends to zero
		by monotone convergence for the trace.  The last assertion follows from 
		\cite[Proposition 4.4.4]{DPS}. 
	\end{proof}

	\begin{lemma}\label{metric}
		The function $d_b$ is a  metric on $\mathcal P_b$. 		
	\end{lemma}	 
	\begin{proof}
		Fix $P,Q\in\mathcal P_b$. Since
		$\ln P_n
		\stackrel{\eqref{defPn}}{=}(\ln P)e^{|\ln P|}[1/n,n]$ and
		$\ln Q_n	\stackrel{\eqref{defPn}}{=}(\ln Q)e^{|\ln Q|}[1/n,n]$,
		Lemma~\ref{lem:log-truncation-lb} gives
		\[
		\ln P_n\longrightarrow\ln P,\qquad
		\ln Q_n\longrightarrow\ln Q
		\qquad\text{in  measure}.
		\]
		By  \cite[Proposition~2.3]{Tikhonov1987},  $P_n^{\pm 1/2} \to P^{\pm 1/2}$ and $Q_n^{\pm 1} \to Q^{\pm 1}$ in measure, which implies that 
		\begin{equation}\label{eq:relative-products-measure} 
			\begin{aligned} 
				V_n:=P_n^{-1/2}Q_nP_n^{-1/2} &  \stackrel{\text{\cite[p.1315]{BowenHayesLin2021}}}{ \longrightarrow}
				V= P^{-1/2}QP^{-1/2},
				\\ 
				V_n^{-1}
				& 	\stackrel{\text{\cite[p.1315]{BowenHayesLin2021}}}{ \longrightarrow} 
				V^{-1}  
			\end{aligned}
			\qquad\text{in measure as }n\to\infty. 
		\end{equation}
		Consequently, for almost every $\lambda>0$,
		\begin{align*}
			d(\lambda;|\ln V_n|)
			& \stackrel{\eqref{eq:log-product-majorant}}{=}	d(e^\lambda;V_n)+d(e^\lambda;V_n^{-1}) 
			\stackrel{\text{	\cite[Lemma~5.21]{BowenHayesLin2021}}}{\longrightarrow } d(e^\lambda;V)+d(e^\lambda;V^{-1})
			\\ & \stackrel{\eqref{eq:log-product-majorant}}{=} 
			d(\lambda; |\ln V|).
		\end{align*}
		Since $|\ln P_n|\le|\ln P|$ and $|\ln Q_n|\le|\ln Q|$, it follows that 
		\[
		\begin{aligned}
			d(\lambda;|\ln V_n|)
			&\le 4d(2\lambda/3;|\ln P_n|)+2d(\lambda/3;|\ln Q_n|)\\
			&\le 4d(2\lambda/3;|\ln P|)+2d(\lambda/3;|\ln Q|) .
		\end{aligned}
		\] 
		By the dominated convergence theorem,  
		\begin{align*}
			d_b(P_n,Q_n)^b
			& 	\stackrel{\eqref{intergraldbp}}{=}
			b\int_0^\infty\lambda^{b-1}d(\lambda;|\ln V_n|)\,d\lambda
			\\ & 	\longrightarrow 
			b\int_0^\infty\lambda^{b-1}d(\lambda;|\ln V|)\,d\lambda
			\stackrel{\eqref{intergraldbp}}{=} 
			d_b(P,Q)^b.
		\end{align*}
		
		Fix $R\in\mathcal P_b$.  For  $n\in\mathbb N$, let 	$\ln R_n
		\stackrel{\eqref{defPn}}{=}(\ln R)e^{|\ln R|}[1/n,n]$ and 
		\begin{align}\label{defen}
			e_n=e^{|\ln P|}[1/n,n]\vee e^{|\ln Q|}[1/n,n]
			\vee e^{|\ln R|}[1/n,n],
		\end{align}
		where $\vee$ denotes the join of projections. Then
		\[
		\begin{aligned}
			\tau(e_n)
			&\le \tau\!\left(e^{|\ln P|}[1/n,n]\right)
			+\tau\!\left(e^{|\ln Q|}[1/n,n]\right)
			+\tau\!\left(e^{|\ln R|}[1/n,n]\right)\\
			&\le n^b\left(
			\|\ln P\|_{L_b(\M,\tau)}^b
			+\|\ln Q\|_{L_b(\M,\tau)}^b
			+\|\ln R\|_{L_b(\M,\tau)}^b
			\right)<\infty.
		\end{aligned}
		\]
		By  the definition of $e_n$, 
		\[
		e_n(\ln P_n)e_n=\ln P_n,\quad
		e_n(\ln Q_n)e_n=\ln Q_n,\quad
		e_n(\ln R_n)e_n=\ln R_n.
		\]
		Thus, $\ln P_n,\ln Q_n,\ln R_n\in(e_n\M e_n)_{\rm sa}$.
		Since $ 
(\ln P_n)(\mathbf1-e_n)=0, 
$ 
 it follows that 
\[
\begin{aligned}
P_n(\mathbf1-e_n)
&=\exp(\ln P_n)(\mathbf1-e_n)\\
&=(\mathbf1-e_n)
  +\sum_{k=1}^{\infty}\frac{(\ln P_n)^k(\mathbf1-e_n)}{k!}\\
&=\mathbf1-e_n,
\end{aligned}
\]   and similarly, 
		\[
		Q_n(\mathbf1-e_n)=R_n(\mathbf1-e_n)=\mathbf1-e_n. 
		\]
This implies that \[
\begin{aligned}
P_n^{-1/2}Q_nP_n^{-1/2}(\mathbf1-e_n)
=P_n^{-1/2}Q_n(\mathbf1-e_n)=P_n^{-1/2}(\mathbf1-e_n)
=\mathbf1-e_n, 
\end{aligned}
\]  and thus, 
\[
\ln(P_n^{-1/2}Q_nP_n^{-1/2})(\mathbf1-e_n)=0.
\]
Hence
\[
d_b(P_n,Q_n)
=\bigl\|e_n\ln(P_n^{-1/2}Q_nP_n^{-1/2})e_n
  \bigr\|_{L_b(e_n\M e_n,\tau|_{e_n\M e_n})}.
\]
The same holds for the pairs $(P_n,R_n)$ and $(Q_n,R_n)$.

		By \cite[Theorem~3.16]{CondeLarotonda2010Finite}, 
		\[
		d_b(P_n,Q_n)=d_b(Q_n,P_n),\qquad
		d_b(P_n,R_n)\le d_b(P_n,Q_n)+d_b(Q_n,R_n).
		\] 
		Passing to the limit as $n\to\infty$, we obtain
		\begin{align}\label{limdbPQ}
			d_b(P,Q)
			& =\lim_{n\to\infty}d_b(P_n,Q_n)
			=\lim_{n\to\infty}d_b(Q_n,P_n)
			=d_b(Q,P),\\
			d_b(P,R)
			&\notag =\lim_{n\to\infty}d_b(P_n,R_n)  \le \lim_{n\to\infty}
			\bigl(d_b(P_n,Q_n)+d_b(Q_n,R_n)\bigr)\\
			&\notag =d_b(P,Q)+d_b(Q,R).
		\end{align}
		Finally, by Lemma~\ref{lem:log-product-majorant},
		$0\le d_b(P,Q)<\infty$ for all $P,Q\in\mathcal P_b$. 
		Moreover,
		\[
		\begin{aligned}
			d_b(P,Q)=0
			\Longleftrightarrow
			\ln(P^{-1/2}QP^{-1/2})=0
			\Longleftrightarrow
			P^{-1/2}QP^{-1/2}={\bf1}
			\Longleftrightarrow P=Q.
		\end{aligned}
		\]
		Thus $d_b$ is a metric on $\mathcal P_b$.  
	\end{proof}

	\begin{lemma}\label{lem:lb-cone-emi}
		For  $P,Q\in\mathcal P_b$,  we have 
		\begin{equation}\label{eq:lb-cone-emi}
			\|\ln P-\ln Q\|_{L_b(\M,\tau)}\le d_b(P,Q).
		\end{equation}
	\end{lemma}
	\begin{proof}
		
		%Let $P_n$ and $Q_n$ be the spectral truncations of $P$ and $Q$, respectively.
		For each $n\in\mathbb N$,  define $e_n$ by \eqref{defen}
		with $R=Q$, so that
		\[
		\tau(e_n)<\infty,\qquad
		\ln P_n,\, \ln Q_n\in(e_n\M e_n)_{\rm sa}.
		\]
		Applying
		\cite[Corollary~3.15 and Theorem~3.16]{CondeLarotonda2010Finite}
		in $e_n\M e_n$, we obtain
		\[
		\|\ln P_n-\ln Q_n\|_{L_b(\M,\tau)}
		\le d_b(P_n,Q_n).
		\]  
		By Lemma~\ref{lem:log-truncation-lb},
		$\ln P_n\to\ln P$ and $\ln Q_n\to\ln Q$ in $L_b(\M,\tau)$.  
		It follows that 
		\begin{align*}
			\|\ln P-\ln Q\|_{L_b(\M,\tau)}
			&=\lim_{n\to\infty}\|\ln P_n-\ln Q_n\|_{L_b(\M,\tau)}\\
			&\le\lim_{n\to\infty}d_b(P_n,Q_n)
			\stackrel{\eqref{limdbPQ}}{=}
			d_b(P,Q).
		\end{align*}
	\end{proof}

	Define 
	the continuous function $\ln^+:[0,\infty)\to[0,\infty)$ by
	\[
	\ln^+(t)=
	\begin{cases}
		0, & 0\le t\le 1,\\
		\ln t, & t>1.
	\end{cases}
	\]
	For $x\in S(\M,\tau)_+$, let $\ln^+x$ be defined by spectral
	functional calculus. If $x$ is invertible in $S(\M,\tau)$, 
	then
	\begin{align}\label{lnVdef}
		\ln x=\ln^+x-\ln^+(x^{-1}).
	\end{align}

	\begin{lemma}\label{lem:positive-lb-complete}
		The metric $d_b$ is  complete  on $\mathcal P_b$.  
	\end{lemma}	
	
	\begin{proof}

		Let $(F_n)\subseteq \mathcal P_b$  be an arbitrary $d_b$-Cauchy sequence.  
		Since
		\[ 
		\|\ln F_n-\ln F_m\|_{L_b(\M,\tau)}
		\stackrel{\eqref{eq:lb-cone-emi}}{\le} d_b(F_n,F_m), 
		\]
		it follows that  there exists  $h\in L_b(\M,\tau)_{\rm sa}$ such that 
		$\ln F_n\to h$ in $L_b(\M,\tau)$. 
		In particular, 
		$\ln F_n\to h$
		in measure \cite[Proposition 4.4.4]{DPS}. 
		Set $F=\exp(h)$.  
		Fix $n\in\mathbb N$. The same argument as in the proof of
		\eqref{eq:relative-products-measure}   gives  
		\begin{align*}
			\ln(F_n^{-1/2}F_mF_n^{-1/2})
			& 
			\stackrel{ \eqref{lnVdef} }{=} \ln^+(F_n^{-1/2}F_mF_n^{-1/2})
			-\ln^+   (F_n^{1/2}F_m^{-1}F_n^{1/2}) 
			\\ & \longrightarrow \ln(F_n^{-1/2}FF_n^{-1/2})
			\qquad\text{in measure as }m\to\infty.
		\end{align*}
		Fatou's lemma \cite[Theorem~3.5(i)]{FackKosaki1986} gives
		\[ 
		\begin{aligned}
			d_b(F_n,F)^b
			&\stackrel{\eqref{defdbPQ}}{=}
			\norm{\ln(F_n^{-1/2}FF_n^{-1/2}) }_{L_b(\M,\tau)}^b
			=
			\tau\!\left(\left|\ln(F_n^{-1/2}FF_n^{-1/2})\right|^b\right)\\
			&\,\, \le \liminf_{m\to\infty}
			\tau\!\left(\left|\ln(F_n^{-1/2}F_mF_n^{-1/2})\right|^b\right)
			=\liminf\limits_{m\to\infty}d_b(F_n,F_m)^b
			\longrightarrow0\qquad n\to\infty,
		\end{aligned}
		\] 	 
		i.e., $	d_b(F_n,F)\to 0$ as $n\to\infty$. 
	\end{proof}

	\begin{lemma}\label{lem:positive-lb-metric} 
		The union
\[
\bigcup_{\substack{e\in\mathcal P(\M)\\ \tau(e)<\infty}}
\left\{
\exp_{\M}(h): h\in(e\M e)_{\rm sa}    
\right\}
\]
is dense in $(\mathcal P_b,d_b)$.   
Here $\exp_{\M}(h)=\exp_{e\M e}(h)+(\mathbf1-e)$.  
	\end{lemma}
	
	\begin{proof}
		For every $e\in\mathcal P(\M)$ with $\tau(e)<\infty$ and every
		$h\in(e\M e)_{\rm sa}$, we have
		\[
		\|h\|_{L_b(\M,\tau)}^b
		=\tau(|h|^b)
		\le \|h\|_\M^b\tau(e)<\infty.
		\]
		Thus $\exp_\M(h)\in\mathcal P_b =\{\exp(k):k\in L_b(\M,\tau)_{\rm sa}\}.$
		
		Conversely, fix $P\in\mathcal P_b$. For $n\in\mathbb N$, let
		$e_n=e^{|\ln P|}[1/n,n]$ and 
		$
		P_n=\exp_\M\!\left((\ln P)e_n\right).
		$
		Since $\tau(e_n)<\infty$ and $(\ln P)e_n\in(e_n\M e_n)_{\rm sa}$,
		it follows that  $$P_n \in 
	\bigcup_{\substack{e\in\mathcal P(\M) \\ \tau(e)<\infty}}
			\left\{\exp_{\M}(h):h\in(e\M e)_{\rm sa}\right\}
		.$$	
		Since 
		\[
		\begin{aligned}
			P_n^{-1/2}PP_n^{-1/2}
			&=\exp_\M \!\left(-\tfrac12\ln P_n\right)
			\exp_\M(\ln P)
			\exp_\M\!\left(-\tfrac12\ln P_n\right)\\
			&=\exp_\M(\ln P-\ln P_n),
		\end{aligned}
		\]
		it follows that 
		\begin{align*}
			d_b(P_n,P)^b & \stackrel{\eqref{defdbPQ}}{=} 	\tau\!\left(\left|\ln(P_n^{-1/2}PP_n^{-1/2})\right|^b\right) =
			\tau
			\left(
			\left|
			\ln P-\ln P_n
			\right|
			^b
			\right)\\ &  \,\, =
			\|\ln P-\ln P_n\|_{L_b(\M,\tau)}^b
			\overset{\eqref{eq:log-truncation-lb}}{\longrightarrow}  0
			\qquad(n\to\infty).
		\end{align*}
	\end{proof}

	\begin{lemma}\label{lem:positive-lb-cone} 
		The following are true: 
		\begin{enumerate}
			\item   For every invertible $g\in S(\M,\tau)$ with
			$\ln|g|\in L_b(\M,\tau)$, the map
			\[
			\mathcal P_b\longrightarrow\mathcal P_b,\qquad P\longmapsto gPg^*
			\]
			is a surjective isometry.  
			\item   For $P,Q\in\mathcal P_b$, the operator
\[
m=P^{1/2}(P^{-1/2}QP^{-1/2})^{1/2}P^{1/2}
\]
is a midpoint of $P$ and $Q$ in $\mathcal P_b$, that is,  
\[
d_b(P,m)=d_b(m,Q)=\tfrac12 d_b(P,Q).
\]
Moreover, for every $R\in\mathcal P_b$,\begin{equation}\label{eq:lb-cone-midpoint}
				d_b(R,m)^b+2^{-b}d_b(P,Q)^b
				\le \tfrac12\bigl(d_b(R,P)^b+d_b(R,Q)^b\bigr).
			\end{equation} 
		\end{enumerate}	
		%For $P,Q\in\mathcal P_b$, the path	\[		\gamma(t)=P^{1/2}(P^{-1/2}QP^{-1/2})^tP^{1/2}	\qquad(0\le t\le1)	\]	is a geodesic from $P$ to $Q$. 
		
	\end{lemma}
	
	\begin{proof}
		(1)	We first show that $P\mapsto gPg^*$ maps $\mathcal P_b=\{\exp(k):k\in L_b(\M,\tau)_{\rm sa}\}$ onto
		itself. Let $g=u|g|$ be the polar decomposition of $g$.
		Since $g$ is invertible in $S(\M,\tau)$, the identities
		$g(u^*u)=g$ and $(uu^*)g=g$ give $u^*u=uu^*={\bf1}$.
		Thus $u\in\U(\M)$.  	
		Since $\ln(|g|^{-2})=-2\ln|g|\in L_b(\M,\tau)$ and
		$\ln P\in L_b(\M,\tau)$, Lemma~\ref{lem:log-product-majorant} gives
		\[
		\ln(|g|P|g|) 	=\ln\!\left((|g|^{-2})^{-1/2}P(|g|^{-2})^{-1/2}\right) \in L_b(\M,\tau)_{\rm sa}.
		\]
		Thus, by spectral functional calculus and $u\in\U(\M)$, we have 
		\[
		\ln(gPg^*)=u\ln(|g|P|g|)u^*\in L_b(\M,\tau)_{\rm sa},
		\]
		so $gPg^*\in\mathcal P_b$.
		
		The same argument with $g$ replaced by $g^{-1}$ shows that
		$g^{-1}P(g^{-1})^*\in\mathcal P_b$ for every $P\in\mathcal P_b$.
		Since
		\[
		g\bigl(g^{-1}P(g^{-1})^*\bigr)g^*=P,
		\]
		it follows that 	the map $P\mapsto gPg^*$ is surjective.
		
		To prove that $d_b(gPg^*,gQg^*)=d_b(P,Q)$ for
		$P,Q\in\mathcal P_b$, set
		\[
		U=( gPg^* )^{-1/2}gP^{1/2}.
		\]
		The operator $U$ is invertible in $S(\M,\tau)$, and
		\[
		UU^*
		=(gPg^*)^{-1/2}gPg^*( gPg^* )^{-1/2}
		={\bf1}.
		\]
		Thus $U^*=U^{-1}$ and $U\in\U(\M)$. Since
		$UP^{-1/2}=(gPg^* )^{-1/2}g$,  it follows that
		\begin{align}\label{UpgU}
			(gPg^* )^{-1/2}(gQg^*)(gPg^*)^{-1/2}
			=(UP^{-1/2})Q(UP^{-1/2})^*
			=U(P^{-1/2}QP^{-1/2})U^*.
		\end{align}
		By spectral functional calculus and unitary invariance of the
		$L_b(\M,\tau)$ norm,
		\begin{align}\label{isometrydb}
			d_b(gPg^*,gQg^*)
			& \notag \stackrel{\eqref{defdbPQ}}{=}  \left\|\ln\!\left((gPg^*)^{-1/2}(gQg^*)(gPg^*)^{-1/2}\right)
			\right\|_{L_b(\M,\tau)}\\
			& \notag \stackrel{\eqref{UpgU}}{=}\left\|U\ln(P^{-1/2}QP^{-1/2})U^*
			\right\|_{L_b(\M,\tau)}\\
			&\,\, =\left\|\ln(P^{-1/2}QP^{-1/2})\right\|_{L_b(\M,\tau)}
			\stackrel{\eqref{defdbPQ}}{=}  d_b(P,Q).
		\end{align}
		
		(2)
		To prove \eqref{eq:lb-cone-midpoint}, fix $P,Q,R\in\mathcal P_b$
		and define
		\[
		\gamma(t)=P^{1/2}(P^{-1/2}QP^{-1/2})^tP^{1/2}
		\qquad(0\le t\le1).
		\]
		By  Lemma~\ref{lem:log-product-majorant},
		\[
		\ln\bigl((P^{-1/2}QP^{-1/2})^t\bigr)
		=t\ln(P^{-1/2}QP^{-1/2})\in L_b(\M,\tau)_{\rm sa}.
		\]
		Thus $(P^{-1/2}QP^{-1/2})^t\in\mathcal P_b$. Since
		$\ln(|P^{1/2}|)= \ln(P^{1/2})=\tfrac12\ln P\in L_b(\M,\tau)$, it follows from part~(1)  that 
		\begin{align}\label{gammatin}
			\gamma(t)\in\mathcal P_b.
		\end{align} In particular, we have $\gamma(0)=P$ and $\gamma(1)=Q$.
		For $s,t\in[0,1]$,  
		we obtain
		\begin{align}\label{dbst}
			d_b(\gamma(s),\gamma(t))
			& \notag \stackrel{\eqref{isometrydb}}{=}  d_b\bigl((P^{-1/2}QP^{-1/2})^s,
			(P^{-1/2}QP^{-1/2})^t\bigr)\\
			& \notag 
			\stackrel{\eqref{defdbPQ}}{=} \left\|\ln\!\left(
			(P^{-1/2}QP^{-1/2})^{-s/2}
			(P^{-1/2}QP^{-1/2})^t
			(P^{-1/2}QP^{-1/2})^{-s/2}
			\right)\right\|_{L_b(\M,\tau)} 
			\\
			& \notag \,\, =\left\|\ln\left( (P^{-1/2}QP^{-1/2})^{t-s} 
			\right)\right\|_{L_b(\M,\tau)} 
			\\ &  \notag \,\, 	= 
			|s-t|\,\|\ln(P^{-1/2}QP^{-1/2})\|_{L_b(\M,\tau)}\\
			&
			\stackrel{\eqref{defdbPQ}}{=}
			|s-t|\,d_b(P,Q).
		\end{align}
		Hence $\gamma$ is a geodesic from $P$ to $Q$, and
		\[
		m=\gamma(1/2)
		=P^{1/2}(P^{-1/2}QP^{-1/2})^{1/2}P^{1/2} \stackrel{\eqref{gammatin}}{\in}  \mathcal P_b
		\]
		satisfies 
		\begin{align}\label{dbpmQ}
			d_b(P,m)=d_b(m,Q)	\stackrel{\eqref{dbst}}{=}\tfrac12d_b(P,Q).
		\end{align}

		Since $mP^{-1}m=Q$, it follows  that 
		\begin{align}\label{QPrelationm}
			\ln(m^{-1/2}Qm^{-1/2})=-\ln(m^{-1/2}Pm^{-1/2}).
		\end{align}
		Since 
		$d_b(P, m)=d_b(m,P)=\tfrac12 d_b(P,Q)$, it follows that  
		\begin{eqnarray*}
			& 	&  d_b(R,m)^b+2^{-b}d_b(P,Q)^b 
			\stackrel{\eqref{dbpmQ}}{=}
			d_b(m,R)^b+d_b(m,P)^b\\
			&\overset{\eqref{defdbPQ}}{=} & 
			\bigl\|\ln(m^{-1/2}Rm^{-1/2})\bigr\|_{L_b(\M,\tau)}^b
			+\bigl\|\ln(m^{-1/2}Pm^{-1/2})\bigr\|_{L_b(\M,\tau)}^b\\ 
			&
			\stackrel{\text{ 
					\cite[Thm.5.2]{FackKosaki1986}}}{ \leq }
			&
			\tfrac12\Bigl(
			\|\ln(m^{-1/2}Rm^{-1/2})+\ln(m^{-1/2}Pm^{-1/2})\|_{L_b(\M,\tau)}^b\\
			& \hspace{7em}  + &
			\|\ln(m^{-1/2}Rm^{-1/2})-\ln(m^{-1/2}Pm^{-1/2})\|_{L_b(\M,\tau)}^b
			\Bigr)
			\\ 
			&
			\stackrel{\eqref{QPrelationm}}{ = } 
			&
			\tfrac12\Bigl(
			\|\ln(m^{-1/2}Rm^{-1/2})-\ln(m^{-1/2}Qm^{-1/2})\|_{L_b(\M,\tau)}^b\\
			& \hspace{7em}  + & 
			\|\ln(m^{-1/2}Rm^{-1/2})-\ln(m^{-1/2}Pm^{-1/2})\|_{L_b(\M,\tau)}^b
			\Bigr)\\
			&\overset{\eqref{eq:lb-cone-emi}}{\le} & 
			\tfrac12\Bigl(
			d_b(m^{-1/2}Rm^{-1/2},m^{-1/2}Qm^{-1/2})^b\\
			& \hspace{7em}  + &
			d_b(m^{-1/2}Rm^{-1/2},m^{-1/2}Pm^{-1/2})^b
			\Bigr)\\
			&
			\stackrel{\eqref{isometrydb}}{=} &
			\tfrac12\bigl(d_b(R,Q)^b+d_b(R,P)^b\bigr).
		\end{eqnarray*}
	\end{proof}
	
	\begin{corollary}\label{cor:positive-lb-fixed-point}
		Every isometric group action on $(\mathcal P_b,d_b)$ with a
		bounded orbit has a fixed point.
	\end{corollary}
	
	\begin{proof}
		Let $G$ act by isometries on $(\mathcal P_b,d_b)$.
		Choose $P_0\in\mathcal P_b$ such that its orbit
		$\mathcal O=\{g\cdot P_0:g\in G\}$ is bounded.
		Set
		\begin{align}\label{defr}
			r:=\inf\limits_{R\in\mathcal P_b}
			\sup\limits_{Q\in\mathcal O}d_b(R,Q).
		\end{align}
		We will show that there is a unique $P\in\mathcal P_b$ such that
		\[
		\sup\limits_{Q\in\mathcal O}d_b(P,Q)=r.
		\]

		Choose a sequence $(P_n)$ in $\mathcal P_b$ such that
		\begin{align}\label{defrn}
			r_n:=\sup\limits_{Q\in\mathcal O}d_b(P_n,Q)\longrightarrow r.
		\end{align}
		For $n,k\in\mathbb N$, let $m_{n,k}  \in\mathcal P_b $ be the midpoint of $P_n$
		and $P_k$ given by Lemma~\ref{lem:positive-lb-cone}(2).
		For every $Q\in\mathcal O$, we have
		\[
		\begin{aligned}
			d_b(m_{n,k},Q)^b+2^{-b}d_b(P_n,P_k)^b
			&\overset{\eqref{eq:lb-cone-midpoint}}{\le}
			\tfrac12\bigl(d_b(P_n,Q)^b+d_b(P_k,Q)^b\bigr)\\
			&
			\stackrel{\eqref{defrn}}{\le}  \tfrac12(r_n^b+r_k^b).
		\end{aligned}
		\]
		Taking the supremum over $Q\in\mathcal O$, we obtain
		\[
		\begin{aligned}
			r^b+2^{-b}d_b(P_n,P_k)^b
			&
			\stackrel{\eqref{defr}}{\le} 
			\left(\sup\limits_{Q\in\mathcal O}d_b(m_{n,k},Q)\right)^b
			+2^{-b}d_b(P_n,P_k)^b\\
			&\,\, =
			\sup\limits_{Q\in\mathcal O}d_b(m_{n,k},Q)^b
			+2^{-b}d_b(P_n,P_k)^b\\
			&\,\, \le \tfrac12(r_n^b+r_k^b).
		\end{aligned}
		\]
		Since $r_n\to r$, the estimate
		\[
		0\le d_b(P_n,P_k)^b
		\le 2^{b-1}(r_n^b+r_k^b-2r^b)
		\longrightarrow 0
		\qquad(n,k\to\infty)
		\]
		shows that $(P_n)$ is $d_b$-Cauchy.
		By
		Lemma~\ref{lem:positive-lb-complete},  $(P_n)$ converges to some
		$P\in\mathcal P_b$.
		The triangle inequality gives
		\[
		r	\stackrel{\eqref{defr}}{\le} 
		\sup\limits_{Q\in\mathcal O}d_b(P,Q)
		\stackrel{\eqref{defrn}}{\le}   d_b(P,P_n)+r_n\longrightarrow r,
		\]
		so 	\begin{align*}%\label{supdbPQ=r}
			\sup\limits_{Q\in\mathcal O}d_b(P,Q)=r.	 
		\end{align*}

		To prove uniqueness of $P$, suppose that there is  $S\in\mathcal P_b$ such that  	$
		\sup\limits_{Q\in\mathcal O}d_b(S,Q)=r
		\stackrel{\eqref{defr}}{=}  \inf\limits_{R\in\mathcal P_b}
		\sup\limits_{Q\in\mathcal O}d_b(R,Q).
		$   Let $m$ be the midpoint of $P$ and $S$ given by
Lemma~\ref{lem:positive-lb-cone}(2). 
For each $Q\in\mathcal O$,
		we have $d_b(P,Q)\le r$ and $d_b(S,Q)\le r$. By symmetry of $d_b$
		and \eqref{eq:lb-cone-midpoint}, 
		\[
		\begin{aligned}
			d_b(m,Q)^b+2^{-b}d_b(P,S)^b
			\le \tfrac12\bigl(d_b(P,Q)^b+d_b(S,Q)^b\bigr)\le \tfrac12(r^b+r^b)=r^b.
		\end{aligned}
		\]
		Taking the supremum over $Q\in\mathcal O$ gives
		\[
		\sup\limits_{Q\in\mathcal O}d_b(m,Q)^b
		+2^{-b}d_b(P,S)^b\le r^b.
		\]
		Since $m\in\mathcal P_b$,  it follows that 
		\[
		r	\stackrel{\eqref{defr}}{=}  \inf\limits_{R\in\mathcal P_b}\sup\limits_{Q\in\mathcal O}d_b(R,Q)
		\le \sup\limits_{Q\in\mathcal O}d_b(m,Q).
		\]
		Hence
		\[
		r^b+2^{-b}d_b(P,S)^b
		\le \sup\limits_{Q\in\mathcal O}d_b(m,Q)^b
		+2^{-b}d_b(P,S)^b
		\le r^b, 
		\]
		which implies that  $d_b(P,S)=0$, i.e.,  $P=S$.

		For each group element $g$, the action preserves
		$\mathcal O$ and
		\[
		\sup\limits_{Q\in\mathcal O}d_b(g\cdot P,Q)
		=\sup\limits_{Q\in\mathcal O}d_b(P,g^{-1}\cdot Q)=r.
		\]
		By uniqueness of the minimizer, $g\cdot P=P$. 
	Thus $P$ is a fixed point of the action of $G$ on
		$(\mathcal P_b,d_b)$. 		
		%For each $g\in G$, the map $Q\mapsto g^{-1}\cdot Q$ is a	bijection of $\mathcal O$ onto itself. Since the action is	isometric, it follows that 	\[	\sup\limits_{Q\in\mathcal O}d_b(g\cdot P,Q)		=\sup\limits_{Q\in\mathcal O}d_b(P,g^{-1}\cdot Q)	=\sup\limits_{Q'\in\mathcal O}d_b(P,Q')	\stackrel{\eqref{supdbPQ=r}}{=}	r.	\]	Since $P$ is the unique point in $\mathcal P_b$ satisfying	$\sup\limits_{Q\in\mathcal O}d_b(P,Q)=r$,  	it follows that  $g\cdot P=P$ for every $g\in G$.
	\end{proof}

	\subsection{Implementers in sums of noncommutative $L_p$-spaces} 
	Let $\A$ be a $C^*$-subalgebra of $\M$, and let
	$\delta:\A\to S_0(\M,\tau)$ be a derivation.
	In this subsection, we aim to  give a sufficient condition
	for $\delta$ to admit an implementer  in
	$L_a(\M,\tau)+L_b(\M,\tau)$, where $0<a<b<\infty$, see Lemma~\ref{lem:sum-implementer} below.

%In this subsection, we give a sufficient condition on the singular values of a derivation for it to admit an implementer in $L_a(\M,\tau)+L_b(\M,\tau)$.  We first use Corollary~\ref{cor:positive-lb-fixed-point} to construct an implementer in $S_0(\M,\tau)$ and then use approximation to obtain one in the sum space. 

	For $s\ge0$, the inverse hyperbolic sine is given by
	\cite[Eq.~(4.37.16)]{DLMF}
	\[
	\operatorname{arcsinh}(s)=\ln\!\left(s+\sqrt{1+s^2}\right).
	\]

	Write $\mathcal R=\mathbb M_2(\M)$ and $\sigma=\Tr_2\otimes\tau$,
	where $\Tr_2$ is the unnormalized matrix trace on $\mathbb M_2(\mathbb C)$. 	
We begin with a calculation for upper triangular $2\times2$ matrices. 
	\begin{lemma}\label{lem:shear-log}
		Let $0<b<\infty$ and $c\in S(\M,\tau)$. Set
		\[
		n_c=\begin{pmatrix}{\bf1}&c\\0&{\bf1}\end{pmatrix}
		\in S(\mathcal R,\sigma).
		\]
		Then
		\begin{equation}\label{eq:shear-log-bound}
			\sigma\!\left(\bigl|\ln|n_c|\bigr|^b\right)
			=2\tau\!\left(\operatorname{arcsinh}(|c|/2)^b\right).
		\end{equation}
	\end{lemma}
	
	\begin{proof}
		For $s\ge0$, the eigenvalues of
		\[
		\begin{pmatrix}1&0\\s&1\end{pmatrix}
		\begin{pmatrix}1&s\\0&1\end{pmatrix}
		=\begin{pmatrix}1&s\\s&1+s^2\end{pmatrix}
		\]
		are $\bigl(\sqrt{1+s^2/4}\pm s/2\bigr)^2$. Thus the singular
		values of the scalar matrix $\begin{pmatrix}1&s\\0&1\end{pmatrix}$
		are
		\[
		\sqrt{1+s^2/4}\pm s/2
		=\exp\!\left(\pm\operatorname{arcsinh}(s/2)\right).
		\]
		Hence
		\begin{align}\label{lnmatrix}
			\left|\ln\left|\begin{pmatrix}1&s\\0&1\end{pmatrix}\right|\right|
			=
			\begin{pmatrix}
				\operatorname{arcsinh}(s/2)&0\\
				0&\operatorname{arcsinh}(s/2)
			\end{pmatrix}.
		\end{align}
		
		Let $c=v|c|$ be the polar decomposition of $c$. Since $c=(vv^*) c(v^*v)$,  it follows that 
		\[
		\begin{pmatrix}
			vv^*&0\\
			0&v^*v
		\end{pmatrix}  n_c=
		n_c \begin{pmatrix}
			vv^*&0\\
			0&v^*v
		\end{pmatrix}
		=\begin{pmatrix}
			vv^*&c\\
			0&v^*v
		\end{pmatrix}.  
		\]
		Since $c\eta=0$ for $\eta\in\ker c$, it follows that  $n_c(\xi,\eta)=(\xi,\eta)$ for $\xi\in\ker c^*$ and $\eta\in\ker c$, i.e., 
		$n_c$ acts as the identity on
		$\ker c^*\oplus\ker c$. Here  $\ker c$ denotes the kernel of  $c$,
		and $\oplus$ denotes  the algebraic direct sum.
		Moreover,
		\[
		\begin{pmatrix}v^*&0\\0&v^*v\end{pmatrix}
		n_c
		\begin{pmatrix}v&0\\0&v^*v\end{pmatrix}
		=\begin{pmatrix}v^*v &|c|\\0&v^*v\end{pmatrix}.
		\]
		Applying  identity \eqref{lnmatrix} by spectral functional calculus for $|c|$
		on $v^*vH$, we obtain
		\[
		\left|\ln\left|\begin{pmatrix}v^*v&|c|\\0&v^*v\end{pmatrix}\right|\right|
		=
		\begin{pmatrix}
			\operatorname{arcsinh}(|c|/2)&0\\
			0&\operatorname{arcsinh}(|c|/2)
		\end{pmatrix}
		\quad\text{on }v^*vH\oplus v^*vH.
		\] 
		Since $v^*v$ is the projection onto $(\ker c)^\perp$ and
		$\operatorname{arcsinh}(0)=0$, it follows  that    the positive operator
		$\operatorname{arcsinh}(|c|/2)$ has left and right
		support projections both equal to $v^*v$.  
		We obtain
		the following equality on $H\oplus H$, 
		\[
		\begin{aligned}
			\bigl|\ln|n_c|\bigr|
			&=
			\operatorname{diag}(v,v^*v)
			\begin{pmatrix}
				\operatorname{arcsinh}(|c|/2)&0\\
				0&\operatorname{arcsinh}(|c|/2)
			\end{pmatrix}
			\operatorname{diag}(v^*,v^*v)\\
			&=
			\begin{pmatrix}
				v\operatorname{arcsinh}(|c|/2)v^*&0\\
				0&\operatorname{arcsinh}(|c|/2)
			\end{pmatrix}. 
		\end{aligned}
		\] 
		Since $v$ restricts to a unitary from $(v^*v)H$ onto $(vv^*)H$,
		functional calculus gives
		\[
		\bigl(v\operatorname{arcsinh}(|c|/2)v^*\bigr)^b
		=v\bigl(\operatorname{arcsinh}(|c|/2)\bigr)^b v^*.
		\] 
		Since \begin{align*}
			\tau\left(   
			v\operatorname{arcsinh}(|c|/2)^b v^*
			\right) &=
			\tau\left(   
			v \left( \operatorname{arcsinh}(|c|/2)^b
			\right)^{\frac{1}{2}} 
			\left( \operatorname{arcsinh}(|c|/2)^b
			\right)^{\frac{1}{2}} 
			v^*
			\right) \\ & =
			\tau\left(   
			\left( \operatorname{arcsinh}(|c|/2)^b
			\right)^{\frac{1}{2}}  v^* v
			\left( \operatorname{arcsinh}(|c|/2)^b
			\right)^{\frac{1}{2}} 
			\right)
			\\
			\\ & 
			=\tau\left(   
			\operatorname{arcsinh}(|c|/2)^b
			\right), 
		\end{align*}
		it follows that 
		\[
		\begin{aligned}
			\sigma\!\left(\bigl|\ln|n_c|\bigr|^b\right)
			&=
			\tau\!\left(v\operatorname{arcsinh}(|c|/2)^b v^*\right)
			+\tau\!\left(\operatorname{arcsinh}(|c|/2)^b\right)\\
			&=2\tau\!\left(\operatorname{arcsinh}(|c|/2)^b\right),
		\end{aligned}
		\]
		which proves \eqref{eq:shear-log-bound}. 
	\end{proof} 
	
We use the matrix identity \eqref{eq:shear-log-bound} and the
fixed-point result in Corollary~\ref{cor:positive-lb-fixed-point}
to give a sufficient condition for a derivation
$\delta:\A\to S(\M,\tau)$ to admit an implementer in $S_0(\M,\tau)$.

	\begin{lemma}\label{lem:measurable-implementer}
		Let $\A\subseteq\M$ be a unital $C^*$-subalgebra with the
		same identity as $\M$, and let $2\le b<\infty$.
		Suppose that a derivation $\delta:\A\to S(\M,\tau)$ satisfies
		\begin{equation}\label{eq:logarithmic-orbit}
			\sup\limits_{u\in\U(\A)}
			\tau\!\left(\operatorname{arcsinh}(|\delta(u)|/2)^b\right)
			<\infty.
		\end{equation}
		Then
		$\delta=\delta_T$ for some $T\in S_0(\M,\tau)$. 
	\end{lemma}
	
	\begin{proof}

		Define
		\[
		\pi:\A\longrightarrow S(\mathcal R,\sigma),
		\qquad
		a\longmapsto
		\begin{pmatrix}a&\delta(a)\\0&a\end{pmatrix}.
		\]
		The Leibniz rule of $\delta$ gives $\pi(ab)=\pi(a)\pi(b)$ for $a,b\in\A$
		and $\delta({\bf1})=0$. Hence $\pi$ is a unital homomorphism.
		For $u\in\U(\A)$,  $\operatorname{diag}(u,u)$ is unitary in $\mathcal R$.

		We first show that there exists 
		$P\in\mathcal P_b(\mathcal R,\sigma)
		=\bigl\{\exp(h):h\in L_b(\mathcal R,\sigma)_{\rm sa}\bigr\}$
		such that 
		\[
		\pi(u)P\pi(u)^*=P
		\quad\text{for all }u\in\mathcal U(\mathcal A).
		\]
		With $n_c$ as in Lemma~\ref{lem:shear-log}
		and $c=\delta(u)u^*\in S(\M,\tau)$, we have 
		\[
		\begin{aligned}
			n_{\delta(u)u^*}\operatorname{diag}(u,u)
			&=
			\begin{pmatrix}{\bf1}&\delta(u)u^*\\0&{\bf1}\end{pmatrix}
			\begin{pmatrix}u&0\\0&u\end{pmatrix}\\
			&=
			\begin{pmatrix}u&\delta(u)u^*u\\0&u\end{pmatrix}
			=
			\begin{pmatrix}u&\delta(u)\\0&u\end{pmatrix}
			=\pi(u).
		\end{aligned}
		\]
		In particular, 	 
		\begin{align}\label{Piuunitary}
			|\pi(u)|
			=\operatorname{diag}(u^*,u^*)\,
			|n_{\delta(u)u^*}|\,
			\operatorname{diag}(u,u)
		\end{align}
		and 
		\begin{align}\label{deltauunitary}
			\bigl|\delta(u)u^*\bigr|
			& 
			\notag =\left((\delta(u)u^*)^*\delta(u)u^*\right)^{1/2}
			=\left(u\delta(u)^*\delta(u)u^*\right)^{1/2}\\
			&=u\left(\delta(u)^*\delta(u)\right)^{1/2}u^*
			=u|\delta(u)|u^*. 
		\end{align} 
		Thus, 
		\[
		\begin{aligned}
			\sigma\!\left(\bigl|\ln|\pi(u)|\bigr|^b\right)
			&
			\stackrel{\eqref{Piuunitary} }{=}
			\sigma\!\left(
			\operatorname{diag}(u^*,u^*)\,
			\bigl|\ln|n_{\delta(u)u^*}|\bigr|^b\,
			\operatorname{diag}(u,u)
			\right)\\
			&\,
			=
			\sigma\!\left(\bigl|\ln|n_{\delta(u)u^*}|\bigr|^b\right)
			\overset{\eqref{eq:shear-log-bound}}{=}
			2\tau\!\left(\operatorname{arcsinh}(|\delta(u)u^*|/2)^b\right)\\
			&
			\stackrel{\eqref{deltauunitary}}{=}
			2\tau\!\left(\operatorname{arcsinh}(|\delta(u)|/2)^b\right). 
		\end{aligned}
		\] 
		By assumption \eqref{eq:logarithmic-orbit}, we have  $\ln|\pi(u)|\in L_b(\mathcal R,\sigma)$ for every $u\in\U(\A)$. 
		By 
		Lemma~\ref{lem:positive-lb-cone}(1), for each $u\in\U(\A)$, 
		the map $Q\mapsto\pi(u)Q\pi(u)^*$ is a surjective isometry of
		$\mathcal P_b(\mathcal R,\sigma)$. Since for for every $u, w\in\U(\A)$,  
		$
		\pi(uw) =\pi(u)\pi(w) 
		$
		and  $\pi({\bf1})$ is the identity of $\mathcal R$,  it follows that  	
		the maps
		$Q\mapsto\pi(u)Q\pi(u)^*$ define an isometric action of
		$\U(\A)$ on $\mathcal P_b(\mathcal R,\sigma)$.

		For $u\in\U(\A)$, write $\pi(u)=v|\pi(u)|$ for its polar
		decomposition. 
		Since $\pi(u)$ is invertible in $S(\mathcal R,\sigma)$, 
		it follows that  $v$  is unitary in $\mathcal R$. 
		Hence, 
		\begin{align*} 
			d_b({\bf1},\pi(u)\pi(u)^*)
			& 	\stackrel{\eqref{defdbPQ}}{=}	\left\|\ln(\pi(u)\pi(u)^*)\right\|_{L_b(\mathcal R,\sigma)}
			=\left\|
			v \ln (  |\pi(u)|^2 ) 
			v^* 
			\right\|_{L_b(\mathcal R,\sigma)}
			\\ & 	\,\, =2\left\|\ln|\pi(u)|\right\|_{L_b(\mathcal R,\sigma)}, 
		\end{align*}
		which implies that  the orbit 
		$
		\bigl\{\pi(u)\pi(u)^*:u\in\U(\A)\bigr\}
		$ 
		of ${\bf1}$ is bounded.  
		By
		Corollary~\ref{cor:positive-lb-fixed-point}, there exists
		\[
		P=P^*=\begin{pmatrix}c&z\\z^*&d\end{pmatrix}
		\in\mathcal P_b(\mathcal R,\sigma)
		\quad\text{such that}\quad
		\pi(u)P\pi(u)^*=P
		\quad\text{for all }u\in\mathcal U(\mathcal A), 
		\] 
		where $c,d,z\in S(\M,\tau)$, $c,d\ge0$.   	In particular,  
		the lower-right and upper-right entries of
		$\pi(u)P\pi(u)^*=P$ give
		\begin{align}\label{udu*=d}
			udu^*=d,\qquad uz+\delta(u)d=zu.
		\end{align}
		
		We now show that  $z\in S_0(\M,\tau)$ and   $d$ is invertible in $S(\M,\tau)$.  For $t>0$, we have
		\[
		|t-1|\le \max\{t,t^{-1}\}-1=e^{|\ln t|}-1.
		\]
		Thus, for every $\varepsilon>0$, the inequality $|t-1|>\varepsilon$
		implies $|\ln t|>\ln(1+\varepsilon)$. By spectral functional calculus
		and $\ln P\in L_b(\mathcal R,\sigma)_{sa}$, we obtain 
		\[
		\sigma\!\left(e^{|P-{\bf1}|}(\varepsilon,\infty)\right)
		\le
		\sigma\!\left(e^{|\ln P|}(\ln(1+\varepsilon),\infty)\right)
		<\infty.
		\]
		Hence $P-{\bf1}\in S_0(\mathcal R,\sigma)$, and so,  $z,d-{\bf1}\in S_0(\M,\tau)$.
		Since $\operatorname{diag}(0,
		e^d\{0\} 
		)P
		\operatorname{diag}(0,
		e^d\{0\} 
		)=0$,  it follows that 
		\[
		P^{1/2}\operatorname{diag}(0, 	e^d\{0\} )=0,  
		\]
		which implies that    $	P^{1/2} P^{-1/2} \operatorname{diag}(0, 	e^d\{0\} )
		=
		\operatorname{diag}(0, 	e^d\{0\} )=0$, i.e., $ e^d\{0\} =0$. 
		Since $\ker d=\{0\}$, define $f(d)$ by Borel functional calculus,
		where $f(t)=t^{-1}$ for $t>0$ and $f(0)=0$. We have   \[
		\tau\!\left(e^{f(d)}(2,\infty)\right)
		=\tau\!\left(e^d(0,1/2)\right)
		\le \tau\!\left(e^{|d-{\bf1}|}(1/2,\infty)\right)
		<\infty.
		\]
		Thus $f(d)\in S(\M,\tau)$. Since $tf(t)=1$ for $t>0$ and
		$e^d(0,\infty)={\bf1}$, functional calculus gives
		\[
		df(d)=f(d)d={\bf1}.
		\]
		Hence $d$ is invertible in $S(\M,\tau)$, with $d^{-1}=f(d)$.

		By \cite[Proposition 2.4.4]{DPS}, 
		$zd^{-1}\in S_0(\M,\tau)$.
		For $u\in\U(\A)$, 
		\eqref{udu*=d}  implies that  $d^{-1}$ commutes with $u$, and so, 
		\[
		\delta(u)
		\stackrel{\eqref{udu*=d}}{=}
		(zu-uz)d^{-1}=(zd^{-1})u-u(zd^{-1}). 
		\] 
		Define $T=zd^{-1}$. Then $\delta(u)=\delta_T(u)$ for every
		$u\in\U(\A)$. Since $\A=\operatorname{span}_{\mathbb C}\U(\A)$
		\cite[p.~414]{RussoDye1966}, it follows 
		that $\delta=\delta_T$ on $\A$.
	\end{proof}

	For $0<a<b<\infty$ and $y\in L_a(\M,\tau)+L_b(\M,\tau)$,
	the sum quasi-norm is
	\[
	\|y\|_{L_a(\M,\tau)+L_b(\M,\tau)}
	=K(1,y;L_a(\M,\tau),L_b(\M,\tau)).
	\]

	\begin{lemma}\label{lem:singular-value-envelope}
		Let  $\A\subseteq\M$ be a $C^*$-subalgebra,  $0<a<r\le q<b<\infty$ and let
		$D:\A\to S_0(\M,\tau)$ be a linear map.
		Suppose that
		\begin{align}\label{supDxsingular}
			\sup_{x\in B_\A}\mu(t;D(x))
			\le C\max\{t^{-1/r},t^{-1/q}\}, 
			\qquad \forall t>0
		\end{align}
		for some $C>0$. Then
		$D\in\mathcal L(\A,L_a(\M,\tau)+L_b(\M,\tau))$ and
		\[
		\|D\|_{\A\to L_a(\M,\tau)+L_b(\M,\tau)}
		\le CC_{a,b}\left[
		(1-a/r)^{-1/a}+(b/q-1)^{-1/b}
		\right],
		\]
		where $C_{a,b}$ depends only on $a$ and $b$.
	\end{lemma}
	
	\begin{proof}
		Fix $x\in B_\A$. Since $r\le q$, we have
		\[
		\mu(t;D(x))
		\stackrel{\eqref{supDxsingular}}{\le} 
		\begin{cases}
			Ct^{-1/r}, & 0<t\le1,\\
			Ct^{-1/q}, & t>1.
		\end{cases}
		\]
		By $a/r<1<b/q$,
		\begin{align}\label{inttwo}
			\int_0^1 t^{-a/r}\,dt=\frac{1}{1-a/r}<\infty,
			\qquad
			\int_1^\infty t^{-b/q}\,dt=\frac{1}{b/q-1}<\infty.
		\end{align}
		Taking $s=1$ in \eqref{eq:sum-implementer-norm}, we obtain
		$D(x)\in L_a(\M,\tau)+L_b(\M,\tau)$ and
		\[
		\begin{aligned}
			\|D(x)\|_{L_a(\M,\tau)+L_b(\M,\tau)}
			&=K\bigl(1,D(x);L_a(\M,\tau),L_b(\M,\tau)\bigr)\\
			&\le C_{a,b}\left[
			\left(\int_0^1\mu(t;D(x))^a\,dt\right)^{1/a}
			+
			\left(\int_1^\infty\mu(t;D(x))^b\,dt\right)^{1/b}
			\right]\\
			&\le CC_{a,b}\left[
			(1-a/r)^{-1/a}+(b/q-1)^{-1/b}
			\right], 
		\end{aligned}
		\] 
		where  $C_{a,b}$ depends only on $a$ and $b$. 
		By linearity, $D(\A)\subseteq L_a(\M,\tau)+L_b(\M,\tau)$.
		Taking the supremum over $x\in B_\A$ gives the asserted bound.
	\end{proof}
	
Let $T\in S_0(\M,\tau)$ be selfadjoint. Under a uniform
singular-value bound on $\delta_T(x)$ for $x$ in the unit ball
of $\A$, the next lemma approximates the derivation
$\delta_T:\A\to S_0(\M,\tau)$ by derivations from $\A$ into
$L_b(\M,\tau)$. The approximation is in the operator quasi-norm
of $\mathcal L(\A,L_a(\M,\tau)+L_b(\M,\tau))$. 
	
	\begin{lemma}\label{lem:resolvent-approximation}
		Let $\A\subseteq\M$ be a $C^*$-subalgebra and let
		$T\in S_0(\M,\tau)_{\rm sa}$. Suppose that there exist $C>0$ and $0<r\le q<\infty$ such that,
		for every $t>0$, 
		\begin{align}\label{supmutx}
			\sup_{x\in B_\A}\mu(t;\delta_T(x))
			\le C\max\{t^{-1/r},t^{-1/q}\}.
		\end{align}
		Let $0<a<r\le q<b<\infty$. For $n\in\mathbb N$, set
		\[
		H_n=n^2T(T^2+n^2{\bf1})^{-1}.
		\]
		Then $\delta_T\in\mathcal L(\A, L_a(\M,\tau)+L_b(\M,\tau))$,
		$\delta_{H_n}\in\mathcal L(\A,L_b(\M,\tau))$, and
		\[
		\|\delta_{H_n}-\delta_T\|_{\A\to L_a(\M,\tau)+L_b(\M,\tau) }\longrightarrow0.
		\]
	\end{lemma}
	
	\begin{proof}

		By \eqref{supmutx} and Lemma~\ref{lem:singular-value-envelope},
		$\delta_T\in\mathcal L(\A,L_a(\M,\tau)+L_b(\M,\tau))$.		For $n\in\mathbb N$, set $b_n^\pm=n(T\pm in{\bf1})^{-1}$, and so, 
		$$	H_n=\frac n2(b_n^-+b_n^+)=n^2T(T^2+n^2{\bf1})^{-1}.$$    
		Spectral functional calculus gives
		\begin{align}\label{bn+-norm}
			\|b_n^\pm\|_\M\le1,\qquad
			\|H_n\|_\M\le\frac n2.
		\end{align}
		Applying $[B^{-1},x]=-B^{-1}[B,x]B^{-1}$ to
		$B=T\pm in{\bf1}$ yields
		\[
		\delta_{H_n}(x)
		=-\frac12\left(
		b_n^-\delta_T(x)b_n^-+b_n^+\delta_T(x)b_n^+
		\right)
		\qquad(x\in\A).
		\]
		By \cite[Lemma~2.5(v) and (vi)]{FackKosaki1986}, for
		$x\in B_\A$ and $t>0$,
		\begin{align}\label{deltaHnmu}
			\mu(t;\delta_{H_n}(x))
			\stackrel{\eqref{bn+-norm}}{\le}
			\mu(t/2;\delta_T(x)) 
			\stackrel{\eqref{supmutx}}{ \le }  C2^{1/r}\max\{t^{-1/r},t^{-1/q}\}.
		\end{align}
		Since for every  $x\in B_\A$,   $\|\delta_{H_n}(x)\|_\M\le2\|H_n\|_\M$,
		it follows that 
		\begin{eqnarray*}
			\|\delta_{H_n}(x)\|_{L_b(\M,\tau)}^b &= &
			\tau\bigl(|\delta_{H_n}(x)|^b\bigr)
			\\ 	&= & \int_0^1\mu(t;\delta_{H_n}(x))^b\,dt
			+\int_1^\infty\mu(t;\delta_{H_n}(x))^b\,dt\\
			&
			\stackrel{\eqref{deltaHnmu}, \text{$r\le q$}}{\le} & 
			(2\|H_n\|_\M)^b
			+(C2^{1/r})^b\int_1^\infty t^{-b/q}\,dt\\
			&=&
			(2\|H_n\|_\M)^b+\frac{(C2^{1/r})^b}{b/q-1}
			<\infty,
		\end{eqnarray*}	
		Taking the supremum
		over $x\in B_\A$, we obtain
		\[
		\sup_{x\in B_\A}\|\delta_{H_n}(x)\|_{L_b(\M,\tau)}^b
		< \infty.
		\]
		Hence $\delta_{H_n}\in\mathcal L(\A,L_b(\M,\tau))$.

		To prove 	$
		\|\delta_{H_n}-\delta_T\|_{\A\to L_a(\M,\tau)+L_b(\M,\tau) }\longrightarrow0 
		$, observe that
		\begin{align}\label{mubnleq}
			b_n^\pm\pm i{\bf1}=\pm iT(T\pm in{\bf1})^{-1},
			\qquad
			\mu(t;b_n^\pm\pm i{\bf1})
			\stackrel{\eqref{bn+-norm}}{\le }
			\min\left\{2,\frac{\mu(t;T)}{n}\right\} 
			\qquad(t>0).
		\end{align}	
		Since	for $x\in B_\A$, 
		\[
		\begin{aligned}
			-2\bigl(\delta_{H_n}(x)-\delta_T(x)\bigr)
			={}&(b_n^- - i{\bf1})\delta_T(x)b_n^-
			+i\delta_T(x)(b_n^- - i{\bf1})\\
			&+(b_n^+ + i{\bf1})\delta_T(x)b_n^+
			-i\delta_T(x)(b_n^+ + i{\bf1}), 
		\end{aligned}
		\]
		it follows that 	
		\begin{align}\label{muHnx-deltaTx}
			& \notag \qquad  \mu\bigl(t;\delta_{H_n}(x)-\delta_T(x)\bigr)\\
			& \notag \quad=\frac12\mu\bigl(t;-2(\delta_{H_n}(x)-\delta_T(x))\bigr)\\
			& \notag \quad\le \frac12\Big[
			\mu\bigl(t/4;(b_n^- -i{\bf1})\delta_T(x)b_n^-\bigr)
			+\mu\bigl(t/4;\delta_T(x)(b_n^- -i{\bf1})\bigr)\\
			&\qquad 
			+\mu\bigl(t/4;(b_n^+ +i{\bf1})\delta_T(x)b_n^+\bigr)
			+\mu\bigl(t/4;\delta_T(x)(b_n^+ +i{\bf1})\bigr)
			\Big].
		\end{align} 
		Since	for $t>0$,  
		\[
		\begin{aligned}
			\mu\bigl(t/4;(b_n^\pm\pm i{\bf1})\delta_T(x)b_n^\pm\bigr)
			&\,\, \le \mu(t/8;b_n^\pm\pm i{\bf1})
			\mu(t/8;\delta_T(x)b_n^\pm)\\
			&	\stackrel{\eqref{bn+-norm}}{\le } 
			\mu(t/8;b_n^\pm\pm i{\bf1})
			\mu(t/8;\delta_T(x)),\\
			\mu\bigl(t/4;\delta_T(x)(b_n^\pm\pm i{\bf1})\bigr)
			&\le \mu(t/8;\delta_T(x))
			\mu(t/8;b_n^\pm\pm i{\bf1}), 
		\end{aligned}
		\] 
		it follows that 
		\begin{eqnarray*}
			\mu\bigl(t;\delta_{H_n}(x)-\delta_T(x)\bigr)
			&
			\stackrel{\eqref{muHnx-deltaTx}}{\le } & 
			\frac{4}{2}\,\mu(t/8;\delta_T(x))
			\mu(t/8;b_n^\pm\pm i{\bf1}) 
			\\ & 
			\stackrel{\eqref{mubnleq}}{\le} &  2\,\mu(t/8;\delta_T(x))
			\min\left\{2,\frac{\mu(t/8;T)}{n}\right\}\\
			&
			\stackrel{\eqref{supmutx}, \text{$r\le q$}}{ \le } & 
			2C8^{1/r}\max\left\{t^{-1/r},t^{-1/q}\right\}
			\min\left\{2,\frac{\mu(t/8;T)}{n}\right\}.
		\end{eqnarray*} 
		Taking the supremum over  $x\in B_\A$,  	for each fixed $t>0$, we have 
		\begin{align}\label{defFn}
			&\quad  \notag  F_n(t):=\sup_{x\in B_\A}
			\mu\bigl(t;\delta_{H_n}(x)-\delta_T(x)\bigr)\\
			&\le 2C8^{1/r}\max\left\{t^{-1/r},t^{-1/q}\right\}
			\min\left\{2,\frac{\mu(t/8;T)}{n}\right\}
			\longrightarrow 0
		\end{align}
		as $n\to\infty$, 
		since $\mu(t/8;T)<\infty$. 
		By definition, $F_n$ is the supremum of nonincreasing functions
		of $t$, so it is nonincreasing and measurable.  
		Observe that, 
		\[
		\begin{aligned}
			&\quad \quad   \|\delta_{H_n}(x)-\delta_T(x)\|_{L_a(\M,\tau)+L_b(\M,\tau)}\\
			&\quad\overset{\eqref{eq:sum-implementer-norm}}{\le}
			C_{a,b}\left[
			\left(\int_0^1
			\mu\bigl(t;\delta_{H_n}(x)-\delta_T(x)\bigr)^a\,dt\right)^{1/a}
			+
			\left(\int_1^\infty
			\mu\bigl(t;\delta_{H_n}(x)-\delta_T(x)\bigr)^b\,dt\right)^{1/b}
			\right]\\
			&\quad\le C_{a,b}\left[
			\left(\int_0^1 F_n(t)^a\,dt\right)^{1/a}
			+
			\left(\int_1^\infty F_n(t)^b\,dt\right)^{1/b}
			\right].
		\end{aligned}
		\] 		  The preceding estimate \eqref{defFn} gives
		\[
		\begin{aligned}
			F_n(t)^a &\le (4C8^{1/r})^a t^{-a/r}, &&0<t<1,\\
			F_n(t)^b &\le (4C8^{1/r})^b t^{-b/q}, &&t>1.
		\end{aligned}
		\] By  the dominated convergence theorem, \eqref{inttwo} and \eqref{defFn},   we conclude that 
		\[
		\|\delta_{H_n}-\delta_T\|_{\A\to L_a(\M,\tau)+L_b(\M,\tau)}
		\longrightarrow0
		\qquad(n\to\infty).
		\]
	\end{proof}

Under the hypotheses of Lemma~\ref{lem:measurable-implementer},
we now have $\delta=\delta_T$ on $\A$ for some $T\in S_0(\M,\tau)$.
	We now combine Lemma~\ref{lem:resolvent-approximation} with
the closedness result in Corollary~\ref{cor:power-inner-closed}
to obtain an implementer for $\delta$ in
$L_a(\M,\tau)+L_b(\M,\tau)$.

	\begin{lemma}\label{lem:sum-implementer}
		Let $\A\subseteq\M$ be a $C^*$-subalgebra and let
		$\delta:\A\to S_0(\M,\tau)$ be a derivation satisfying
		\begin{equation}\label{eq:seed-envelope}
			\sup_{x\in B_\A}\mu(t;\delta(x))
			\le C\max\{t^{-1/r},t^{-1/q}\}
			\qquad(t>0),
		\end{equation}
		where $C>0$ and $0<r\le q<\infty$. If $0<a<r$ and
		$\max\{q,2\}<b<\infty$, then there exists
		$T\in L_a(\M,\tau)+L_b(\M,\tau)$ such that $\delta=\delta_T$.
	\end{lemma}
	
	\begin{proof}
		
		By \eqref{eq:seed-envelope} and Lemma~\ref{lem:singular-value-envelope},
		$\delta\in\mathcal L(\A,L_a(\M,\tau)+L_b(\M,\tau))$. 
		Let $\widetilde\delta$ be the extension of $\delta$ to
		$\widetilde\A$. Suppose that ${\bf1}\notin\A$ and let $u\in\U(\widetilde\A)$.
		Write $u=x+\lambda{\bf1}$ with $x\in\A$ and $\lambda\in\mathbb C$. Then $\|x\|_\M
		\stackrel{\eqref{normextensiona}}{\le}
		2\|u\|_\M=2$. 
		Since $x/2\in B_\A$ and $\widetilde\delta(u)=\delta(x)$,
		for every $t>0$ we have
		\[
		\begin{aligned}
			\mu(t;\widetilde\delta(u))
			&=\mu(t;\delta(x))
			=\mu(t;2\delta(x/2))\\
			&=2\mu(t;\delta(x/2))
			\overset{\eqref{eq:seed-envelope}}{\le}
			2C\max\{t^{-1/r},t^{-1/q}\}.
		\end{aligned}
		\]
		The same bound holds if ${\bf1}\in\A$, in which case
		$\widetilde\A=\A$ and $\widetilde\delta=\delta$.

		For $s\ge0$, we have $\operatorname{arcsinh}(s)\le s$ and
		$\operatorname{arcsinh}(s)\le\ln(1+2s)$. 	
		Fix $u\in\U(\widetilde\A)$. If $0<t\le1$, then  
		\begin{eqnarray*}
			\operatorname{arcsinh}\!\left(
			\frac{\mu(t;\widetilde\delta(u))}{2}\right)  &\le&  \ln\bigl(1+\mu(t;\widetilde\delta(u))\bigr)\\
			&\le & 
			\ln(1+2Ct^{-1/r}) \\
			&
			\stackrel{\text{
					$ t^{-1/r}\ge1$ 
			}}{\le}  &  \ln\bigl((1+2C)t^{-1/r}\bigr)\\
			&= &
			\ln(1+2C)+r^{-1}|\ln t|.
		\end{eqnarray*} 
		If $t>1$, then 
		\[
		\operatorname{arcsinh}\!\left(
		\frac{\mu(t;\widetilde\delta(u))}{2}\right)
		\le \frac{\mu(t;\widetilde\delta(u))}{2}
		\le Ct^{-1/q}.
		\] 
		Thus,  
		\begin{eqnarray*}
			& & \tau\!\left(\operatorname{arcsinh}(|\widetilde\delta(u)|/2)^b\right)\\
			& 
			\stackrel{\text{\cite[Coro.2.8]{FackKosaki1986}}}{=} & 
			\int_0^1
			\left[\operatorname{arcsinh}\!\left(
			\frac{\mu(t;\widetilde\delta(u))}{2}\right)\right]^bdt
			+
			\int_1^\infty
			\left[\operatorname{arcsinh}\!\left(
			\frac{\mu(t;\widetilde\delta(u))}{2}\right)\right]^bdt\\
			& \le & 
			\int_0^1\bigl(\ln(1+2C)+r^{-1}|\ln t|\bigr)^b\,dt
			+C^b\int_1^\infty t^{-b/q}\,dt
			\\ &  
			\stackrel{\text{$v=-\ln t$, $ b/q>1$}}{=}	  & 
			\int_0^\infty \bigl(\ln(1+2C)+v/r\bigr)^b e^{-v}\,dv  
			+ \frac{C^b}{b/q-1}  <\infty 
			.
		\end{eqnarray*} 
		Lemma~\ref{lem:measurable-implementer} therefore gives
		$S\in S_0(\M,\tau)$ such that $\widetilde\delta=\delta_S$
		on $\widetilde\A$. In particular, $\delta=\delta_S$ on $\A$.

		It remains to find an implementer for $\delta$ in
		$L_a(\M,\tau)+L_b(\M,\tau)$. Using the decomposition in
		\cite[Section~3]{BerHuangLevitinaSukochev2022}, we write
		$\delta=\delta_{\Re S}+i\delta_{\Im S}$, where 
		\[
		\delta_{\Re S}(x)=\frac{\delta(x)-\delta(x^*)^*}{2},
		\qquad
		\delta_{\Im S}(x)=\frac{\delta(x)+\delta(x^*)^*}{2i}.
		\]
		For $x\in B_\A$ and $t>0$, \cite[Lemma~2.5(ii) and (v)]{FackKosaki1986}
		and \eqref{eq:seed-envelope} give
		\[
		\begin{aligned}
			\max\bigl\{\mu(t;\delta_{\Re S}(x)),\,
			\mu(t;\delta_{\Im S}(x))\bigr\}
			& 	\le\frac12\bigl(
			\mu(t/2;\delta(x))+\mu(t/2;\delta(x^*))\bigr)\\
			& 
			\le 2^{1/r}C\max\{t^{-1/r},t^{-1/q}\}.
		\end{aligned}
		\]
		Thus,  both derivations $	\delta_{\Re S}$ and  $\delta_{\Im S}$  satisfy \eqref{eq:seed-envelope} with
		$2^{1/r}C$ in place of $C$. If $T_{\Re}$ and $T_{\Im}$ are
		implementers in $L_a(\M,\tau)+L_b(\M,\tau)$ for
		$\delta_{\Re S}$ and $\delta_{\Im S}$, respectively, then
		$\delta=\delta_{T_{\Re}+iT_{\Im}}$. It therefore suffices
		to consider the case where $S\in S_0(\M,\tau)$ is selfadjoint.

		By Lemma~\ref{lem:resolvent-approximation}, there exist
		$H_n\in\M$ such that
		\[
		\delta_{H_n}\in\mathcal L(\A,L_b(\M,\tau)),
		\qquad
		\|\delta_{H_n}-\delta_S\|_{\A\to L_a(\M,\tau)+L_b(\M,\tau)}
		\longrightarrow0.
		\]
		Since $L_b(\M,\tau)$ is a fully symmetric space with   the Fatou property \cite[Theorem 6.2.1]{DPS},
		and is contained in $S_0(\M,\tau)$, it follows from 
		Proposition \ref{combinationinner}(2) that there exist 
		$T_n\in L_b(\M,\tau)\subseteq L_a(\M,\tau)+L_b(\M,\tau)$ such that
		$\delta_{H_n}=\delta_{T_n}$.
		
		Taking $t=1$ in Lemma~\ref{lem:weighted-sums}, we obtain that  there exist $0<\rho<\min\{1,a\}$  and a fully symmetric function space $E$ with the Fatou property
		such that 
		$L_a+L_b=E^{(\rho)}$ with equivalent quasi-norms, where
		$f\in E^{(\rho)}$ means that $|f|^\rho\in E$. 
		Since $\rho>0$, choose an odd integer $m\ge3$ such that
		$\rho m\ge1$. Since $E^{(\rho)}=L_a+L_b\subseteq S_0(0,\infty)$,
		Corollary~\ref{cor:power-inner-closed} applies to
		$E^{(\rho)}(\M,\tau)$.   Thus, 
		the inner derivations
		into $L_a(\M,\tau)+L_b(\M,\tau)$ form a closed subspace of
		$\mathcal L(\A,L_a(\M,\tau)+L_b(\M,\tau))$.
		Since $\delta_{H_n}=\delta_{T_n}$ with
		$T_n\in L_a(\M,\tau)+L_b(\M,\tau)$ and
		$\delta_{H_n}\to\delta$ in
		$\mathcal L(\A,L_a(\M,\tau)+L_b(\M,\tau))$, it follows that  there exists
		$T\in L_a(\M,\tau)+L_b(\M,\tau)$ such that $\delta=\delta_T$.
	\end{proof} 
	
	\subsection{Implementers in symmetric operator spaces}
	
		Suppose that a derivation $\delta:\A\to E(\M,\tau)$ is implemented
		by some $T\in L_a(\M,\tau)+L_b(\M,\tau)$, as in
		Lemma~\ref{lem:sum-implementer}. We now seek an operator
		$S\in E(\M,\tau)$ such that $\delta=\delta_S$, see Lemma \ref{lem:general-k-transfer}.

	Cadilhac \cite[Proposition~2.12]{Cadilhac2019} proved that
	\[
	K(t,x;L_p(\M,\tau),L_q(\M,\tau))
	\asymp_{p,q} K(t,\mu(x);L_p,L_q)
	\]
	for $0<p<q<\infty$, $t>0$, and
	$x\in L_p(\M,\tau)+L_q(\M,\tau)$. 
	We establish the corresponding $K$-functional comparison
	for symmetric quasi-Banach function spaces
	$X_0,X_1\subseteq S_0(0,\infty)$ in
	Lemma~\ref{lem:commutant-spectral} by a single spectral partition argument (see Lemma ~\ref{lem:spectral-partition} below).

	\begin{lemma}\label{lem:spectral-partition}
		Let $x\in S_0(\M,\tau)$ and let $g_0,g_1\in S(0,\infty)_+$ satisfy
		$\mu(x)\le g_0+g_1$ almost everywhere. There is a Borel partition
		$B_0,B_1$ of $(0,\infty)$ such that, for
		$x_j=x e^{|x|}(B_j)$, $j=0,1$,
		\begin{equation}\label{eq:spectral-partition-bound}
			x=x_0+x_1,\qquad
			\mu(t;x_j)\le 2\mu(t/2;g_j), 
			\qquad t>0.
		\end{equation}
	\end{lemma}
	
	\begin{proof}
		Choose a measurable partition $\Omega_0,\Omega_1$ 
		of $\{\mu(x) >0\}$ such that $\mu(x) \le 2g_j$ almost everywhere on $\Omega_j$. 
		For each Borel set
		$B\subseteq(0,\infty)$, set
		\[
		\nu_j(B)=m\bigl(\{s\in\Omega_j:\mu(s; x)\in B\}\bigr),
		\qquad
		\nu=\nu_0+\nu_1.
		\]
		Since $\mu(s; x) \to0$ as
		$s\to\infty$,   it follows that 
		$\nu( \{s>0:\mu(s; x) >\varepsilon\} 
		)<\infty$  for each $\varepsilon>0$,  which implies from 
		$
		(0,\infty)=\bigcup_{n=1}^{\infty}(1/n,\infty)
		$
		that $\nu$ is $\sigma$-finite.
		Moreover,   $\nu_j\le\nu$. 
		
		By the Radon--Nikodym theorem
		\cite[Theorem~6.10 and the discussion following its proof]{R87},
		choose Borel representatives $h_j=d\nu_j/d\nu$. Since
		$h_0+h_1=1$ $\nu$-almost everywhere, the sets
		\[
		B_0=\{s>0:h_0(s)\ge 1/2\},
		\qquad
		B_1=(0,\infty)\setminus B_0
		\]
		satisfy $h_j\ge1/2$ $\nu$-almost everywhere on $B_j$. Consequently,
		for every Borel set $B\subseteq(0,\infty)$,
		\[
		\begin{aligned}
			\nu(B\cap B_j)
			=\int_{B\cap B_j}1\,d\nu
			\le 2\int_{B\cap B_j}h_j\,d\nu=2\nu_j(B\cap B_j) \le 2\nu_j(B).
		\end{aligned}
		\] 
		
		For $x_j=xe^{|x|}(B_j)$, we have $|x_j|=|x|e^{|x|}(B_j)$.
		By \cite[Remark~3.3]{FackKosaki1986}, for $\lambda>0$,
		\[
		\begin{aligned}
			d(\lambda;|x_j|)
			&=\nu\bigl(B_j\cap(\lambda,\infty)\bigr)
			\le 2\nu_j(\lambda,\infty)\\
			&=2m( \{s\in\Omega_j: \mu(s; x)
			>\lambda\}) 
			\le 2d(\lambda/2;g_j).
		\end{aligned}
		\]
		The generalized inverse formula
		\cite[Proposition~2.2]{FackKosaki1986} gives
		\[
		\mu(t;x_j)\le 2\mu(t/2;g_j)
		\qquad t>0,\ j\in\{0,1\}.
		\]
		Finally, $x_0+x_1=xe^{|x|}(0,\infty)=x$.
	\end{proof}

	\begin{remark}\label{commuteA}
		Let $\A\subseteq\M$ be a $C^*$-subalgebra. If
		$x\in S_0(\M,\tau)^\A$, then the spectral
		projections of $|x|$ commute with $\A$ \cite[Proposition 2.2.22]{DPS},  which implies that   the summands
		$x_j=xe^{|x|}(B_j)$ in Lemma~\ref{lem:spectral-partition}
		belong to $S_0(\M,\tau)^\A$ for $j=0,1$. 
	\end{remark}

	\begin{lemma}\label{lem:commutant-spectral}
		Let $\A\subseteq\M$ be a $C^*$-subalgebra and let
		$X_0,X_1\subseteq S_0(0,\infty)$ be symmetric quasi-Banach
		function spaces. Then 
		\begin{enumerate}
			\item  $
			\bigl(X_0(\M,\tau)+X_1(\M,\tau)\bigr)^\A
			=X_0(\M,\tau)^\A+X_1(\M,\tau)^\A.
			$ 
			\item  	Equip $X_j(\M,\tau)^\A$ with the quasi-norm of
			$X_j(\M,\tau)$ for $j=0,1$. For $t>0$ and $x\in X_0(\M,\tau)^\A+X_1(\M,\tau)^\A$, we have 
			\begin{equation}\label{eq:commutant-splitting}
				\begin{aligned}
					& \quad  	K\bigl(t,x;X_0(\M,\tau)^\A,X_1(\M,\tau)^\A\bigr)
					\\ & 		\le  \left( 2\mathop{\max}\limits_{j=0,1}\|D_4\|_{X_j\to X_j}
					\right)  K\bigl(t,x;X_0(\M,\tau),X_1(\M,\tau)\bigr).
				\end{aligned}
			\end{equation}
			
			\item  	For $t>0$ and $x\in X_0(\M,\tau)+X_1(\M,\tau)$,
			\begin{equation}\label{eq:scalar-operator}
				K(t,\mu(x);X_0,X_1)	\asymp_{X_0,X_1} K\bigl(t,x;X_0(\M,\tau),X_1(\M,\tau)\bigr). 
				%K(t,\mu(x);X_0,X_1)	\le \max_{j=0,1}\|D_2\|_{X_j\to X_j}\,	K\bigl(t,x;X_0(\M,\tau),X_1(\M,\tau)\bigr)
			\end{equation} 
			The comparison constants in 
			\eqref{eq:scalar-operator} depend only on
			$\|D_2\|_{X_j\to X_j}$   for $j=0,1$. 
		\end{enumerate}  
	\end{lemma}
	
	\begin{proof} 
		If $x_j\in X_j(\M,\tau)^\A$ for $j=0,1$, then
		$[x_0+x_1,a]=[x_0,a]+[x_1,a]=0$ for every $a\in\A$. 
		Now	let $x\in\bigl(X_0(\M,\tau)+X_1(\M,\tau)\bigr)^\A$ and choose
		any decomposition $x=z_0+z_1$ with $z_j\in X_j(\M,\tau)$.
		By \cite[Lemma~2.5(v)]{FackKosaki1986},
		\begin{align}\label{muhdecom}
			\mu(x)\le D_2\mu(z_0)+D_2\mu(z_1).
		\end{align}
		Apply Lemma~\ref{lem:spectral-partition} with
		$g_j=D_2\mu(z_j)$ to obtain $x=x_0+x_1$, where
		$x_j=xe^{|x|}(B_j)$. 
		By Remark \ref{commuteA},   $x_j$   commute with $\A$. Moreover,   \eqref{muhdecom} and 
		\eqref{eq:spectral-partition-bound} in  Lemma~\ref{lem:spectral-partition} imply that  
		\[
		\|x_j\|_{X_j(\M,\tau)}
		\le 2\|D_4\|_{X_j\to X_j}\|z_j\|_{X_j(\M,\tau)}
		\qquad(j=0,1).
		\]
		Thus $x_j\in X_j(\M,\tau)^\A$. 
		Moreover, we have 
		\[
		\begin{aligned}
			K\bigl(t,x;X_0(\M,\tau)^\A,X_1(\M,\tau)^\A\bigr) 
			& =
			\inf_{\substack{x=f_0+f_1\\
					f_j\in X_j(\M,\tau)^\A,\ j=0,1}}
			\left(
			\|f_0\|_{X_0(\M,\tau)}
			+t\|f_1\|_{X_1(\M,\tau)}
			\right)
			\\ 
			&\le \|x_0\|_{X_0(\M,\tau)}+t\|x_1\|_{X_1(\M,\tau)}\\
			&\le \left( 2\mathop{\max}\limits_{j=0,1}\|D_4\|_{X_j\to X_j}
			\right) \bigl(\|z_0\|_{X_0(\M,\tau)}
			+t\|z_1\|_{X_1(\M,\tau)}\bigr). 
		\end{aligned}
		\]
		Taking the infimum over all such decompositions $x=z_0+z_1$
		gives \eqref{eq:commutant-splitting}. 
		This proves (1) and (2).

		(3)
		Fix $t>0$ and $x\in X_0(\M,\tau)+X_1(\M,\tau)$.
		Let $x=x_0+x_1$ be any decomposition with
		$x_0\in X_0(\M,\tau)$ and $x_1\in X_1(\M,\tau)$.
		By the singular-value sum inequality
		\cite[Lemma~2.5(v)]{FackKosaki1986},
		\[
		\mu(s;x)\le \mu(s/2;x_0)+\mu(s/2;x_1)
		\qquad(s>0).
		\]
		For $s>0$, set
		\[
		f_0(s)=\min\{\mu(s;x),\mu(s/2;x_0)\},
		\qquad
		f_1(s)=\mu(s;x)-f_0(s).
		\]
		Then $\mu(x)=f_0+f_1$, and
		\[
		\begin{aligned}
			0\le f_0(s)&\le\mu(s/2;x_0),\\
			0\le f_1(s)
			&=\max\{0,\mu(s;x)-\mu(s/2;x_0)\}
			\le\mu(s/2;x_1).
		\end{aligned}
		\]
		Thus $0\le f_j\le D_2\mu(x_j)$ for $j=0,1$. By the lattice
		property of $X_j$, we have $f_j\in X_j$ and
		\[
		\|f_j\|_{X_j}
		\le \|D_2\mu(x_j)\|_{X_j}
		\le \|D_2\|_{X_j\to X_j}\|x_j\|_{X_j(\M,\tau)}.
		\]
		Consequently,
		\[
		\begin{aligned}
			K(t,\mu(x);X_0,X_1)
			&\le \|f_0\|_{X_0}+t\|f_1\|_{X_1}\\
			&\le \max_{j=0,1}\|D_2\|_{X_j\to X_j}
			\bigl(\|x_0\|_{X_0(\M,\tau)}+t\|x_1\|_{X_1(\M,\tau)}\bigr).
		\end{aligned}
		\]
		Taking the infimum over all such decompositions $x=x_0+x_1$ gives
		\[
		K(t,\mu(x);X_0,X_1)
		\le \max_{j=0,1}\|D_2\|_{X_j\to X_j}\,
		K\bigl(t,x;X_0(\M,\tau),X_1(\M,\tau)\bigr).
		\]
		
		For the reverse inequality, let $f_0\in X_0$ and $f_1\in X_1$
		be any functions such that $\mu(x)=f_0+f_1$ almost everywhere.
		Since $X_0,X_1\subseteq S_0(0,\infty)$, we have
		$x\in S_0(\M,\tau)$. Moreover, $\mu(x)\le |f_0|+|f_1|$
		almost everywhere. Applying Lemma~\ref{lem:spectral-partition}
		with $g_0=|f_0|$ and $g_1=|f_1|$, we obtain a decomposition
		$x=x_0+x_1$ such that, for $j=0,1$ and $s>0$,
		\[
		\mu(s;x_j)\le 2\mu(s/2;f_j)=2(D_2\mu(f_j))(s).
		\]
		Hence $x_j\in X_j(\M,\tau)$ and, by symmetry of $X_j$,
		\[
		\|x_j\|_{X_j(\M,\tau)}
		\le 2\|D_2\mu(f_j)\|_{X_j}
		\le 2\|D_2\|_{X_j\to X_j}\|f_j\|_{X_j}.
		\]
		It follows that
		\[
		\begin{aligned}
			K\bigl(t,x;X_0(\M,\tau),X_1(\M,\tau)\bigr)
			&\le \|x_0\|_{X_0(\M,\tau)}+t\|x_1\|_{X_1(\M,\tau)}\\
			&\le 2\|D_2\|_{X_0\to X_0}\|f_0\|_{X_0}
			+2t\|D_2\|_{X_1\to X_1}\|f_1\|_{X_1}\\
			&\le 2\max_{j=0,1}\|D_2\|_{X_j\to X_j}
			\bigl(\|f_0\|_{X_0}+t\|f_1\|_{X_1}\bigr).
		\end{aligned}
		\]
		Taking the infimum over all such decompositions $\mu(x)=f_0+f_1$
		gives
		\[
		K\bigl(t,x;X_0(\M,\tau),X_1(\M,\tau)\bigr)
		\le 2\max_{j=0,1}\|D_2\|_{X_j\to X_j}\,
		K(t,\mu(x);X_0,X_1).
		\]
		Thus, 
		\[
		K(t,\mu(x);X_0,X_1)
		\asymp_{X_0,X_1} K\bigl(t,x;X_0(\M,\tau),X_1(\M,\tau)\bigr),
		\]
		with comparison constants depending only on
		$\|D_2\|_{X_0\to X_0}$ and $\|D_2\|_{X_1\to X_1}$.
	\end{proof}

	For Lemmas~\ref{lem:dyadic-k-profile}--\ref{lem:general-k-transfer}, let $F$ be a fully symmetric function space with the Fatou property.
	Fix $0<\rho<1$ and set $E=F^{(\rho)}$. 
	Fix exponents
	$\rho<a<r\le q<b<\infty$, and suppose that, for some $C>0$,
	\begin{equation}\label{eq:transfer-dilations}
		\|D_t\|_{E\to E}\le C\max\{t^{1/r},t^{1/q}\}
		\qquad(t>0).
	\end{equation}

	Let $\A\subseteq\M$ be a $C^*$-subalgebra. The aim of
	Lemmas~\ref{lem:dyadic-k-profile}--\ref{lem:general-k-transfer}
	is to 
	give sufficient conditions under which a derivation
	$\delta:\A\to E(\M,\tau)$  
	that admits an implementer in $L_a(\M,\tau)+L_b(\M,\tau)$
	also admits one in $E(\M,\tau)$.
	
	For $j\in\mathbb Z$, set $t_j=2^{j(1/a-1/b)}$ and
	$I_j=[2^j,2^{j+1})$. 
	For each $x\in L_a(\M,\tau)+L_b(\M,\tau)$, define the step function
	$\mathcal K_x:(0,\infty)\to[0,\infty)$ by
	\begin{align}\label{defK_x}
		\mathcal K_x(u)
		=2^{-j/a}K\bigl(t_j,x;L_a(\M,\tau),L_b(\M,\tau)\bigr)
		\qquad\bigl(u\in I_j,\ j\in\mathbb Z\bigr).
	\end{align} 
	
	\begin{lemma}\label{lem:dyadic-k-profile}  
		We have 
		\[
		E(\M,\tau)=F^{(\rho)}(\M,\tau)
		=\{x\in L_a(\M,\tau)+L_b(\M,\tau):\mathcal K_x\in E\}
		\]
		and, for every $x\in E(\M,\tau)$, 
		\begin{equation}\label{eq:transfer-profile}
			\|\mathcal K_x\|_E\asymp_{a,b,r,q,\rho,C}\|x\|_{E(\M,\tau)}.
		\end{equation}
	\end{lemma} 
	
	\begin{proof}
		We first show that $E(\M,\tau)\subseteq L_a(\M,\tau)+L_b(\M,\tau)$.
		For $x\in E(\M,\tau)$ and $t>0$, we have
		\[
		\mu(t;x)
		\overset{\eqref{eq:mu-dilation-bound}}{\le}
		\frac{\|D_{1/t}\|_{E\to E}}{\varphi_E(1)}\|x\|_{E(\M,\tau)}
		\overset{\eqref{eq:transfer-dilations}}{\le}
		\frac{C\|x\|_{E(\M,\tau)}}{\varphi_E(1)}
		\max\{t^{-1/r},t^{-1/q}\}.
		\]
		Since $a<r\le q<b$, it follows from \eqref{inttwo} that 
		\[
		\int_0^1\mu(t;x)^a\,dt<\infty,
		\qquad
		\int_1^\infty\mu(t;x)^b\,dt<\infty.
		\]
		Hence,  $x\in L_a(\M,\tau)+L_b(\M,\tau)$ by
		\eqref{eq:sum-implementer-norm}. 
		
		Now let $x\in L_a(\M,\tau)+L_b(\M,\tau)$ satisfy  $\mathcal K_x\in E$.  For each $u>0$, choose the unique $j\in\mathbb Z$ such that
		$2^j\le u<2^{j+1}$. 
		By 	\eqref{eq:sum-implementer-norm}, there exists a constant
		$C_{a,b}\ge1$, depending only on $a$ and $b$, such that,
		for every  $s>0$,
		\begin{align}\label{equival}
			&\notag \quad\quad  \quad  \frac{1}{C_{a,b}}
			\left[
			\left(\int_0^s\mu(t;x)^a\,dt\right)^{1/a}
			+s^{1/a-1/b}
			\left(\int_s^\infty\mu(t;x)^b\,dt\right)^{1/b}
			\right]\\
			&\notag \qquad\le
			K\bigl(s^{1/a-1/b},x;L_a(\M,\tau),L_b(\M,\tau)\bigr)\\
			&\qquad\le C_{a,b}
			\left[
			\left(\int_0^s\mu(t;x)^a\,dt\right)^{1/a}
			+s^{1/a-1/b}
			\left(\int_s^\infty\mu(t;x)^b\,dt\right)^{1/b}
			\right].
		\end{align}
		Since $2^j\le u$ and $\mu(x)$
		is nonincreasing,  \eqref{equival} with $s=2^j$
		gives 
		\[
		\begin{aligned}
			\mu(u;x)
			&\,\, \le \mu(2^j;x) =
			\left(2^{-j}\int_0^{2^j}\mu(2^j;x) ^a\,dt\right)^{1/a}
			\le \left(2^{-j}\int_0^{2^j}\mu(t;x)^a\,dt\right)^{1/a}\\
			&
			\stackrel{\eqref{equival}}{\le}  C_{a,b}\,2^{-j/a}
			K\bigl(t_j,x;L_a(\M,\tau),L_b(\M,\tau)\bigr)
			\stackrel{\eqref{defK_x}}{=}
			C_{a,b}\,\mathcal K_x(u).
		\end{aligned}
		\] 
		Since $\mathcal K_x\in E$,  it follows that $x\in E(\M,\tau)$ and
		\begin{align}\label{xupperboundKx}
			\|x\|_{E(\M,\tau)}
			=\|\mu(x)\|_E\le C_{a,b}\|\mathcal K_x\|_E.
		\end{align} 
		Hence, 
		\[
		E(\M,\tau)
		=
		\left\{x\in L_a(\M,\tau)+L_b(\M,\tau):\mathcal K_x\in E\right\}.
		\]
		
		Let $x\in E(\M,\tau)$. Since
		$t_j\le u^{1/a-1/b}$ and $2^{-j/a}\le 2^{1/a}u^{-1/a}$, it follows that  
		\[
		\begin{aligned}
			\mathcal K_x(u)
			&
			\stackrel{\eqref{defK_x}}{=}
			2^{-j/a}K\bigl(t_j,x;L_a(\M,\tau),L_b(\M,\tau)\bigr)\\
			&\, \le 2^{1/a}u^{-1/a}
			K\bigl(u^{1/a-1/b},x;L_a(\M,\tau),L_b(\M,\tau)\bigr)\\
			& 
			\stackrel{\eqref{equival}}{\le} 
			2^{1/a}C_{a,b}
			\left[
			\left(\frac1u\int_0^u\mu(t;x)^a\,dt\right)^{1/a}
			+
			\left(\frac1u\int_u^\infty\mu(t;x)^b\,dt\right)^{1/b}
			\right].
		\end{aligned}
		\]
		Observe that, 
		\[
		\begin{aligned}
			\frac1u\int_0^u\mu(t;x)^a\,dt
			&=\frac1u\sum_{m=0}^\infty
			\int_{2^{-m-1}u}^{2^{-m}u}\mu(t;x)^a\,dt
			\le \sum_{m=0}^\infty
			2^{-(m+1)}\mu(2^{-(m+1)}u;x)^a,\\[2mm]
			\frac1u\int_u^\infty\mu(t;x)^b\,dt
			&=\frac1u\sum_{m=0}^\infty
			\int_{2^m u}^{2^{m+1}u}\mu(t;x)^b\,dt
			\le \sum_{m=0}^\infty
			2^m\mu(2^m u;x)^b.
		\end{aligned}
		\] 
		This implies that  
		\begin{align*}
			\mathcal K_x(u)  
			\leq 
			2^{1/a}C_{a,b}  
			\left[ 
			\left(
			\sum_{m=0}^\infty
			2^{-(m+1)}
			\mu(2^{-(m+1)}u;x)^a
			\right)^{1/a}
			+
			\left(
			\sum_{m=0}^\infty
			2^m\mu(2^m u;x)^b
			\right)^{1/b} 
			\right]
			. 
		\end{align*}
		Since $\rho,\rho/a,\rho/b\in(0,1)$, the inequality
		$(\sum_{m=0}^{\infty} \alpha_m)^\theta\le\sum_{m=0}^{\infty}\alpha_m^\theta$
		for $\alpha_m\ge0$ and $0<\theta\le1$ gives
		\begin{align}\label{Kxrho}
			\mathcal K_x^\rho
			\le (2^{1/a}C_{a,b})^\rho
			\left[
			\sum_{m=0}^\infty
			2^{-(m+1)\rho/a}\bigl(D_{2^{m+1}}\mu(x)\bigr)^\rho
			+
			\sum_{m=0}^\infty
			2^{m\rho/b}\bigl(D_{2^{-m}}\mu(x)\bigr)^\rho
			\right].
		\end{align}
		For $c>0$, we have
		\[
		\bigl\|\bigl(D_c\mu(x)\bigr)^\rho\bigr\|_F
		=\|D_c\mu(x)\|_E^\rho
		\le\|D_c\|_{E\to E}^\rho\|x\|_{E(\M,\tau)}^\rho.
		\] 
		By \eqref{eq:transfer-dilations}, for every $m\ge0$,
		\[
		\|D_{2^{m+1}}\|_{E\to E}\le C2^{(m+1)/r},
		\qquad
		\|D_{2^{-m}}\|_{E\to E}\le C2^{-m/q}.
		\] 
		Since $a<r$ and $q<b$,  it follows that 
		\[
		0<2^{-\rho(1/a-1/r)}<1,
		\qquad
		0<2^{-\rho(1/q-1/b)}<1.
		\] 
		Applying the triangle inequality in $F$ to the partial sums
		and then passing to the limit by the Fatou property of $F$,
		we conclude that
		\[
		\begin{aligned}
			&	\quad \quad  	\|\mathcal K_x\|_E^\rho
			=\|\mathcal K_x^\rho\|_F\\
			&
			\stackrel{\eqref{Kxrho}}{\le}  (2^{1/a}C_{a,b}C)^\rho
			\left[
			\sum_{m=0}^\infty 2^{-(m+1)\rho(1/a-1/r)}
			+
			\sum_{m=0}^\infty 2^{-m\rho(1/q-1/b)}
			\right]\|x\|_{E(\M,\tau)}^\rho.
		\end{aligned}
		\]
		Taking the
		$1/\rho$ power gives the upper bound in \eqref{eq:transfer-profile}. 
		Together with \eqref{xupperboundKx}, this proves
		~\eqref{eq:transfer-profile}. 
	\end{proof}

	For the next two lemmas, we retain the assumptions made before
	Lemma~\ref{lem:dyadic-k-profile} and assume in addition that $b>1$.

	For $p\in\{a,b\}$, the inclusion
	$L_p(\M,\tau)\subseteq L_a(\M,\tau)+L_b(\M,\tau)$
	induces the following contractive linear injection:   
	\[
	\begin{aligned}
		L_p(\M,\tau)/L_p(\M,\tau)^\A
		&\longrightarrow
		\bigl(L_a(\M,\tau)+L_b(\M,\tau)\bigr)
		\big/
		\bigl(L_a(\M,\tau)+L_b(\M,\tau)\bigr)^\A,\\
		z+L_p(\M,\tau)^\A
		&\longmapsto
		z+\bigl(L_a(\M,\tau)+L_b(\M,\tau)\bigr)^\A.
	\end{aligned}
	\]
	Injectivity follows from
	\[
	L_p(\M,\tau)\cap
	\bigl(L_a(\M,\tau)+L_b(\M,\tau)\bigr)^\A
	=L_p(\M,\tau)^\A.
	\]
	For contractivity, let $z\in L_p(\M,\tau)$. By the definition
	of the quotient quasi-norm,  
	\[
	\begin{aligned}
		& \quad\quad  \left\|z+\bigl(L_a(\M,\tau)+L_b(\M,\tau)\bigr)^\A\right\|_{
			\bigl(L_a(\M,\tau)+L_b(\M,\tau)\bigr)/
			\bigl(L_a(\M,\tau)+L_b(\M,\tau)\bigr)^\A}\\
		&\quad=
		\inf_{w\in(L_a(\M,\tau)+L_b(\M,\tau))^\A}
		\|z-w\|_{L_a(\M,\tau)+L_b(\M,\tau)}\\
		&\quad\le
		\inf_{v\in L_p(\M,\tau)^\A}
		\|z-v\|_{L_a(\M,\tau)+L_b(\M,\tau)}\\
		&\quad\le
		\inf_{v\in L_p(\M,\tau)^\A}
		\|z-v\|_{L_p(\M,\tau)}
		=\|z+L_p(\M,\tau)^\A\|_{L_p(\M,\tau)/L_p(\M,\tau)^\A}.
	\end{aligned}
	\]
	Hence the induced map is contractive.  
	Since $\bigl(L_a(\M,\tau)+L_b(\M,\tau)\bigr)^\A$ is closed in
	$L_a(\M,\tau)+L_b(\M,\tau)$, it follows from  \cite[Theorems~1.41(a) and~1.12]{R91} that  the quotient space
	\[
	\bigl(L_a(\M,\tau)+L_b(\M,\tau)\bigr)
	\big/
	\bigl(L_a(\M,\tau)+L_b(\M,\tau)\bigr)^\A
	\]
	is Hausdorff.

	For
	\[
	\eta\in
	\bigl(L_a(\M,\tau)+L_b(\M,\tau)\bigr)
	\big/
	\bigl(L_a(\M,\tau)+L_b(\M,\tau)\bigr)^\A,
	\]
	define the step function $f_{\eta}$ on $(0,\infty)$ by setting, for
	$j\in\mathbb Z$ and $u\in I_j=[2^j,2^{j+1})$,
	\begin{equation}\label{eq:dyadic-quotient-function}
		f_\eta(u)=2^{-j/a}
		K\Bigl(t_j,\eta;\,
		L_a(\M,\tau)/L_a(\M,\tau)^\A,\,
		L_b(\M,\tau)/L_b(\M,\tau)^\A\Bigr),
	\end{equation}
	where $t_j=2^{j(1/a-1/b)}$.

	\begin{lemma}\label{lem:adjacent-decompositions}
		Let
		\[
		\eta\in
		\bigl(L_a(\M,\tau)+L_b(\M,\tau)\bigr)
		\big/
		\bigl(L_a(\M,\tau)+L_b(\M,\tau)\bigr)^\A,
		\]
		and let $f_\eta$ be defined by \eqref{eq:dyadic-quotient-function}.
		For each $j\in\mathbb Z$, suppose that $\eta=A_j+B_j$ satisfies
		\begin{equation}\label{eq:adjacent-quotient-decomposition}
			\|A_j\|_{L_a(\M,\tau)/L_a(\M,\tau)^\A}
			+t_j\|B_j\|_{L_b(\M,\tau)/L_b(\M,\tau)^\A}
			\le 2\cdot 2^{j/a}f_\eta(2^j).
		\end{equation}
		Then, for each $j\in\mathbb Z$, there exists
		$y_j\in L_a(\M,\tau)\cap L_b(\M,\tau)$ such that
		\[
		y_j+L_a(\M,\tau)^\A=A_{j+1}-A_j,
		\qquad
		y_j+L_b(\M,\tau)^\A=B_j-B_{j+1},
		\]
		and
		\begin{equation}\label{eq:transfer-j-lift}
			\|y_j\|_{L_a(\M,\tau)}\le C_{a,b}\,2^{j/a}f_\eta(2^j),
			\qquad
			\|y_j\|_{L_b(\M,\tau)}\le C_{a,b}\,2^{j/b}f_\eta(2^j),
		\end{equation}
		where $C_{a,b}$ depends only on $a$ and $b$.
	\end{lemma}
	
	\begin{proof}
		Fix $j\in\mathbb Z$. Under the canonical injections defined above,
		the decompositions of $\eta$ at $t_j$ and $t_{j+1}$ satisfy
		\[
		A_j+B_j=\eta=A_{j+1}+B_{j+1}.
		\]
		Hence
		\[
		L_a(\M,\tau)/L_a(\M,\tau)^\A
		\ni A_{j+1}-A_j
		=B_j-B_{j+1}\in
		L_b(\M,\tau)/L_b(\M,\tau)^\A.
		\]
		If $A_{j+1}-A_j=0$, take $y_j=0$. Otherwise,   since 
		\begin{align*}
			& \quad \|A_{j+1}-A_j\|_{L_a(\M,\tau)/L_a(\M,\tau)^\A}
			\\ & =
			\inf\left\{
			\|z\|_{L_a(\M,\tau)}:
			z\in L_a(\M,\tau),\
			z+L_a(\M,\tau)^\A=A_{j+1}-A_j
			\right\},  	
		\end{align*} it follows that we may  choose $z_0\in L_a(\M,\tau)$ and
		$z_1\in L_b(\M,\tau)$ such that
		\begin{align}\label{defz0z1AB}
			z_0+L_a(\M,\tau)^\A=A_{j+1}-A_j,
			\qquad
			z_1+L_b(\M,\tau)^\A=B_j-B_{j+1},
		\end{align}
		with
		\begin{align}\label{choicez0z1}
			\|z_0\|_{L_a(\M,\tau)}
			& \notag \le 2\|A_{j+1}-A_j\|_{L_a(\M,\tau)/L_a(\M,\tau)^\A},\\
			\|z_1\|_{L_b(\M,\tau)}
			&\le 2\|B_j-B_{j+1}\|_{L_b(\M,\tau)/L_b(\M,\tau)^\A}.
		\end{align}

		Since $t_{j+1}=2^{1/a-1/b}t_j$, the inequality
		$K(\lambda t,\eta)\le\lambda K(t,\eta)$ for $\lambda\ge1$
		gives
		\begin{align}\label{feta2j2j+1}
			& \quad  \quad  \notag  2^{(j+1)/a}f_\eta(2^{j+1}) 
			\\ &\notag \stackrel{\eqref{eq:dyadic-quotient-function}}{=} 
			2^{(j+1)/a}  2^{-(j+1)/a}
			K\Bigl(t_{j+1},\eta;\,
			L_a(\M,\tau)/L_a(\M,\tau)^\A,\,
			L_b(\M,\tau)/L_b(\M,\tau)^\A\Bigr) \\ & \notag
			\,\, =
			K\Bigl(t_{j+1},\eta;\,
			L_a(\M,\tau)/L_a(\M,\tau)^\A,\,
			L_b(\M,\tau)/L_b(\M,\tau)^\A\Bigr) \\ &  \notag  \,\, \le 2^{1/a-1/b}\, K\Bigl(t_{j},\eta;\,
			L_a(\M,\tau)/L_a(\M,\tau)^\A,\,
			L_b(\M,\tau)/L_b(\M,\tau)^\A\Bigr)
			\\ &   \stackrel{\eqref{eq:dyadic-quotient-function}}{=}   2^{1/a-1/b}\,2^{j/a}
			f_\eta (2^j) = \frac{t_{j+1}} {t_j} \,2^{j/a} f_\eta (2^j).
		\end{align} 
		Applying \eqref{eq:adjacent-quotient-decomposition} at $j+1$,
		we obtain
		\[
		\begin{aligned}
			\|A_{j+1}\|_{L_a(\M,\tau)/L_a(\M,\tau)^\A}
			&
			\stackrel{
				\eqref{eq:adjacent-quotient-decomposition}}{\le} 2\cdot 2^{(j+1)/a}f_\eta(2^{j+1}) 
			\stackrel{\eqref{feta2j2j+1}}{\le}
			2\cdot 2^{1/a-1/b}\,2^{j/a}f_\eta(2^j),\\
			t_j\|B_{j+1}\|_{L_b(\M,\tau)/L_b(\M,\tau)^\A} 
			&\,\, 	=\frac{t_j}{t_{j+1}}
			\left(t_{j+1}\|B_{j+1}\|_{L_b(\M,\tau)/L_b(\M,\tau)^\A}\right)  
			\\
			&\stackrel{
				\eqref{eq:adjacent-quotient-decomposition}}{\le}  \frac{t_j}{t_{j+1}}
			\left(2\cdot 2^{(j+1)/a}f_\eta(2^{j+1})\right) 
			\stackrel{\eqref{feta2j2j+1}}{=}  2\cdot 2^{j/a}f_\eta(2^j).
		\end{aligned}
		\]
		Let $c_a$ be a quasi-triangle constant for
		$L_a(\M,\tau)/L_a(\M,\tau)^\A$. By
		\eqref{eq:adjacent-quotient-decomposition} at $j$, we have
		\[
		\begin{aligned}
			&\quad \|A_{j+1}-A_j\|_{L_a(\M,\tau)/L_a(\M,\tau)^\A}
			\\ & \le c_a\left(
			\|A_{j+1}\|_{L_a(\M,\tau)/L_a(\M,\tau)^\A}
			+\|A_j\|_{L_a(\M,\tau)/L_a(\M,\tau)^\A}
			\right)\\
			&\le c_a\left(
			2\cdot 2^{1/a-1/b}\,2^{j/a}f_\eta(2^j)
			+2\cdot 2^{j/a}f_\eta(2^j)
			\right)\\
			&=2c_a\bigl(2^{1/a-1/b}+1\bigr)\,2^{j/a}f_\eta(2^j). 
		\end{aligned}
		\]
		Since  $b>1$,  it follows that 
		\[
		\begin{aligned}
			&\quad t_j\|B_j-B_{j+1}\|_{L_b(\M,\tau)/L_b(\M,\tau)^\A}\\
			&\le
			t_j\|B_j\|_{L_b(\M,\tau)/L_b(\M,\tau)^\A}
			+t_j\|B_{j+1}\|_{L_b(\M,\tau)/L_b(\M,\tau)^\A}\\
			&\le
			2\cdot 2^{j/a}f_\eta(2^j)+2\cdot 2^{j/a}f_\eta(2^j)\\
			&=4\cdot 2^{j/a}f_\eta(2^j).
		\end{aligned}
		\]
		Taking $c_{a,b}=\max\{2c_a(2^{1/a-1/b}+1),4\}$, we obtain
		\[
		\begin{aligned}
			\|A_{j+1}-A_j\|_{L_a(\M,\tau)/L_a(\M,\tau)^\A}
			&\le c_{a,b}\,2^{j/a}f_\eta(2^j),\\
			t_j\|B_j-B_{j+1}\|_{L_b(\M,\tau)/L_b(\M,\tau)^\A}
			&\le c_{a,b}\,2^{j/a}f_\eta(2^j).
		\end{aligned}
		\]
		By the choice of $z_0$ and $z_1$, we have 
		\begin{align}\label{z0Laz1Lbtj}
			&  \notag \quad \quad  \|z_0\|_{L_a(\M,\tau)}+t_j\|z_1\|_{L_b(\M,\tau)}\\
			& \notag 
			\stackrel{\eqref{choicez0z1}}{\le } 
			2\|A_{j+1}-A_j\|_{L_a(\M,\tau)/L_a(\M,\tau)^\A}
			+2t_j\|B_j-B_{j+1}\|_{L_b(\M,\tau)/L_b(\M,\tau)^\A}\\
			&\,\, \le 4c_{a,b}\,2^{j/a}f_\eta(2^j).
		\end{align}
		
		Since $A_{j+1}-A_j=B_j-B_{j+1}$ and   the classes
		$z_0+L_a(\M,\tau)^\A$ and $z_1+L_b(\M,\tau)^\A$ have the same
		image under the canonical injections into
		$
		\left(
		L_a(\M,\tau)+L_b(\M,\tau) \right)/
		\bigl(L_a(\M,\tau)+L_b(\M,\tau)\bigr)^\A, 
		$
		it follows that  
		\[
		z_0+\bigl(L_a(\M,\tau)+L_b(\M,\tau)\bigr)^\A
		=
		z_1+\bigl(L_a(\M,\tau)+L_b(\M,\tau)\bigr)^\A,
		\]
		and hence
		\[
		z_0-z_1\in\bigl(L_a(\M,\tau)+L_b(\M,\tau)\bigr)^\A
		\stackrel{\text{Lem.\ref{lem:commutant-spectral}(1)}}{=}  L_a(\M,\tau)^\A +L_b(\M,\tau)^\A.
		\]
		Applying \eqref{eq:commutant-splitting} at $t=t_j$ and using
		the definition of the $K$-functional, we can choose
		$n_0\in L_a(\M,\tau)^\A$ and $n_1\in L_b(\M,\tau)^\A$ such that
		$
		z_0-z_1=n_0+n_1 
		$ and 
		\begin{align}\label{no+tjn1}
			&\quad \,  \quad  \notag  \|n_0\|_{L_a(\M,\tau)}+t_j\|n_1\|_{L_b(\M,\tau)}\\
			&\quad \,  \notag  \le
			2K\bigl(t_j,z_0-z_1;L_a(\M,\tau)^\A,L_b(\M,\tau)^\A\bigr)\\
			&\,\,\,\, \,  \notag   \overset{\eqref{eq:commutant-splitting}}{\le}  \left( 4\mathop{\max}\limits_{j=a,b}\|D_4\|_{L_j\to L_j}
			\right)  
			K\bigl(t_j,z_0-z_1;L_a(\M,\tau),L_b(\M,\tau)\bigr)
			\\ &  
			\notag \overset{ \text{$a<b$},  \eqref{DcnormLp}}{\le}  
			4\cdot 4^{1/a} 	K\bigl(t_j,z_0-z_1;L_a(\M,\tau),L_b(\M,\tau)\bigr) 
			\\
			& \notag  \quad \,   \le
			4\cdot 4^{1/a}
			\bigl(\|z_0\|_{L_a(\M,\tau)}+t_j\|z_1\|_{L_b(\M,\tau)}\bigr)\\
			&    \quad  
			\stackrel{\eqref{z0Laz1Lbtj}}{\le} 
			16\cdot 4^{1/a}c_{a,b}\,2^{j/a}f_\eta(2^j).
		\end{align}
		
		Set
		\[
		y_j:=z_0-n_0=z_1+n_1.
		\]
		Since $z_0-n_0\in L_a(\M,\tau)$ and $z_1+n_1\in L_b(\M,\tau)$,
		we have $y_j\in L_a(\M,\tau)\cap L_b(\M,\tau)$. Moreover,
		\[
		\begin{aligned}
			y_j+L_a(\M,\tau)^\A &=z_0-n_0 + L_a(\M,\tau)^\A
			\stackrel{\text{	$n_0\in L_a(\M,\tau)^\A$}}{=}
			z_0+L_a(\M,\tau)^\A
			\stackrel{\eqref{defz0z1AB}}{=} 
			A_{j+1}-A_j,\\
			y_j+L_b(\M,\tau)^\A
			&=z_1+n_1 + L_b(\M,\tau)^\A
			\stackrel{\text{	$n_1\in L_b(\M,\tau)^\A$}}{=}
			z_1+L_b(\M,\tau)^\A
			\stackrel{\eqref{defz0z1AB}}{=}  B_j-B_{j+1}.
		\end{aligned}
		\] 
		Let $Q_a$ be a  quasi-triangle inequality constant for $L_a(\M,\tau)$. 
		Then, 
		\[
		\begin{aligned}
			&\quad \quad  \|y_j\|_{L_a(\M,\tau)}+t_j\|y_j\|_{L_b(\M,\tau)}\\
			&\quad  =\|z_0-n_0\|_{L_a(\M,\tau)}
			+t_j\|z_1+n_1\|_{L_b(\M,\tau)}\\
			& \quad  \le Q_a\bigl(\|z_0\|_{L_a(\M,\tau)}+\|n_0\|_{L_a(\M,\tau)}\bigr)
			+t_j\bigl(\|z_1\|_{L_b(\M,\tau)}+\|n_1\|_{L_b(\M,\tau)}\bigr)\\
			& \quad  \le Q_a\Bigl[
			\bigl(\|z_0\|_{L_a(\M,\tau)}+t_j\|z_1\|_{L_b(\M,\tau)}\bigr)
			+\bigl(\|n_0\|_{L_a(\M,\tau)}+t_j\|n_1\|_{L_b(\M,\tau)}\bigr)
			\Bigr]\\
			&
			\stackrel{
				\eqref{z0Laz1Lbtj}, \eqref{no+tjn1}
			}{\le}  Q_a\bigl(1+4\cdot4^{1/a}\bigr)
			\bigl(\|z_0\|_{L_a(\M,\tau)}+t_j\|z_1\|_{L_b(\M,\tau)}\bigr)\\ 
			&\,\,\,\,\,   	\stackrel{
				\eqref{z0Laz1Lbtj} 
			}{\le} 
			4Q_a\bigl(1+4\cdot4^{1/a}\bigr)c_{a,b}\,2^{j/a}f_\eta(2^j), 
		\end{aligned}
		\] 
		which implies that  
		\[ \|y_j\|_{L_a(\M,\tau)} \leq
		4Q_a\bigl(1+4\cdot4^{1/a}\bigr)c_{a,b}\,2^{j/a}f_\eta(2^j) 
		\] and 
		\begin{eqnarray*}
			\|y_j\|_{L_b(\M,\tau)}
			& \le &  t_j^{-1}	4Q_a\bigl(1+4\cdot4^{1/a}\bigr)c_{a,b}\, 2^{j/a}f_\eta(2^j) \\ & 
			\stackrel{\text{$t_j=2^{j(1/a-1/b)}$}}{=}  &  4Q_a\bigl(1+4\cdot4^{1/a}\bigr)c_{a,b}\,2^{j/b}f_\eta(2^j).
		\end{eqnarray*}
		Taking $C_{a,b}:=4Q_a\bigl(1+4\cdot 4^{1/a}\bigr)c_{a,b}$
		gives \eqref{eq:transfer-j-lift}. 
	\end{proof}

	\begin{lemma}\label{lem:dyadic-quotient-representative} 
		
		Let
		\[
		\eta\in
		\bigl(L_a(\M,\tau)+L_b(\M,\tau)\bigr)
		\big/
		\bigl(L_a(\M,\tau)+L_b(\M,\tau)\bigr)^\A,
		\]
		and let $f_{\eta}$ be the corresponding step function defined in
		\eqref{eq:dyadic-quotient-function}. 
		If $f_{\eta}\in E$,  then
		there exists $Y\in E(\M,\tau)$ such that
		\[
		Y+\bigl(L_a(\M,\tau)+L_b(\M,\tau)\bigr)^\A=\eta,
		\qquad
		\|Y\|_{E(\M,\tau)}\le C_0\|f_{\eta}\|_E, 
		\]
		where $C_0$ depends only on $a,b,r,q,\rho$ and the constant $C$
		in \eqref{eq:transfer-dilations}. 
	\end{lemma}
	
	\begin{proof}
		If $\eta=0$, take $Y=0$. Suppose that $\eta\ne0$. For each $j\in\mathbb Z$,  it follows from the definitions of $f_\eta$ (see \eqref{eq:dyadic-quotient-function})
		and the $K$-functional that we may choose 
		$A_j\in L_a(\M,\tau)/L_a(\M,\tau)^\A$ and
		$B_j\in L_b(\M,\tau)/L_b(\M,\tau)^\A$ such that
		$\eta=A_j+B_j$ and
		\begin{equation}\label{eq:adjacent-quotient-decomposition2feta1}
			\|A_j\|_{L_a(\M,\tau)/L_a(\M,\tau)^\A}
			+t_j\|B_j\|_{L_b(\M,\tau)/L_b(\M,\tau)^\A}
			\le 2\cdot 2^{j/a}f_\eta(2^j).
		\end{equation}
		By Lemma~\ref{lem:adjacent-decompositions}, we can choose
		$y_j\in L_a(\M,\tau)\cap L_b(\M,\tau)$ satisfying 
		\begin{align}\label{Aj+1-Aj}
			y_j+L_a(\M,\tau)^\A=A_{j+1}-A_j,
			\qquad
			y_j+L_b(\M,\tau)^\A=B_j-B_{j+1} 
		\end{align}
		and 
		\begin{equation}\label{eq:transfer-j-lift1}
			\|y_j\|_{L_a(\M,\tau)}\le C_{a,b}\,2^{j/a}f_\eta(2^j),
			\qquad
			\|y_j\|_{L_b(\M,\tau)}\le C_{a,b}\,2^{j/b}f_\eta(2^j),
		\end{equation}
		where $C_{a,b}$ depends only on $a$ and $b$.  
		
		We show that the series
		\[
		Y:=\sum_{j=-\infty}^{\infty}y_j
		=\sum_{j=-\infty}^{0}y_j+\sum_{j=1}^{\infty}y_j.
		\]
		converges in $L_a(\M,\tau)+L_b(\M,\tau)$.
		It suffices to prove that $\sum_{j=-\infty}^{0}y_j$ converges in $L_a(\M,\tau)$
		and $\sum_{j=1}^{\infty}y_j$ converges  in      $L_b(\M,\tau)$.    
		
		For every $j\in\mathbb Z$, the function 
		$f_{\eta}=f_{\eta}(2^j)$ on $I_j=[2^j,2^{j+1})$ and $m(I_j)=2^j$. By symmetry of $E$,
		\[
		f_{\eta}(2^j)\varphi_E(2^j)
		=\|f_{\eta}(2^j){\bf1}_{I_j}\|_E
		\le\|f_{\eta}\|_E.
		\]
		Since
		$\varphi_E(1)
		\stackrel{\eqref{varphi1D}}{\le} 
		\|D_{2^{-j}}\|_{E\to E}\varphi_E(2^j)$,
		it follows that   
		\[
		f_\eta(2^j)
		\le \frac{\|f_\eta\|_E}{\varphi_E(2^j)} 
		\leq  \frac{\|D_{2^{-j}}\|_{E\to E}}{\varphi_E(1)}\|f_\eta\|_E
		\stackrel{	\eqref{eq:transfer-dilations}}{\le}  \frac{C}{\varphi_E(1)}\|f_\eta\|_E
		\begin{cases}
			2^{-j/r}, & j\le0,\\
			2^{-j/q}, & j>0.
		\end{cases}
		\] 
		Thus,  
		\[
		\begin{aligned}
			2^{j/a}f_\eta(2^j)
			&\le \frac{C}{\varphi_E(1)}\|f_\eta\|_E\,
			2^{j/a}2^{-j/r}
			= \frac{C}{\varphi_E(1)}\|f_\eta\|_E\,
			2^{j(1/a-1/r)}
			&& (j\le0),\\
			2^{j/b}f_\eta(2^j)
			&\le \frac{C}{\varphi_E(1)}\|f_\eta\|_E\,
			2^{j/b}2^{-j/q}
			= \frac{C}{\varphi_E(1)}\|f_\eta\|_E\,
			2^{j(1/b-1/q)}
			&& (j>0), 
		\end{aligned}
		\]
		which implies from $a<r$ and $q<b$ that 
		\begin{align}\label{sum<infty}
			\sum_{j=-\infty}^{0}
			\|y_j\|_{L_a(\M,\tau)}^\rho
			& \notag 
			\stackrel{\eqref{eq:transfer-j-lift1}}{\leq }	\sum_{j=-\infty}^{0} 
			\left( 
			C_{a,b}\,2^{j/a}f_\eta(2^j)
			\right)^\rho \\
			& \notag\, \le
			\left(\frac{C C_{a,b}\|f_\eta\|_E}{\varphi_E(1)}\right)^\rho
			\sum_{j=-\infty}^{0} 2^{j\rho(1/a-1/r)}
			<\infty,\\
			\sum_{j=1}^{\infty} 
			\|y_j\|_{L_b(\M,\tau)}^\rho
			&\le
			\left(\frac{C C_{a,b}\|f_\eta\|_E}{\varphi_E(1)}\right)^\rho
			\sum_{j=1}^{\infty} 
			2^{-j\rho(1/q-1/b)}
			<\infty.
		\end{align} 
		Since $0<\rho<\min\{1,a\}$ and $b>1$,  
		it follows from  \eqref{sum<infty}, the $\rho$-triangle inequality (see e.g.,  \cite[p.~292, Eq.~(7)]{FackKosaki1986})  and completeness of $L_a(\M,\tau)$ and $L_b(\M,\tau)$ that  
		\[
		Y:=\sum_{j=-\infty}^{0}y_j+\sum_{j=1}^{\infty} y_j 
		\in L_a(\M,\tau)+L_b(\M,\tau).
		\]

		For integers $L$ and $U$ with $L\le0<U$,   we have
		\begin{align}\label{equaBAUL}
			& \quad  \notag 	\left(\sum_{j=L}^U y_j\right)
			+\bigl(L_a(\M,\tau)+L_b(\M,\tau)\bigr)^\A 
			\stackrel{\eqref{Aj+1-Aj}}{=} 
			\sum_{j=L}^U(A_{j+1}-A_j)
			\\
			&
			=A_{U+1} -  A_L
			\stackrel{\text{ $\eta= A_{U+1} +B_{U+1}
					$
			}}{=}
			\eta-B_{U+1}-A_L. 
		\end{align}
		Since the canonical injections are contractive, it follows that 
		\begin{align*}
			& \notag \quad \quad 	\|A_L\|_{\bigl(L_a(\M,\tau)+L_b(\M,\tau)\bigr)
				\big/
				\bigl(L_a(\M,\tau)+L_b(\M,\tau)\bigr)^\A
			} 
			\\ 	& 	\leq  	\|A_L\|_{L_a(\M,\tau)/L_a(\M,\tau)^\A}
			\overset{\eqref{eq:adjacent-quotient-decomposition2feta1}}{\le}  2\cdot 2^{L/a}f_{\eta}(2^L)\longrightarrow0
			&& (L\to-\infty),
		\end{align*} 
		\begin{align*}
			& \quad \quad  	\|B_{U+1}\|_{\bigl(L_a(\M,\tau)+L_b(\M,\tau)\bigr)
				\big/
				\bigl(L_a(\M,\tau)+L_b(\M,\tau)\bigr)^\A
			} 
			\\ & 	\leq 	\|B_{U+1}\|_{L_b(\M,\tau)/L_b(\M,\tau)^\A}
			\overset{\eqref{eq:adjacent-quotient-decomposition2feta1}}{\le}   2\cdot 2^{(U+1)/b}f_{\eta}(2^{U+1})\longrightarrow0
			\quad (U\to\infty), 
		\end{align*} 
		Hence,  as $L\to-\infty$ and $U\to+\infty$, 
		\begin{align*}
			& 
			\quad   \quad 
			\left\|
			\sum_{j=L}^{U}y_j
			+\bigl(L_a(\M,\tau)+L_b(\M,\tau)\bigr)^\A
			-\eta
			\right\|_{
				(L_a(\M,\tau)+L_b(\M,\tau))/
				(L_a(\M,\tau)+L_b(\M,\tau))^\A}
			\\ &
			\stackrel{\eqref{equaBAUL}}{= }
			\left\|(\eta-B_{U+1}-A_L)-\eta\right\|_{
				\bigl(L_a(\M,\tau)+L_b(\M,\tau)\bigr)/
				\bigl(L_a(\M,\tau)+L_b(\M,\tau)\bigr)^\A} 	\longrightarrow 0.
		\end{align*}	 
		On the other hand, the definition of the quotient quasi-norm gives
		\[
		\begin{aligned}
			&\qquad 
			\left\|
			\left(\sum_{j=L}^{U}y_j-Y\right)
			+\bigl(L_a(\M,\tau)+L_b(\M,\tau)\bigr)^\A
			\right\|_{
				(L_a(\M,\tau)+L_b(\M,\tau))/
				(L_a(\M,\tau)+L_b(\M,\tau))^\A}
			\\
			&\le
			\left\|\sum_{j=L}^{U}y_j-Y\right\|_{L_a(\M,\tau)+L_b(\M,\tau)}
			=	\left\|\sum_{j=L}^{U}y_j-
			\sum_{j=-\infty}^{0}y_j
			- 
			\sum_{j=1}^{\infty}y_j
			\right\|_{L_a(\M,\tau)+L_b(\M,\tau)} 
			\\ & =\left\|-\sum_{j=-\infty}^{L-1}y_j
			-\sum_{j=U+1}^{\infty}y_j
			\right\|_{L_a(\M,\tau)+L_b(\M,\tau)}   
			\\ & 
			\stackrel{ \eqref{defLa+Lbnorm}}{  	\leq } 
			\left\|\sum_{j=-\infty}^{L-1}
			y_j\right\|_{L_a(\M,\tau)}
			+
			\left\|
			\sum_{j=U+1}^{\infty}
			y_j
			\right\|_{L_b(\M,\tau)}
			\stackrel{ \eqref{sum<infty}}{  	\longrightarrow}
			0,  \qquad L\to-\infty, \quad  U\to\infty. 
		\end{aligned}
		\]
		Since the quotient  $	(L_a(\M,\tau)+L_b(\M,\tau))/
		(L_a(\M,\tau)+L_b(\M,\tau))^\A$ is Hausdorff, uniqueness of the limit gives
		\[
		Y+\bigl(L_a(\M,\tau)+L_b(\M,\tau)\bigr)^\A=\eta.
		\]

		Fix $i\in\mathbb Z$.
		For $u\in I_i$, the decomposition
		\[
		Y=\sum_{j=-\infty}^{i} y_j+\sum_{j=i+1}^{\infty} y_j \in L_a(\M,\tau)+L_b(\M,\tau) 
		\]
		and the definition of $\mathcal K_Y$ give
		\begin{align*}
			\mathcal K_Y(u)
			& 	\stackrel{\eqref{defK_x}}{= } 
			2^{-i/a}K\bigl(t_i,Y;L_a(\M,\tau),L_b(\M,\tau)\bigr)
			\\ & 	\stackrel{ \eqref{defLa+Lbnorm}}{  	\leq }  
			2^{-i/a}
			\left\|\sum_{j=-\infty}^{i} y_j\right\|_{L_a(\M,\tau)}
			+2^{-i/a}t_i
			\left\|\sum_{j=i+1}^{\infty} y_j\right\|_{L_b(\M,\tau)}.
		\end{align*}
		Since $2^{-i/a}t_i=2^{-i/a} 2^{i(1/a-1/b)}=2^{-i/b}$, the $\rho$-triangle inequalities
		and \eqref{eq:transfer-j-lift1} yield
		\[
		\mathcal K_Y(u)^\rho
		\le C_{a,b}^{\rho}\left[
		\sum_{j=-\infty}^{i} 2^{-(i-j)\rho/a}f_{\eta}(2^j)^\rho
		+
		\sum_{j=i+1}^{\infty} 2^{(j-i)\rho/b}f_{\eta}(2^j)^\rho
		\right].
		\]
		Let $u\in I_i$ and let $m\ge0$ be an integer.
		Since $2^{-m}u\in I_{i-m}$ and $2^mu\in I_{i+m}$, it follows that 
		\[
		\begin{aligned}
			(D_{2^m}f_\eta)(u)
			&=f_\eta(2^{-m}u)=f_\eta(2^{i-m}),\\
			(D_{2^{-m}}f_\eta)(u)
			&=f_\eta(2^mu)=f_\eta(2^{i+m}), 
		\end{aligned}
		\]
		which implies that 
		\[
		\mathcal K_Y^\rho
		\le C_{a,b}^{\rho}
		\left[
		\sum_{m=0}^\infty
		2^{-m\rho/a}(D_{2^m}f_{\eta})^\rho
		+
		\sum_{m=1}^\infty
		2^{m\rho/b}(D_{2^{-m}}f_{\eta})^\rho
		\right].
		\] 
		Observe that,  $f_\eta\in E=F^{(\rho)}$ by hypothesis.  
		Applying the triangle inequality in $F$ to the partial sums,
		then using the Fatou property of $F$, we obtain
		\[
		\|\mathcal K_Y^\rho\|_F		
		\stackrel{	\eqref{eq:transfer-dilations}}{\le }
		(C_{a,b}C)^{\rho}\left[
		\sum_{m=0}^\infty 2^{-m\rho(1/a-1/r)}
		+
		\sum_{m=1}^\infty 2^{-m\rho(1/q-1/b)}
		\right]\|f_{\eta}\|_E^\rho, 
		\]
		which implies that  $\mathcal K_Y\in E$. 
		By Lemma~\ref{lem:dyadic-k-profile},  we conclude that 
		there exists a constant  $C_0$,  depends only on $a,b,r,q,\rho$ and the constant $C$
		in \eqref{eq:transfer-dilations}, such that 	$	\|Y\|_{E(\M,\tau)}\le C_0\|f_{\eta}\|_E. 
		$ 
	\end{proof}

	For each integer $N\ge0$, we now  construct a space $\mathcal E_N(\M,\tau)$
	whose quasi-norm is equivalent to the $E$-quasi-norm of
	$\mathcal K_x$ restricted to $[2^{-N},2^{N+1})$.
	The comparison constant will be independent of $N$.

	For $t>0$, let $\mathcal F_t=L_{a/\rho}+ L_{b/\rho}$ with norm
	\[
	\|h\|_{\mathcal F_t}
	=K(t^\rho,h;L_{a/\rho},L_{b/\rho}), 
	\qquad \forall h\in L_{a/\rho}+L_{b/\rho}.
	\]
	Since $a/\rho,b/\rho>1$, it follows from  	Lemma~\ref{lem:weighted-sums} that each $\mathcal F_t$ is a fully symmetric
	function space with the Fatou property.
	
	For each integer $N\ge0$, let $F_N$ denote
	$L_{a/\rho}+L_{b/\rho}$ equipped with the norm
	\begin{align}\label{defFNnorm}
		\|h\|_{F_N}
		=\left\|\sum_{j=-N}^{N} 2^{-j\rho/a}
		\|h\|_{\mathcal F_{t_j}}{\bf1}_{I_j}\right\|_F,
	\end{align}
	and set $\mathcal E_N=F_N^{(\rho)}$.

	\begin{lemma}\label{lem:finite-dyadic-norm}
		\begin{enumerate}
			\item For every integer $N\ge0$, $F_N$ is a fully symmetric
			function space with the Fatou property, and, as sets,
			\[
			\mathcal E_N=L_a+L_b.
			%\qquad	\mathcal E_N(\M,\tau)=L_a(\M,\tau)+L_b(\M,\tau).
			\]
			
			\item 
			For every integer $N\ge0$ and every $x\in \mathcal E_N(\M,\tau)$, 
			\begin{equation}\label{eq:finite-dyadic-comparison}
				\|x\|_{\mathcal E_N(\M,\tau)}
				\asymp_{a,b,\rho}  \bigl\|\mathcal K_x{\bf1}_{[2^{-N},2^{N+1})}\bigr\|_E , 
			\end{equation}  
			where 	the comparison constants  depend only on $a,b,\rho$.  
		\end{enumerate}
		
	\end{lemma}

	\begin{proof}
		(1)	Fix an integer $N\ge0$ and let $h\in\mathcal F_1$.
		Since $t_0=2^{0\cdot (1/a-1/b)}=1$,  it follows that 	\begin{align}\label{lowerbound}
			\|h\|_{F_N}
			=\left\|\sum_{j=-N}^{N}2^{-j\rho/a}
			\|h\|_{\mathcal F_{t_j}}{\bf1}_{I_j}\right\|_F
			\ge \|{\bf1}_{I_0}\|_F\,\|h\|_{\mathcal F_1}.
		\end{align}
		
		Fix $j\in\mathbb Z$. For every decomposition
		$h=h_0+h_1$ with $h_0\in L_{a/\rho}$ and $h_1\in L_{b/\rho}$,
		\[
		\|h_0\|_{L_{a/\rho}}+t_j^\rho\|h_1\|_{L_{b/\rho}}
		\le \max\{1,t_j^\rho\}
		\bigl(\|h_0\|_{L_{a/\rho}}+\|h_1\|_{L_{b/\rho}}\bigr).
		\]
		Taking the infimum over all such decompositions gives
		\[
		\|h\|_{\mathcal F_{t_j}}
		=K(t_j^\rho,h;L_{a/\rho},L_{b/\rho})
		\le \max\{1,t_j^\rho\}\|h\|_{\mathcal F_1}, 
		\]
		which implies that 
		\begin{align}\label{upperbound}
			\|h\|_{F_N}
			\le \left\|\sum_{j=-N}^{N}2^{-j\rho/a}
			\max\{1,t_j^\rho\}{\bf1}_{I_j}\right\|_F
			\|h\|_{\mathcal F_1}.
		\end{align}
		For fixed $N$, the two bounds  \eqref{lowerbound} and \eqref{upperbound} show that $\norm{\cdot}_{F_N}$
		is equivalent to the complete norm $\norm{\cdot}_{\mathcal F_1}$.
		Hence, $(F_N, \norm{\cdot}_{F_N})$ is complete.
		
		Let $h\in F_N$ and let $g$ be a measurable function such that
		$g\prec\prec h$. For each integer $j$ with $-N\le j\le N$,
		we have $h\in\mathcal F_{t_j}$ because
		$F_N=\mathcal F_{t_j}=L_{a/\rho}+L_{b/\rho}$ as sets.
		By full symmetry of $\mathcal F_{t_j}$,
		\[
		g\in\mathcal F_{t_j}
		\qquad\text{and}\qquad
		\|g\|_{\mathcal F_{t_j}}\le\|h\|_{\mathcal F_{t_j}}, 
		\] 
		which implies that 
		$\|g\|_{F_N}\le\|h\|_{F_N}$.

		If $0\le h_i\uparrow h$ and $\sup_i\|h_i\|_{F_N}<\infty$, then
		$\sup_i\|h_i\|_{\mathcal F_1}<\infty$ by the lower bound above.
		The Fatou property of $\mathcal F_1$ gives $h\in \mathcal F_1$. For every
		$-N\le j\le N$, the Fatou property of $\mathcal F_{t_j}$ gives
		$\|h_i\|_{\mathcal F_{t_j}}\uparrow\|h\|_{\mathcal F_{t_j}}$. Hence
		\[
		\sum_{j=-N}^{N}2^{-j\rho/a}\|h_i\|_{\mathcal F_{t_j}}{\bf1}_{I_j}
		\uparrow
		\sum_{j=-N}^{N}2^{-j\rho/a}\|h\|_{\mathcal F_{t_j}}{\bf1}_{I_j}.
		\]
		The Fatou property of $F$ now gives
		$\|h_i\|_{F_N}\uparrow\|h\|_{F_N}$. 
		
		Let $f\in S(0,\infty)$. By the definition of
		$\mathcal E_N=F_N^{(\rho)}$,
		\[
		f\in\mathcal E_N
		\quad\Longleftrightarrow\quad |f|^\rho\in F_N
		\quad\Longleftrightarrow\quad |f|^\rho\in L_{a/\rho}+L_{b/\rho},
		\]
		where the second equivalence follows from
		$F_N=L_{a/\rho}+L_{b/\rho}$ as sets.
		Applying Lemma~\ref{lem:weighted-sums} to $(L_a,L_b)$
		with power $\rho$ and $t=1$ gives
		\[
		|f|^\rho\in L_{a/\rho}+L_{b/\rho}
		\quad\Longleftrightarrow\quad f\in L_a+L_b.
		\]
		Hence $\mathcal E_N=L_a+L_b\subseteq S_0(0,\infty)$ as sets.

		(2)
		For $x\in  \mathcal E_N(\M,\tau)= L_a(\M,\tau)+L_b(\M,\tau)$ and $t>0$. Then
		\begin{equation}\label{eq:transfer-power-k1}
			\begin{aligned}
				\|\mu(x)^\rho\|_{\mathcal F_t}^{1/\rho} 
				&\overset{\eqref{eq:sum-power}}{\asymp_{\rho}}
				K(t,\mu(x);L_a,L_b)\\
				&\overset{\eqref{eq:scalar-operator}}{\asymp_{a,b}}
				K(t,x;L_a(\M,\tau),L_b(\M,\tau)).
			\end{aligned}
		\end{equation}
		The comparison constants depend only on $a,b,\rho$.
		Since  	$\mathcal E_N=F_N^{(\rho)}$, $E=F^{(\rho)}$ and the intervals $I_j$ are disjoint, it follows that 
		\begin{equation}\label{eq:transfer-window}
			\begin{aligned}
				\|x\|_{\mathcal E_N(\M,\tau)}^\rho
				&=\|\mu(x)^\rho\|_{F_N}
				\stackrel{\eqref{defFNnorm}}{=}
				\left\|\sum_{j=-N}^{N}2^{-j\rho/a}
				\|\mu(x)^\rho\|_{\mathcal F_{t_j}}
				{\bf1}_{I_j}\right\|_F
				\\ & =
				\left\|
				\left(  \sum_{j=-N}^{N}2^{-j/a}
				\|\mu(x)^\rho\|_{\mathcal F_{t_j}} ^{1/\rho}  
				{\bf1}_{I_j} 
				\right)^{\rho }  \right\|_F
				\\
				&=\left\|\sum_{j=-N}^{N}2^{-j/a}
				\|\mu(x)^\rho\|_{\mathcal F_{t_j}}^{1/\rho} 
				{\bf1}_{I_j}\right\|_E^\rho , 
			\end{aligned}
		\end{equation} 
		which implies that 
		\[
		\begin{aligned}
			\|x\|_{\mathcal E_N(\M,\tau)}
			&
			\stackrel{\eqref{eq:transfer-window}}{=}
			\left\|\sum_{j=-N}^{N}2^{-j/a}
			\|\mu(x)^\rho\|_{\mathcal F_{t_j}}^{1/\rho}
			{\bf1}_{I_j}\right\|_E\\
			&\, \overset{\eqref{eq:transfer-power-k1}}{\asymp_{a,b,\rho}}
			\left\|\sum_{j=-N}^{N}2^{-j/a}
			K\bigl(t_j,x;L_a(\M,\tau),L_b(\M,\tau)\bigr)
			{\bf1}_{I_j}\right\|_E\\
			&\overset{\eqref{defK_x}}{=}
			\left\|\mathcal K_x{\bf1}_{[2^{-N},2^{N+1})}\right\|_E .
		\end{aligned}
		\]
		By the procedure, 	the comparison constants   depend
		only on $a,b,\rho$. This proves \eqref{eq:finite-dyadic-comparison} for every
		integer $N\ge0$.
	\end{proof}

	\begin{lemma}\label{lem:general-k-transfer}
		Suppose that $E\subseteq S_0(0,\infty)$. Let
		$\delta:\A\to E(\M,\tau)$ be a derivation. If $\delta=\delta_T$
		for some $T\in L_a(\M,\tau)+L_b(\M,\tau)$, then there exists
		$S\in E(\M,\tau)$ such that
		\[
		\delta=\delta_S,\qquad
		\|S\|_{E(\M,\tau)}\lesssim_{a,b,r,q,\rho,C} \|\delta\|_{\A\to E(\M,\tau)}.
		\] 
		%The constant implicit in $\lesssim$ depend	only on $a,b,r,q,\rho$ and the constant in 	\eqref{eq:transfer-dilations}.
	\end{lemma}
	
	\begin{proof}
		It suffices to prove the assertion when the given implementer
		$T$ belongs to $L_a(\M,\tau)+L_b(\M,\tau)$ with $b>1$.
		Suppose that $b\le1$. To show that the given implementer $T$
		belongs to $L_a(\M,\tau)+L_2(\M,\tau)$, it suffices to prove
		\[
		L_b(\M,\tau)\subseteq L_a(\M,\tau)+L_2(\M,\tau).
		\]
		Let $x\in L_b(\M,\tau)$ and set $e=e^{|x|}(1,\infty)$.
		Since $t^a\le t^b$ for $t>1$ and $t^2\le t^b$ for $0\le t\le1$,
		spectral calculus gives
		\[
		\begin{aligned}
			\tau(|xe|^a)
			&=\tau(|x|^a e)\le\tau(|x|^b e)<\infty,\\
			\tau\bigl(|x({\bf1}-e)|^2\bigr)
			&=\tau\bigl(|x|^2({\bf1}-e)\bigr)
			\le\tau\bigl(|x|^b({\bf1}-e)\bigr)<\infty.
		\end{aligned}
		\]
		Thus $xe\in L_a(\M,\tau)$ and $x({\bf1}-e)\in L_2(\M,\tau)$, i.e.,   $x=xe+x({\bf1}-e)\in L_a(\M,\tau)+L_2(\M,\tau)$.
		Since $T\in L_a(\M,\tau)+L_b(\M,\tau)$ by hypothesis, it follows
		that $T\in L_a(\M,\tau)+L_2(\M,\tau)$. 
		Henceforth assume $b>1$.

		By Proposition~\ref{combinationinner}(1), $\widetilde\delta$ is
		continuous on $\widetilde\A$. Since $\delta=\widetilde\delta|_{\A}$, it follows that 
		\[
		\|\delta\|_{\A\to E(\M,\tau)}
		\le \|\widetilde\delta\|_{\widetilde\A\to E(\M,\tau)}<\infty.
		\]
		To obtain an implementer in $E(\M,\tau)$, it suffices to find
		$S\in E(\M,\tau)$ such that
		\[
		S+\bigl(L_a(\M,\tau)+L_b(\M,\tau)\bigr)^\A
		=
		T+\bigl(L_a(\M,\tau)+L_b(\M,\tau)\bigr)^\A.  
		\]
		Indeed, equality of the two cosets means that
		$S-T\in\bigl(L_a(\M,\tau)+L_b(\M,\tau)\bigr)^\A$.
		Thus $[S-T,a]=0$ for every $a\in\A$, and hence
		\[
		\delta_S(a)=[S,a]=[T,a]=\delta(a)
		\qquad(a\in\A).
		\] 
		By Lemma~\ref{lem:dyadic-quotient-representative}, if
		$f_{T+(L_a(\M,\tau)+L_b(\M,\tau))^\A}\in E$, then such an $S$
		can be chosen with
		\[
		\|S\|_{E(\M,\tau)}
		\lesssim \bigl\|f_{T+(L_a(\M,\tau)+L_b(\M,\tau))^\A}\bigr\|_E.
		\]  
		Throughout the proof, the constants implicit in $\lesssim$ depend
		only on $a,b,r,q,\rho$ and the constant in
		\eqref{eq:transfer-dilations}.

		Fix an integer $N\ge0$ and let $x\in E(\M,\tau)$.
		By Lemma~\ref{lem:dyadic-k-profile}, $\mathcal K_x\in E$ and
		$x\in L_a(\M,\tau)+L_b(\M,\tau)$.  
		Since
		\[
		L_a(\M,\tau)+L_b(\M,\tau)=\mathcal E_N(\M,\tau)
		\]
		by Lemma~\ref{lem:finite-dyadic-norm}(1), we may apply
		\eqref{eq:finite-dyadic-comparison} to $x$.   Thus, 
		\begin{align}\label{embed}
			\|x\|_{\mathcal E_N(\M,\tau)}
			\overset{\eqref{eq:finite-dyadic-comparison}}{\lesssim_{a,b,\rho}}
			\bigl\|\mathcal K_x{\bf1}_{[2^{-N},2^{N+1})}\bigr\|_E
			\le \|\mathcal K_x\|_E
			\overset{\eqref{eq:transfer-profile}}{\lesssim}
			\|x\|_{E(\M,\tau)}.
		\end{align}
		The comparison constants in \eqref{eq:finite-dyadic-comparison}
		and \eqref{eq:transfer-profile} are independent of $N$.  	
		In particular, 	
		applying ~\eqref{embed} to $x=\delta(z)$ and taking the
		supremum over $z\in B_\A$, we obtain 
		\begin{align}\label{deltanormleq}
			\|\delta\|_{\A\to\mathcal E_N(\M,\tau)}
			\lesssim \|\delta\|_{\A\to E(\M,\tau)}. 
		\end{align}
		
		Let $m$ be the least odd integer such that $m\ge3$ and $\rho m\ge1$.
		By Lemma~\ref{lem:finite-dyadic-norm}, $F_N$ is fully symmetric
		with the Fatou property,
		$\mathcal E_N=F_N^{(\rho)}\subseteq S_0(0,\infty)$, and
		\[
		T\in L_a(\M,\tau)+L_b(\M,\tau)=\mathcal E_N(\M,\tau).
		\]
		Applying Proposition~\ref{prop:power-distance} to $T$ with
		exponent $\rho$, we obtain
		\begin{equation}\label{eq:transfer-distance}
			\begin{aligned}
				&\quad\quad  \dist_{\mathcal E_N(\M,\tau)}
				\bigl(T,\mathcal E_N(\M,\tau)^\A\bigr)\\
				&\overset{\eqref{estimatedis}}{\le}
				D_{\rho,m}\sup\limits_{u\in\U(\widetilde\A)}
				\|\widetilde{\delta_T}(u)\|_{\mathcal E_N(\M,\tau)}\\
				&\,\, =
				D_{\rho,m}\sup\limits_{u\in\U(\widetilde\A)}
				\|\widetilde\delta(u)\|_{\mathcal E_N(\M,\tau)}
				\le
				D_{\rho,m}\|\widetilde\delta\|_{\widetilde\A\to\mathcal E_N(\M,\tau)}\\
				&\overset{\eqref{normdeltaextend}}{\le}
				2D_{\rho,m}\|\delta\|_{\A\to\mathcal E_N(\M,\tau)}
				\overset{\eqref{deltanormleq}}{\lesssim}
				\|\delta\|_{\A\to E(\M,\tau)}.
			\end{aligned}
		\end{equation}
		Here  $\widetilde\delta=\widetilde\delta_T$ on $\widetilde\A$ follows from $\delta_T=\delta$ on $\A$.
		
		Let $v\in\mathcal E_N(\M,\tau)^\A$. Since
		$T-v\in\mathcal E_N(\M,\tau)=L_a(\M,\tau)+L_b(\M,\tau)$,
		we may take any decomposition
		\[
		T-v=x_0+x_1,\qquad
		x_0\in L_a(\M,\tau),\quad x_1\in L_b(\M,\tau).
		\]
		Thus, 
		\begin{eqnarray}\label{decoTquo}
			&&  \notag 	T+\bigl(L_a(\M,\tau)+L_b(\M,\tau)\bigr)^\A \\ 
			&= &\notag  (x_0+x_1+v)+\bigl(L_a(\M,\tau)+L_b(\M,\tau)\bigr)^\A\\
			&
			= & \notag  (x_0+x_1)+\bigl(L_a(\M,\tau)+L_b(\M,\tau)\bigr)^\A
			\\ & \stackrel{\text{Lem.\ref{lem:commutant-spectral}(1)}}{=} &  \bigl(x_0+L_a(\M,\tau)^\A\bigr)
			+\bigl(x_1+L_b(\M,\tau)^\A\bigr). 
		\end{eqnarray}    
		Fix $t>0$. Using the above decomposition \eqref{decoTquo}, we obtain 
		\[
		\begin{aligned}
			&\quad \quad  K\left(t,T+\bigl(L_a(\M,\tau)+L_b(\M,\tau)\bigr)^\A;
			L_a(\M,\tau)/L_a(\M,\tau)^\A,
			L_b(\M,\tau)/L_b(\M,\tau)^\A
			\right)\\
			&\quad\le
			\bigl\|x_0+L_a(\M,\tau)^\A\bigr\|_{L_a(\M,\tau)/L_a(\M,\tau)^\A}
			+t\bigl\|x_1+L_b(\M,\tau)^\A\bigr\|_{L_b(\M,\tau)/L_b(\M,\tau)^\A}\\
			&\,\,\,\,  \overset{\eqref{defquotientnorm}}{\le}  \|x_0\|_{L_a(\M,\tau)}+t\|x_1\|_{L_b(\M,\tau)}, 
		\end{aligned}
		\]  
		where we used the fact that 
		\(0\in L_a(\M,\tau)^\A, L_a(\M,\tau)^\A\).  
		Taking the infimum over all such decompositions of $T-v$ gives,
		for every $t>0$, 
		\begin{align}\label{KTquoleqKT-v}
			&  \notag  \quad \quad 	K\left(t,T+\bigl(L_a(\M,\tau)+L_b(\M,\tau)\bigr)^\A;
			L_a(\M,\tau)/L_a(\M,\tau)^\A,
			L_b(\M,\tau)/L_b(\M,\tau)^\A
			\right) 
			\\ &  \notag 
			\leq 
			\inf_{\substack{T-v=x_0+x_1\\
					x_0\in L_a(\M,\tau),\ x_1\in L_b(\M,\tau)}}
			\left(\|x_0\|_{L_a(\M,\tau)}+t\|x_1\|_{L_b(\M,\tau)}\right)
			\\ & 	=K\bigl(t,T-v;L_a(\M,\tau),L_b(\M,\tau)\bigr).   
		\end{align}

		Fix $j\in\mathbb Z$ and let $u\in I_j$. Applying the preceding
		inequality at $t=t_j$ gives
		\[
		\begin{aligned}
			&\quad \quad  f_{T+(L_a(\M,\tau)+L_b(\M,\tau))^\A}(u)\\ 
			&\,  \overset{\eqref{eq:dyadic-quotient-function}}{=}   
			2^{-j/a}K\Bigl(
			t_j,T+\bigl(L_a(\M,\tau)+L_b(\M,\tau)\bigr)^\A;\\
			&\hspace{5em}
			L_a(\M,\tau)/L_a(\M,\tau)^\A,\,
			L_b(\M,\tau)/L_b(\M,\tau)^\A\Bigr)\\
			&\stackrel{\eqref{KTquoleqKT-v}}{\le} 
			2^{-j/a}K\bigl(t_j,T-v;L_a(\M,\tau),L_b(\M,\tau)\bigr)\\
			&\, \overset{\eqref{defK_x}}{=}\mathcal K_{T-v}(u).
		\end{aligned}
		\]
		Consequently,               
		\[
		\begin{aligned}
			\bigl\|f_{T+(L_a(\M,\tau)+L_b(\M,\tau))^\A}
			{\bf1}_{[2^{-N},2^{N+1})}
			\bigr\|_E
			&\,\, \le 
			\bigl\|\mathcal K_{T-v}
			{\bf1}_{[2^{-N},2^{N+1})}\bigr\|_E\\
			&\overset{\eqref{eq:finite-dyadic-comparison}}{\lesssim_{a,b,\rho}}
			\|T-v\|_{\mathcal E_N(\M,\tau)}.
		\end{aligned}
		\] Taking the infimum over $v\in\mathcal E_N(\M,\tau)^\A$, we obtain
		\[
		\begin{aligned}
			&\quad \quad \bigl\|f_{T+(L_a(\M,\tau)+L_b(\M,\tau))^\A}
			{\bf1}_{[2^{-N},2^{N+1})}\bigr\|_E \\
			& 	\,\, \lesssim_{a,b,\rho} 
			\dist_{\mathcal E_N(\M,\tau)}
			\bigl(T,\mathcal E_N(\M,\tau)^\A\bigr)  
			\stackrel{\eqref{eq:transfer-distance}}{ \lesssim }  \|\delta\|_{\A\to E(\M,\tau)} .
		\end{aligned}
		\]
		Since ${\bf1}_{[2^{-N},2^{N+1})}\uparrow{\bf1}_{(0,\infty)}$
		as $N\to\infty$, the Fatou property of $E=F^{(\rho)}$ gives
		\begin{equation}\label{eq:transfer-quotient-profile}
			f_{T+(L_a(\M,\tau)+L_b(\M,\tau))^\A}\in E,\qquad
			\bigl\|f_{T+(L_a(\M,\tau)+L_b(\M,\tau))^\A}\bigr\|_E
			\lesssim \|\delta\|_{\A\to E(\M,\tau)} .
		\end{equation}
		Combining Lemma~\ref{lem:dyadic-quotient-representative} with
		\eqref{eq:transfer-quotient-profile}, we obtain $S\in E(\M,\tau)$
		such that $\delta=\delta_S$ and
		\[
		\|S\|_{E(\M,\tau)}	\lesssim \|\delta\|_{\A\to E(\M,\tau)}.
		\] 
	\end{proof}

	\begin{proposition}\label{prop:power-dilation-innerness}
		Let $F$ be a fully symmetric function space with the Fatou property,
		let $0<r<\infty$, and set $E=F^{(r)}$. 
		Suppose that, for some $0<q<\infty$ and $C>0$,
		\begin{equation}\label{eq:contracting-dilations}
			\|D_t\|_{E\to E}\leq   Ct^{1/q}\qquad(0<t\le1).
		\end{equation}
		For every semifinite von Neumann algebra  $(\M,\tau)$, every $C^*$-subalgebra
		$\A\subseteq\M$ and every derivation $\delta:\A\to E(\M,\tau)$,
		there exists $S\in E(\M,\tau)$ such that
		\[
		\delta=\delta_S,\qquad
		\|S\|_{E(\M,\tau)}\lesssim \|\delta\|_{\A\to E(\M,\tau)}.
		\]  The implicit constant is independent of $\M$, $\tau$, $\A$,
		and $\delta$.   
	\end{proposition}
	
	\begin{proof}  
		\noindent\emph{Step 1. Find an implementer of $\delta$ in
			$L_a(\M,\tau)+L_b(\M,\tau)$.}  
		Fix \begin{align}\label{r0minrq1}
			0<r_0<\min\{r,q\}. 
		\end{align}

		To apply
		Lemma~\ref{lem:sum-implementer}, we first show that
		$\delta(\A)\subseteq  S_0(\M,\tau)$. 	
		Fix $f\in E$ and $t\ge1$.  	
		Since $E=F^{(r)}$, we have
		\begin{align}\label{DtfErnorm}
			\|D_t f\|_E^r
			=\|D_t(|f|^r)\|_F
			\overset{\eqref{normDc}}{\le}
			t\bigl\||f|^r\bigr\|_F
			=t\|f\|_E^r.
		\end{align} 
		Since $t^{1/r}
		\stackrel{\eqref{r0minrq1}}{\le}  t^{1/r_0}$ whenever $t\ge1$, combining  estimate \eqref{DtfErnorm}
		with \eqref{eq:contracting-dilations} gives
		\begin{align}\label{DtnormC1}
			\|D_t\|_{E\to E}\le C_1\max\{t^{1/r_0},t^{1/q}\}
			\qquad(t>0),\qquad C_1=\max\{1,C\}. 
		\end{align}
		For $f\in E$ and $t\ge1$, we have $0<1/t\le1$, and hence, 	
		\[
		\mu(t;f)
		\stackrel{\eqref{eq:mu-dilation-bound}}{\le} 	\frac{	\|D_{1/t}\|_{E\to E} }{\varphi_E(1)} \|f\|_E
		\stackrel{\eqref{DtnormC1}, \eqref{r0minrq1}}{  \leq  } 
		\frac{C_1}{\varphi_E(1)}t^{-1/q}\|f\|_E
		\longrightarrow0\qquad(t\to\infty).
		\]
		Hence $E\subseteq S_0(0,\infty)$ and
		$E(\M,\tau)\subseteq S_0(\M,\tau)$.

		By Proposition~\ref{combinationinner}(1) applied on $\widetilde\A$,
		$\delta$ is bounded on $\A$. For every $t>0$,
		\[
		\begin{aligned}
			\sup_{x\in B_\A}\mu(t;\delta(x))
			&\,\,  \overset{\eqref{eq:mu-dilation-bound}}{\le}
			\frac{\|D_{1/t}\|_{E\to E}}{\varphi_E(1)}
			\|\delta\|_{\A\to E(\M,\tau)}\\
			&
			\stackrel{\eqref{DtnormC1}}{\le}
			\frac{C_1}{\varphi_E(1)}\|\delta\|_{\A\to E(\M,\tau)}
			\max\{t^{-1/r_0},t^{-1/q}\}.
		\end{aligned}
		\]
		
		Choose $0<a<r_0$ and $\max\{q,2\}<b<\infty$.
		Lemma~\ref{lem:sum-implementer} gives
		$T\in L_a(\M,\tau)+L_b(\M,\tau)$ with $\delta=\delta_T$.
		
		\smallskip
		\noindent\emph{Step 2. Find an implementer of $\delta$ in $E(\M,\tau)$.}
		Fix $0<\rho<\min\{a,1\} $. Since $\rho<a<r_0<r$,  it follows that 
		$r/\rho>1$.  The space $F^{(r/\rho)}$
		is fully symmetric and has the Fatou property by the power-space
		facts in Section~\ref{sec:preliminaries}. For every $f\in E=F^{(r)}$,
		\[
		\|f\|_{(F^{(r/\rho)})^{(\rho)}}
		=\bigl\||f|^\rho\bigr\|_{F^{(r/\rho)}}^{1/\rho}
		=\bigl\||f|^r\bigr\|_F^{1/r}
		=\|f\|_E .
		\]
		Thus $E=(F^{(r/\rho)})^{(\rho)}$.  By Step~1, $\delta=\delta_T$ for some
		$T\in L_a(\M,\tau)+L_b(\M,\tau)$. 
		Since  
		$0<\rho<a<r_0<q<b$, and \eqref{DtnormC1} holds,  it follows from  Lemma~\ref{lem:general-k-transfer} that there exists 
		$S\in E(\M,\tau)$ with $\delta=\delta_S$ and
		$\|S\|_{E(\M,\tau)}\lesssim \|\delta\|_{\A\to E(\M,\tau)}$.
	\end{proof}

We are now ready to prove
Theorem~\ref{thm:interpolation-innerness}. 
	
	\begin{proof}[Proof of Theorem~\ref{thm:interpolation-innerness}]
		To apply Proposition~\ref{prop:power-dilation-innerness} to
		$E=(E_0,E_1)_{\theta,s}$, we prove that $E\simeq F^{(r)}$
		for  some $0<r<\infty$  and some  fully symmetric function space $F$ with the Fatou property
		and that $E$ satisfies \eqref{eq:contracting-dilations}.
		
		\smallskip
		\noindent\emph{Step 1. The representation $E\simeq F^{(r)}$.}
By Lemma~\ref{lem:weighted-sums}, there exist
$0<r<\min\{1,q_0,q_1,s\}$ and fully symmetric function spaces
$F_0,F_1$ with the Fatou property such that
\[
E_j\simeq F_j^{(r)}\qquad(j=0,1).
\]     Set
		\begin{align}\label{interFdef}
		F=(F_0,F_1)_{\theta,s/r},\qquad \infty/r=\infty.
		\end{align}

		We now show that $E=F^{(r)}$ with equivalent quasi-norms.  
		By Lemma~\ref{lem:weighted-sums} at $t=1$,
		\[
		f\in E_0+E_1
		\quad\Longleftrightarrow\quad
		|f|^r\in F_0+F_1.
		\]
		Fix $f\in E_0+E_1$. Choose decompositions
		\[
		f=f_0+f_1,\qquad |f|^r=h_0+h_1,
		\qquad f_j\in E_j,\quad h_j\in F_j\quad(j=0,1).
		\]
		By the definition of the $K$-functional, for every $t>0$,
		\[
		\begin{aligned}
			0\le K(t,f;E_0,E_1)
			&\le \|f_0\|_{E_0}+t\|f_1\|_{E_1}<\infty,\\
			0\le K(t^r,|f|^r;F_0,F_1)
			&\le \|h_0\|_{F_0}+t^r\|h_1\|_{F_1}<\infty.
		\end{aligned}
		\]
	Observe that, 
		\begin{align}\label{tthetarequiv}
			\bigl[t^{-\theta}K(t,f;E_0,E_1)\bigr]^r
			=t^{-r\theta}K(t,f;E_0,E_1)^r \overset{\eqref{eq:sum-power}}{\asymp_r}
		 (t^r)^{-\theta}K(t^r,|f|^r;F_0,F_1).
		\end{align}
		The comparison constants are independent of $t$ and $f$.
		
		\smallskip
		\noindent\emph{The case $0<s<\infty$.}
		Substituting $u=t^r$, so that $dt/t=du/(ru)$, gives  
		\begin{eqnarray*}  
			\|f\|_E^r
			&= & \|f\|_{(E_0,E_1)_{\theta,s}}^r\\
			& 
		 \stackrel{\eqref{definterplodef}}{ =}  & \left(
			\int_0^\infty
			\left[\bigl(t^{-\theta}K(t,f;E_0,E_1)\bigr)^r\right]^{s/r}
			\frac{dt}{t}
			\right)^{r/s}\\
			&
			\stackrel{\eqref{tthetarequiv}}{\asymp_r} & 
			\left(
			\int_0^\infty
			\left[(t^r)^{-\theta}K(t^r,|f|^r;F_0,F_1)\right]^{s/r}
			\frac{dt}{t}
			\right)^{r/s}\\
			&
			\stackrel{\text{$u=t^r$}}{=} & 
			r^{-r/s}
			\left(
			\int_0^\infty
			\left[u^{-\theta}K(u,|f|^r;F_0,F_1)\right]^{s/r}
			\frac{du}{u}
			\right)^{r/s}\\
			&= & 
			\bigl\||f|^r\bigr\|_{(F_0,F_1)_{\theta,s/r}}
			\stackrel{\eqref{interFdef}}{=}
			\bigl\||f|^r\bigr\|_F.
		\end{eqnarray*}
		
		\smallskip
		\noindent\emph{The case $s=\infty$.}
		Since $t\mapsto t^r$ maps $(0,\infty)$ onto $(0,\infty)$, it follows that
		\begin{eqnarray*}
			\|f\|_E^r
			&	 \stackrel{\eqref{definterplodef}}{ =}  &  \sup\limits_{t>0}
			\bigl[t^{-\theta}K(t,f;E_0,E_1)\bigr]^r\\
			&	\stackrel{\eqref{tthetarequiv}}{\asymp_r}  & 
			\sup\limits_{t>0}(t^r)^{-\theta}K(t^r,|f|^r;F_0,F_1)\\
			&	\stackrel{\text{$u=t^r$}}{=}  &  \sup\limits_{u>0}u^{-\theta}K(u,|f|^r;F_0,F_1)
			=\bigl\||f|^r\bigr\|_F.
		\end{eqnarray*}  
		Hence, we conclude that 
		\[
		f\in E
		\quad\Longleftrightarrow\quad
		|f|^r\in F
		\quad\Longleftrightarrow\quad
		f\in F^{(r)}.
		\]
		Moreover, for every $f\in E$,
		\[
		\|f\|_E
		\asymp \bigl\||f|^r\bigr\|_F^{1/r}
		=\|f\|_{F^{(r)}}, 
		\]
	which implies that  $E\simeq F^{(r)}$.
		
	Since $F_0$ and $F_1$ are Banach spaces and $1<s/r\le\infty$,  it follows from \cite[Theorem~3.4.2(a), p.~47]{BerghLofstrom1976} that 
	$F=(F_0,F_1)_{\theta,s/r}$ is a Banach space. 
	By Lemma~\ref{lem:weighted-sums}, the weighted sum norm
	$K(u,\cdot;F_0,F_1)$ is fully symmetric for every $u>0$,
	so the interpolation norm on $F$ is fully symmetric.
	The Fatou property of $F$ follows from the Fatou property of the
	weighted sum norms $K(u,\cdot;F_0,F_1)$ for $u>0$ and that of
	$L_{s/r}((0,\infty),du/u)$.
		
		\smallskip
		\noindent\emph{Step 2. Prove the dilation estimate
			\eqref{eq:contracting-dilations} for $E$.} 
		Fix $j\in\{0,1\}$, $f\in E_j$, and $n\in\mathbb N$. 
	Choose pairwise disjoint nonnegative functions $f_1,\ldots,f_n$
	on $(0,\infty)$, each equimeasurable with $D_{1/n}|f|$, that is,
	\[
	m\bigl(\{t>0:f_k(t)>\lambda\}\bigr)
	=
	m\bigl(\{t>0:|f(nt)|>\lambda\}\bigr)
	\qquad(\lambda>0,\ k=1,\ldots,n).
	\]
For every $\lambda>0$,
	\[
	d\!\left(\lambda;\sum_{k=1}^{n}f_k\right)
	=\sum_{k=1}^{n}d(\lambda;f_k)
	=n\,d(\lambda;D_{1/n}|f|)
	=d(\lambda;|f|), 
	\]
which implies that   $\sum_{k=1}^{n}f_k$ is equimeasurable with $|f|$.
	Applying the lower $q_j$-estimate \eqref{eq:main-lower-q}, we obtain 
	\begin{align}\label{equimeas1}
		n^{1/q_j}\|D_{1/n}f\|_{E_j}
		&\,\,  \notag  =\left(\sum_{k=1}^{n}\|D_{1/n}f\|_{E_j}^{q_j}\right)^{1/q_j}
		\overset{\text{equimeasurability}}{=}
		\left(\sum_{k=1}^{n}\|f_k\|_{E_j}^{q_j}\right)^{1/q_j}\\
		&
		\overset{\eqref{eq:main-lower-q}}{\le}
		C_j\left\|\sum_{k=1}^{n}f_k\right\|_{E_j} \overset{\text{equimeasurability}}{=} C_j\|f\|_{E_j}, 
	\end{align} 
		where $C_j$ is the constant in the lower $q_j$-estimate for $E_j$.   
	For $0<t\le1$, let $n$ be the unique positive integer satisfying
	$n\le 1/t<n+1$.   
	 Since $n+1\le2n$,  it follows that  $t\le1/n<2t$,   which implies from monotonicity of dilation norms that 
		\[
		\|D_t\|_{E_j\to E_j}
		\le \|D_{1/n}\|_{E_j\to E_j}
		\stackrel{\eqref{equimeas1}}{\le} 
		 C_j n^{-1/q_j}
		\le C_j(2t)^{1/q_j}.
		\]
		Put $q=\max\{q_0,q_1\}$.  Since $t^{1/q_j}\le t^{1/q}$ for
		$0<t\le1$ and $j=0,1$,  it follows that 
		\[
		\begin{aligned}
			\|D_t\|_{E\to E} 
			&= 
		\|D_t\|_{(E_0,E_1)_{\theta,s}\to(E_0,E_1)_{\theta,s}}
		\overset{\text{\cite[Theorem~3.11.2]{BerghLofstrom1976}}}{\le}
		\|D_t\|_{E_0\to E_0}^{1-\theta}
		\|D_t\|_{E_1\to E_1}^{\theta}\\
			&\le
			\bigl(2^{1/q_0}C_0\,t^{1/q}\bigr)^{1-\theta}
			\bigl(2^{1/q_1}C_1\,t^{1/q}\bigr)^{\theta}\\
			&=(2^{1/q_0}C_0)^{1-\theta}(2^{1/q_1}C_1)^{\theta}\,t^{1/q}\\
			&\le \max_{j=0,1}\{2^{1/q_j}C_j\}\,t^{1/q}
			\qquad(0<t\le1),
		\end{aligned}
		\] 
		which proves   estimate
		\eqref{eq:contracting-dilations} for $E$.

By Proposition~\ref{prop:power-dilation-innerness}, there exists
$S\in E(\M,\tau)$ such that
\[
\delta=\delta_S,\qquad
\|S\|_{E(\M,\tau)}
\lesssim_{E_0,E_1,\theta,s}
\|\delta\|_{\A\to E(\M,\tau)}.
\]
	\end{proof}

Applied to $a\mapsto[T,a]$ for $T\in\M$, these theorems give
the bounded-operator identity in
Corollary~\ref{cor:essential-measurable} under their respective
hypotheses. We obtain this identity under the interpolation
hypotheses of Theorem~\ref{thm:interpolation-innerness}, which
also admit quasi-Banach targets such as $L_p(\M,\tau)$ for
$0<p<1$. We also give the corresponding characterization
for $T\in S(\M,\tau)$.

	For a $C^*$-subalgebra $\A\subseteq\M$ and  $T\in S(\M,\tau)$,
	the notation $[T,\A]\subseteq E(\M,\tau)$ means that
	$[T,a]\in E(\M,\tau)$ for every $a\in\A$.

\begin{corollary}\label{cor:essential-measurable}
	Let $E$ satisfy the hypotheses of
	Theorem~\ref{thm:interpolation-innerness}, and let
	$\A\subseteq\M$ be a $C^*$-subalgebra.
	Every derivation $\delta:\A\to E(\M,\tau)$ is inner.
	If $\delta=\delta_T$ for some $T\in\M$, then
	$\delta=\delta_S$ for some $S\in E(\M,\tau)\cap\M$.
	
	In particular, for every $C^*$-subalgebra $\A\subseteq B(H)$
	and every $0<p<\infty$, every derivation $\delta:\A\to S_p(H)$
	is inner.
\end{corollary}

	\begin{proof}
		The bimodule property gives both inclusions from right to
		left. For the reverse inclusions, we seek a decomposition
		$T=c+S$ with $c\in S(\M,\tau)^\A$ and $S\in E(\M,\tau)$,
		where $c,S\in\M$ if $T\in\M$.
		
		Apply Theorem~\ref{thm:interpolation-innerness} to
		$a\mapsto[T,a]$ to obtain $T=c+S$ with
		$c\in S(\M,\tau)^\A$ and $S\in E(\M,\tau)$.
		For the bounded inclusion, first take $T$ selfadjoint and
		choose $c,S$ selfadjoint by taking real parts. We will use
		$T=c_R+(T-c_R)$ with $c_R\in\A'\cap\M$. Put
		$R=\|T\|_{\M}$ and $c_R=\max(-R,\min(c,R))\in\A'\cap\M$.
		By the singular-value sum inequality
		\cite[Lemma~2.5(v)]{FackKosaki1986}, followed by right
		continuity of $t\mapsto\mu(t;S)$,
		\[
		\mu(t;c-c_R)=(\mu(t;c)-R)_+
		\leq\mu(t;c-T)=\mu(t;S)\qquad(t>0).
		\]
		By symmetry, $c-c_R\in E(\M,\tau)$, so
		$T-c_R=S+(c-c_R)\in E(\M,\tau)\cap\M$. Apply the bounded
		selfadjoint decomposition to $\Re T$ and $\Im T$ and add
		the resulting decompositions. Taking $E=L_p$ and the usual
		trace on $B(H)$ proves the Schatten-class assertion.
	\end{proof}  
% ===== END applications.tex =====
% ===== BEGIN haagerup.tex =====
\section{Proof of Theorem~\ref{thm:haagerup-innerness}}
\label{sec:haagerup-proof}

\subsection{The geometric family}
\begin{lemma}\label{lem:relative-Bernstein}
Let \(\mathcal R\subseteq B(\mathcal H)\) be a von Neumann algebra equipped with a faithful normal semifinite trace \(\tau\), and let \(G(t)\in S(\mathcal R,\tau)_+\) for \(t>0\). Suppose that the spectral extensions
\[
 G(T)=\sum_j e_j\otimes G(t_j),\qquad T=\sum_jt_je_j\in M_n,
\]
for positive invertible $T$ are operator concave at every matrix
level. For every $a>0$, the family $G$ admits the analytic extension
\begin{equation}\label{eq:relative-Bernstein-increment}
 G(a(1+z))-G(a)
   =az\,G'(a)^{1/2}T_a(z)G'(a)^{1/2},\qquad |z|<1,
\end{equation}
where $T_a$ is norm holomorphic and
$\|T_a(z)\|\le(1-|z|)^{-1}$. Products are taken in
$S(\mathcal R,\tau)_+$, and derivatives are taken in measure.
\end{lemma}
\begin{proof}
For $0<\varepsilon<a<t<R$, positivity and concavity give
\[
 G(t)\ge\frac{R-t}{R-a}G(a),\qquad
 G(a)\ge\frac{a-\varepsilon}{t-\varepsilon}G(t).
\]
Letting $R\to\infty$ and $\varepsilon\downarrow0$, and interchanging
$a,t$ when $t<a$, we obtain
\[
 \min(1,t/a)G(a)\le G(t)\le\max(1,t/a)G(a).
\]
Thus $G(t)$ has a common support $e$. Douglas factorization gives
a unique $H(t)\in(e\mathcal R e)_+$ such that
\[
 G(t)=G(a)^{1/2}H(t)G(a)^{1/2},\qquad H(a)=e.
\]
Normalization by $1_n\otimes G(a)^{1/2}$ preserves concavity at
each matrix level. Hence, for every $\xi\in e\mathcal H$, the scalar
function $t\mapsto\langle H(t)\xi,\xi\rangle$ is nonnegative and
operator concave, and therefore operator monotone. Applying the
L\"owner representation \cite{Hansen2013} and polarizing, we obtain
\[
 H(t)=H_0+tH_1+
       \int_{(0,\infty)}\frac{t(a+s)}{a(t+s)}\,d\nu(s),
 \qquad H_0+aH_1+\nu((0,\infty))=e.
\]
Here $H_0,H_1\ge0$ and $\nu$ is a weakly countably additive
positive operator-valued measure with bounded total mass. Uniqueness
of the scalar representations implies that $H_0,H_1$ and $\nu(S)$,
for every Borel set $S$, belong to $e\mathcal R e$.
The weak integral defines a bounded positive map
on bounded scalar multipliers. The multipliers
$t(a+s)/(a(t+s))$ are holomorphic in the uniform norm on compact
subsets of $\mathbb C\setminus(-\infty,0]$. Thus $H$ is norm
holomorphic, and
\[
 H'(a)=H_1+\int\frac{s}{a(a+s)}\,d\nu(s)\in\mathcal R_+.
\]
For $\kappa_s(t)=t(a+s)/(a(t+s))$,
\[
 \kappa_s(a(1+z))-\kappa_s(a)
 =az\,\kappa_s'(a)\frac{a+s}{a(1+z)+s}.
\]
The linear term contributes the constant multiplier $1$.
Normalize the derivative measure on the support of $H'(a)$.
The Stinespring representation of its integration map gives
\[
 H(a(1+z))-H(a)=az\,H'(a)^{1/2}T(z)H'(a)^{1/2},
 \qquad \|T(z)\|\le(1-|z|)^{-1},
\]
where $T$ is norm holomorphic. Multiplication by $G(a)^{1/2}$
gives the derivative of $G$ in measure. The polar decomposition of
$H'(a)^{1/2}G(a)^{1/2}$ then gives
\eqref{eq:relative-Bernstein-increment} with the same norm bound.
\end{proof}

Let $P$ be a von Neumann algebra and let $\alpha$ be a continuous
action of a compact group $G$ on $P$. Fix $0<p<1$ and a continuous
cocycle $b:G\to L_p^H(P)_{\rm sa}$. Let
$(\mathcal R,\tau,\theta)$ be a continuous core of $P$, and denote
the canonical trace-preserving extensions of $\alpha_g$ by the same
symbols. For $x=x^*\in L_p^H(P)$, put
\[
 S_x=\begin{pmatrix}1&x\\0&1\end{pmatrix},\qquad
 E_0=\begin{pmatrix}1&0\\0&0\end{pmatrix},
\]
and
\[
 P_x(\lambda)=\begin{pmatrix}\lambda+x^2&x\\x&1\end{pmatrix},
 \qquad D_\lambda=\operatorname{diag}(\sqrt\lambda,1).
\]
The normalized matrices $D_\lambda^{-1}P_x(\lambda)D_\lambda^{-1}$
belong to $\exp L_2(M_2(\mathcal R))$. Indeed,
\[
 \|\log P_{x/\sqrt\lambda}(1)\|_2^2
    =8\tau\bigl(\operatorname{arsinh}(|x|/(2\sqrt\lambda))^2\bigr).
\]
The integral is finite by \eqref{eq:homogeneous-distribution}.
For selfadjoint $x,y$ with $P_x(1),P_y(1)\in\exp L_2$, congruence
by $S_{-y}$ gives
\begin{equation}\label{eq:haagerup-shear-distance}
 d_2(P_x(1),P_y(1))^2
     =8\tau\bigl(\operatorname{arsinh}(|x-y|/2)^2\bigr).
\end{equation}
For $x,y\in L_p^H(P)_{\rm sa}$, the right-hand side equals
$\kappa_p\|x-y\|_p^p$, where $\kappa_p$ depends only on $p$.

% {\color{blue}

	Let $(X,d)$ be a complete $\operatorname{CAT}(0)$ space, and let
	$\nu$ be a Borel probability measure on $X$ with separable support
	and finite second moment, that is,
	\[
	\int_X d(P_0,Q)^2\,d\nu(Q)<\infty
	\qquad\text{for some }P_0\in X.
	\]
	The barycenter of $\nu$ is the unique point $\operatorname{bar}(\nu)\in X$
	such that
	\[
	\int_X d\bigl(\operatorname{bar}(\nu),Q\bigr)^2\,d\nu(Q)
	\le \int_X d(P,Q)^2\,d\nu(Q), 
	\qquad \forall P\in X;   
	\]  see 
	\cite[Proposition~4.3]{Sturm2003}.
	
	Let $\nu_0$ and $\nu_1$ be Borel probability measures on $X$,
	each with separable support and finite second moment. Let $\Pi(\nu_0,\nu_1)$ denote the set of transport plans from
	$\nu_0$ to $\nu_1$,  namely the Borel probability measures $\pi$
	on $X\times X$ with first marginal $\nu_0$ and second marginal
	$\nu_1$.  The marginal conditions are
	\[
	\pi(B\times X)=\nu_0(B),\qquad
	\pi(X\times B)=\nu_1(B)
	\qquad\text{for every Borel set }B\subseteq X.
	\] 
	The Wasserstein distance of order two is
	\[
	W_2(\nu_0,\nu_1)
	=\inf\limits_{\pi\in\Pi(\nu_0,\nu_1)}
	\left(\int_{X\times X}d(P,Q)^2\,d\pi(P,Q)\right)^{1/2}.
	\]

	For every $\pi\in\Pi(\nu_0,\nu_1)$, we have 
	\begin{eqnarray}
		& &\notag 	d\bigl(\operatorname{bar}(\nu_0),\operatorname{bar}(\nu_1)\bigr)
		\\ 	&
		\stackrel{\text{\cite[Thm. 6.3]{Sturm2003}}}{\le} &\notag 
		\int_{X\times X} d(P,Q)\,d\pi(P,Q)\\
		&
		\stackrel{\text{the Cauchy--Schwarz ineq.}}{\le} & \notag 
		\left(\int_{X\times X}d(P,Q)^2\,d\pi(P,Q)\right)^{1/2}
		\left(\int_{X\times X}1\,d\pi(P,Q)\right)^{1/2} 
		.
	\end{eqnarray}
	Taking the infimum over $\pi\in\Pi(\nu_0,\nu_1)$ gives
	\[
	d\bigl(\operatorname{bar}(\nu_0),\operatorname{bar}(\nu_1)\bigr)
	\le W_2(\nu_0,\nu_1).
	\]

	Let $f:X\to\mathbb R$ be lower semicontinuous and geodesically
	convex, meaning that
	\[
	f(\gamma(t))\le (1-t)f(\gamma(0))+tf(\gamma(1))
	\qquad(0\le t\le1)
	\]
	for every geodesic $\gamma:[0,1]\to X$.
	If $\int_X f\,d\nu$ is well defined, Jensen's inequality
	\cite[Theorem~6.2]{Sturm2003} gives
	\[
	f\bigl(\operatorname{bar}(\nu)\bigr)
	\le \int_X f(Q)\,d\nu(Q).
	\]
% }

Let $\widehat F(\lambda)$ be the barycenter of the image of normalized
Haar measure under $g\mapsto P_{b_g/\sqrt\lambda}(1)$, and set
$F(\lambda)=D_\lambda\widehat F(\lambda)D_\lambda$.
Lemma~\ref{lem:positive-lb-cone} gives a complete CAT(0) space for
exponent $2$. Hence $\widehat F(\lambda)$ exists, is unique, and
depends continuously on the input measure in the Wasserstein metric
associated with $d_2$ \cite{Sturm2003}.

\begin{proposition}\label{prop:unbounded-geometric-structure}
For every $\lambda>0$,
\begin{equation}\label{eq:haagerup-geometric-blocks}
 F(\lambda)=
 \begin{pmatrix}\lambda C(\lambda)^{-1}+c(\lambda)C(\lambda)c(\lambda)
                  &c(\lambda)C(\lambda)\\
                 C(\lambda)c(\lambda)&C(\lambda)\end{pmatrix},
 \qquad c=c^*,\quad 0<C\le1.
\end{equation}
The inverse $C^{-1}$ and $c$ are trace measurable, and
$C^{-1}-1$ is trace compact. The spectral extensions of
$\mathcal G(\lambda)=F(\lambda)-\lambda E_0$ are positive and operator
concave at every matrix level. Moreover
\[
 -\log C(1)\in L_1(\mathcal R),
\]
and
\begin{equation}\label{eq:haagerup-group-covariance}
\begin{aligned}
 \alpha_g C(\lambda)&=C(\lambda),&
 \alpha_g c(\lambda)&=c(\lambda)-b_g.
\end{aligned}
\end{equation}
\begin{equation}\label{eq:rational-core-covariance}
\begin{aligned}
 \theta_t C(\lambda)&=C(e^{2t/p}\lambda),&
 \theta_t c(\lambda)&=e^{-t/p}c(e^{2t/p}\lambda).
\end{aligned}
\end{equation}
If every $b_g$ commutes with a $C^*$-subalgebra $\mathcal D\subset P$,
then $c(\lambda)$ and $C(\lambda)$ commute with $\mathcal D$.
\end{proposition}
\begin{proof}
Approximate $b$ uniformly in the Haagerup quasi-norm by finite-valued
measurable maps. Truncate each finite set of values spectrally to
$\{1/n\le |x|\le n\}$. Each truncated family is bounded and lies
in a common finite-trace corner. By
\eqref{eq:haagerup-shear-distance}, the approximation and truncation
can be chosen so that the input measures converge in the Wasserstein
metric, uniformly for $\lambda$ in compact subintervals of $(0,\infty)$.
The corresponding barycenters $F_n(\lambda)$ therefore converge to
$F(\lambda)$ in $d_2$ after normalization, and hence in measure.

For bounded inputs in a finite tracial algebra, the CAT(0)
barycenter equals the Karcher mean: the first variation of the
weighted sum of squared distances along bounded tangent directions
is the Karcher equation, and convexity identifies its solution with
the unique minimum. The Karcher mean is
monotone, jointly concave, congruence invariant, compatible with
direct sums, and invariant under simultaneous inversion
\cite{LawsonLim2013}.

The arithmetic-mean bound gives $C_n\le1$, hence $C\le1$.
The lower-right block $C$ has zero kernel since
$F$ is positive and invertible. The inverse-compression inequality
$C^{-1}\le(F^{-1})_{22}$ follows from the variational formula for
the inverse of a positive operator. Since $F$ and $F^{-1}$ differ
from $D_\lambda^2$ and $D_\lambda^{-2}$, respectively, by trace-compact operators,
$C^{-1}$ is measurable and $C^{-1}-1$ is trace compact. Put
$J=\left(\begin{smallmatrix}0&-1\\1&0\end{smallmatrix}\right)$.
Each input is fixed by $X\mapsto\lambda JX^{-1}J^*$, an isometry
of the normalized cone. Thus $FJF=\lambda J$. Block multiplication
gives \eqref{eq:haagerup-geometric-blocks}, with $c=F_{12}C^{-1}$
measurable and selfadjoint. Equation~\eqref{eq:haagerup-geometric-blocks}
and $C\le1$ imply
$F-\lambda E_0\ge0$.

For a positive invertible matrix parameter $T$, replace $\lambda$ by
$T\otimes1$ in the upper-left block of every input. Direct-sum
compatibility identifies its barycenter with the spectral extension
$F(T)$. Joint concavity of the bounded Karcher mean gives
concavity in $T$. Applying the finite-corner approximation to a
fixed pair of matrix parameters and passing to the measure limit
proves concavity of $F(T)$. Hence $\mathcal G(T)=F(T)-T\otimes E_0$
is positive and operator concave.

For $x\in L_p^H(P)_{\rm sa}$,
\[
 \|\log P_x(1)\|_1=4\tau(\operatorname{arsinh}(|x|/2))
                    =K_p\|x\|_p^p.
\]
Thus the logarithms of the inputs have uniformly bounded $L_1$-norms,
and spectral truncation decreases the norms. On a finite corner,
$X\mapsto\|\log X\|_1$ is geodesically convex
\cite[Corollary~3.25]{CondeLarotonda2010Finite}. It extends
continuously to the $d_2$ completion: for the matrix trace $\sigma$
and the corner projection $e$, the exponential metric increasing
inequality gives a Lipschitz constant $\sigma(e)^{1/2}$.
Jensen's inequality therefore bounds $\|\log F_n(1)\|_1$ by the
mean $L_1$-norm of the input logarithms. Operator concavity of the
logarithm gives
\[
 0\le-\log C_n(1)\le-(\log F_n(1))_{22}
                         \le (|\log F_n(1)|)_{22}.
\]
Taking traces and applying Fatou's lemma yields $-\log C(1)\in L_1$.

The affine maps $X\mapsto S_{b_g}\alpha_g(X)S_{b_g}^*$ permute
the input distribution, since $b_{gh}=b_g+\alpha_g(b_h)$.
Uniqueness of the barycenter gives
\eqref{eq:haagerup-group-covariance}.
The dual flow scales $d_2$ by $e^{-t/2}$; the homogeneity of $b_g$
and congruence by $\operatorname{diag}(e^{-t/p},1)$ compare the
input distributions at $\lambda$ and $e^{2t/p}\lambda$.
Uniqueness again gives \eqref{eq:rational-core-covariance}.
Finally, conjugation by $\operatorname{diag}(u,u)$, for a unitary
$u$ in the unitization of $\mathcal D$, fixes every input whenever $b_g$
commutes with $\mathcal D$. Hence $F_{12}$ and $C$ commute with
$u$, as do $C^{-1}$ and $c=F_{12}C^{-1}$. Thus $c$ and $C$ commute
with $\mathcal D$.
\end{proof}

We record two facts about positive block matrices that will be used
in the continuous core. Let $(\M,\tau)$ be a semifinite von Neumann
algebra, and let
\[
P=\begin{pmatrix} A & B \\ B^* & D \end{pmatrix}
\in S\bigl(\mathbb M_2(\M),\Tr_2\otimes\tau\bigr),
\qquad A,D\in S(\M,\tau)_+.
\]
If $P\ge0$, then there exists a contraction $T\in\M$ such that
\[
B=A^{1/2}TD^{1/2}.
\]
Indeed, let $C_1,C_2$ be the columns of $P^{1/2}$. Since
$P=(P^{1/2})^*P^{1/2}$, we have
\[
C_1^*C_1=A,\qquad C_2^*C_2=D,\qquad C_1^*C_2=B.
\]
Writing $C_j=U_j|C_j|$ for their polar decompositions gives
$B=A^{1/2}U_1^*U_2D^{1/2}$, where $U_1^*U_2$ is a contraction
in $\M$. In particular, $B=0$ if $A=0$ or $D=0$.

If $D$ is invertible in $S(\M,\tau)$, the Schur-complement
criterion gives
\[
P\ge0 \quad\Longleftrightarrow\quad A-BD^{-1}B^*\ge0.
\]
Indeed, the triangular matrix
\[
V=\begin{pmatrix}\mathbf{1}&-BD^{-1}\\0&\mathbf{1}\end{pmatrix}
\]
is invertible and satisfies
\[
VPV^*=\begin{pmatrix}A-BD^{-1}B^*&0\\0&D\end{pmatrix}.
\]
For the bounded versions of these results, see
\cite[Theorems~5.1 and~5.11, Remark~5.4]{MoslehianKianXu2019}.

Lemma~\ref{lem:relative-Bernstein} gives $\mathcal G'\ge0$ and
$\mathcal G(b)\ge\mathcal G(a)$ for $b>a$. Thus
$F(b)\ge F(a)+(b-a)E_0$. Monotonicity of the Schur complement
therefore gives
\[
 bC(b)^{-1}\ge aC(a)^{-1}+(b-a)1.
\]
Consequently $\lambda(C(\lambda)^{-1}-1)$ increases. The
lower-right block shows that $C$ increases, so $C^{-1}-1$ decreases.
The bounded family $C$ is operator concave at every matrix level
and therefore norm analytic. The relative factorization in
\eqref{eq:relative-Bernstein-increment}, applied to $C$, has an
invertible bounded middle factor near $a$. Hence
$C^{-1}$ and $c=F_{12}C^{-1}$ are differentiable in measure.
Put $B=C^{-1}-1$, $Q=1-C$, $A=\lambda C^{-1}$, and
$D=\lambda B$. Congruence of $\mathcal G'$ by
$S_{-c}=\left(\begin{smallmatrix}1&-c\\0&1\end{smallmatrix}\right)$
gives
\begin{equation}\label{eq:derivative-block}
 S_{-c}\mathcal G'S_{-c}^*=
 \begin{pmatrix}D'&c'C\\Cc'&C'\end{pmatrix}\ge0.
\end{equation}
Here $D'=C^{-1}-1-\lambda C^{-1}C'C^{-1}$. Thus
\begin{equation}\label{eq:haagerup-derivative-bounds}
 0\le D'\le B,\qquad0\le\lambda C'\le C(1-C).
\end{equation}

\subsection{Analytic estimates}
\begin{lemma}\label{lem:rational-tail-moments}
For every $0<r<p/2$,
\[
 B(1)1_{[0,1]}(B(1))\in L_1(\mathcal R),\qquad
 B(1)1_{(1,\infty)}(B(1))\in L_r(\mathcal R),\qquad Q(1)\in L_1(\mathcal R).
\]
\end{lemma}
\begin{proof}
Since $s\le2\log(1+s)$ on $[0,1]$ and
$\log(1+B(1))=-\log C(1)\in L_1$, the first assertion follows.
For $t\ge1$, apply the monotonicity of $\lambda B(\lambda)$
at $\lambda=1/t$ and \eqref{eq:rational-core-covariance} to obtain
\[
 t^{p/2}\tau(1_{(t,\infty)}(B(1)))
 \le\tau(1_{(1,\infty)}(B(1)))<\infty.
\]
Integration against $rt^{r-1}\,dt$ proves the second assertion.
Finally, $Q=B(1+B)^{-1}$ is bounded by $B$ on
$\{B\le1\}$ and by $1$ on the finite-trace projection
$\{B>1\}$. Thus $Q(1)\in L_1$.
\end{proof}

\begin{lemma}\label{lem:analytic-factors}
There are absolute constants $\rho>0$ and $K<\infty$ such that,
for every $a>0$, there exist norm-holomorphic functions
$U_a,V_a:\{|z|<\rho\}\to\mathcal R$ satisfying
$\|U_a(z)\|,\|V_a(z)\|\le K$ and
\begin{align}
 c'(a(1+z))&=a^{-1/2}B(a)^{1/2}U_a(z)B(a)^{1/2},
 \label{eq:rational-c-factor}\\
 Q(a(1+z))&=Q(a)^{1/2}V_a(z)Q(a)^{1/2}.
 \label{eq:rational-Q-factor}
\end{align}
Moreover, $C(a(1+z))$ is bounded and accretive for $|z|<\rho$,
and $\|(1+jC(a(1+z)))^{-1}\|\le1$ for every integer $j\ge1$.
\end{lemma}
\begin{proof}
By Lemma~\ref{lem:relative-Bernstein},
\begin{equation}\label{eq:haagerup-G-increment}
 \mathcal G(a(1+z))-\mathcal G(a)
 =az\,\mathcal G'(a)^{1/2}T(z)\mathcal G'(a)^{1/2}.
\end{equation}
Here $T$ is norm holomorphic on $|z|<1$, with
$\|T(z)\|\le(1-|z|)^{-1}$, and the products are taken in
$S(M_2(\mathcal R))$.

Write $C=C(a)$, $B=C^{-1}-1$, $Q=1-C$, and $c=c(a)$.
Equations~\eqref{eq:derivative-block}--\eqref{eq:haagerup-derivative-bounds}
give
\[
 S_{-c}\mathcal G'(a)S_{-c}^*
 =\begin{pmatrix}D'&c'C\\Cc'&C'\end{pmatrix}\ge0,
 \qquad 0\le D'\le B,\qquad 0\le aC'\le CQ.
\]
Apply Douglas factorization to the diagonal blocks and use
\eqref{eq:haagerup-G-increment}. We obtain norm-holomorphic factors
$Y,W$ such that
\begin{equation}\label{eq:haagerup-block-increments}
\begin{aligned}
 C(a(1+z))&=C^{1/2}
       (1+Q^{1/2}Y(z)Q^{1/2})C^{1/2},
 &\|Y(z)\|&\le\frac{|z|}{1-|z|},\\
 F_{12}(a(1+z))-cC(a(1+z))
   &=\sqrt a\,z B^{1/2}W(z)Q^{1/2}C^{1/2},
 &\|W(z)\|&\le\frac1{1-|z|}.
\end{aligned}
\end{equation}
The identity
\[
 Q^{1/2}(1+Q^{1/2}YQ^{1/2})^{-1}
       =(1+QY)^{-1}Q^{1/2}
\]
therefore gives
\begin{equation}\label{eq:haagerup-c-increment}
 c(a(1+z))-c
       =\sqrt a\,B^{1/2}Z(z)B^{1/2},\qquad
 \|Z(z)\|\le\frac{|z|}{1-2|z|}\quad(|z|<1/2).
\end{equation}
Cauchy's estimate on $|z|<1/4$ bounds $Z'$ uniformly on
$|z|<1/8$. Differentiating gives
\eqref{eq:rational-c-factor} with an absolute bound.
Equation~\eqref{eq:haagerup-block-increments} also gives
\[
 Q(a(1+z))=Q^{1/2}(1-C^{1/2}Y(z)C^{1/2})Q^{1/2},
\]
which proves \eqref{eq:rational-Q-factor}.
For $|z|<1/8$, we have $\|Q^{1/2}Y(z)Q^{1/2}\|\le1/7$.
The factorization of $C(a(1+z))$ in
\eqref{eq:haagerup-block-increments} therefore proves accretivity
and the resolvent bound.
\end{proof}

\begin{lemma}\label{lem:analytic-integration}
Let $Y_j\in L_{s_j}(\mathcal R,\tau)$, where $s_j>0$, and let
$U_0,\ldots,U_l$ be bounded norm-holomorphic $\mathcal R$-valued
functions on $|z|<\rho$. Put $1/q=\sum_j1/s_j$. The product
\[
 U_0(z)Y_1U_1(z)\cdots Y_lU_l(z)
\]
has a Taylor series converging in $L_q$, uniformly on smaller disks.
On compact real subintervals of $(-\rho,\rho)$, its Riemann integral
exists in $L_q$ and is given by termwise integration.
\end{lemma}
\begin{proof}
Cauchy's estimate bounds the $n$th coefficient of each $U_j$ by
$K\rho_0^{-n}$, where $\rho_0<\rho$ is fixed. The coefficient of
degree $n$ in the product is a sum of polynomially many terms.
H\"older's inequality bounds the $L_q$-norm of each term by
$K^{l+1}\rho_0^{-n}\prod_j\|Y_j\|_{s_j}$.
The $\min(q,1)$-triangle inequality therefore gives convergence
on every smaller disk. For a Riemann sum on an interval with
$|z|\le r<\rho_0$, the scalar coefficient of a monomial of degree
$n$ is bounded by the interval length times $r^n$, uniformly in
the partition. Each scalar coefficient converges to its integral.
The geometric majorant therefore gives convergence of the Riemann
sums in $L_q$ to the termwise integral.
\end{proof}

For $a>0$ and $0<r<p/2$, Lemma~\ref{lem:rational-tail-moments}
and \eqref{eq:rational-core-covariance} give
\[
 B(a)^{1/2}1_{\{B(a)\le1\}}\in L_2,\qquad
 B(a)^{1/2}1_{\{B(a)>1\}}\in L_{2r}.
\]
Splitting the two factors $B(a)^{1/2}$ in
\eqref{eq:rational-c-factor} expresses $c'$ locally as a sum of
analytic series in $L_1$, $L_{2r/(1+r)}$, and $L_r$.
Lemma~\ref{lem:analytic-integration} gives local Riemann integrability,
also after right multiplication by a bounded norm-holomorphic
function of $C(a(1+z))$. Differentiating and integrating
\eqref{eq:haagerup-c-increment} termwise gives
\begin{equation}\label{eq:haagerup-c-integral}
 \int_a^b c'(\lambda)\,d\lambda=c(b)-c(a).
\end{equation}

The function $C$ is norm analytic. The relative factorization of
$C$ in \eqref{eq:haagerup-block-increments} expresses increments
of $A=\lambda C^{-1}$ through fixed measurable outer factors and
a bounded norm-holomorphic middle factor. Hence
$\int_a^b A'=A(b)-A(a)$ in measure. The positive cone is closed
in measure, so positivity passes from block Riemann sums to their
integrals.

\subsection{Weighted primitives}
For an integer $m\ge1$, define
\[
 D_m(s)=\prod_{j=1}^m(1+js),\qquad
 f_m(s)=1-\frac{(1-s)^m}{D_m(s)}\quad(0\le s\le1).
\]
Then $f_m(0)=0$, $f_m(1)=1$, and
\[
 1-f_m(s)=O((1-s)^m)\qquad(s\to1).
\]
Partial fractions give
\begin{equation}\label{eq:rational-partial-fractions}
 f_m(s)=\sum_{j=1}^m a_j\frac{s}{1+js},\qquad
 a_j=\frac{(j+1)^m}{\prod_{1\le\ell\le m,\,\ell\ne j}(j-\ell)}.
\end{equation}
The residues at $-1/j$ agree on both sides of
\eqref{eq:rational-partial-fractions}; the difference is a constant
which vanishes at zero.

Since $A'=D'+1$, equation~\eqref{eq:derivative-block} gives
\begin{equation}\label{eq:haagerup-weighted-positive-block}
 \begin{pmatrix}A'&c'C\\Cc'&C'\end{pmatrix}\ge0,
 \qquad 0<C\le1.
\end{equation}
We first prove convergence of $A(\lambda)$ as $\lambda\downarrow0$.

\begin{lemma}\label{lem:weighted-lower-endpoint}
The family $A(\lambda)$ converges in measure to an operator
$A_0\in S(\mathcal R,\tau)_+$ as $\lambda\downarrow0$.
\end{lemma}
\begin{proof}
Since $A$ increases and $A(1)\ge1$, the bounded positive operators
$A(1)^{-1/2}A(\lambda)A(1)^{-1/2}$ decrease strongly to an operator
$H_0$ as $\lambda\downarrow0$. Put
$A_0=A(1)^{1/2}H_0A(1)^{1/2}$. Then $0\le A_0\le A(1)$,
so $A_0$ is measurable. Let $B_\lambda=A(\lambda)-A_0$.
Fix $R>0$ and $f=1_{[0,R]}(A(1))$. Given $\eta>0$, choose
$\lambda_0<\eta/2$ and a finite-trace spectral projection $e$ of
$A(\lambda_0)-\lambda_01$ such that
\[
 (1-e)(A(\lambda_0)-\lambda_01)(1-e)\le(\eta/2)(1-e).
\]
Such a projection exists because $A(\lambda_0)-\lambda_01$ is
trace compact. Set $h=f\wedge(1-e)$ and
$g=f-h$. Then $\tau(g)\le\tau(e)<\infty$, and for
$0<\lambda\le\lambda_0$,
\[
 \|B_\lambda^{1/2}h\|_\infty\le\sqrt\eta,
 \qquad gB_\lambda g\le Rg.
\]
The normalization defining $A_0$ gives
$gB_\lambda g\downarrow0$ strongly. Normality of the finite trace
on $g\mathcal Rg$ implies $\|B_\lambda^{1/2}g\|_2\to0$.
Since $A(1)$ is measurable, $\tau(1-f)\to0$ as $R\to\infty$.
The decomposition $1=h+g+(1-f)$ proves
$B_\lambda^{1/2}\to0$ in measure, hence $B_\lambda\to0$.
\end{proof}

\begin{lemma}\label{lem:rational-lower-endpoint}
For every $j\ge1$, the integral
\[
 \int_\varepsilon^1 c'(\lambda)
       C(\lambda)(1+jC(\lambda))^{-1}\,d\lambda
\]
converges in measure as $\varepsilon\downarrow0$. The integral
$\int_\varepsilon^1c'(\lambda)f_m(C(\lambda))\,d\lambda$ also converges
in measure as $\varepsilon\downarrow0$.
\end{lemma}
\begin{proof}
Put $h_j(C)=(1+jC)^{-1}$ and $g_j(C)=C(1+jC)^{-1}$.
The resolvent identity gives
\[
 \frac{d}{d\lambda}g_j(C(\lambda))
      =h_j(C)C'h_j(C).
\]
Congruence of \eqref{eq:haagerup-weighted-positive-block} by
$\operatorname{diag}(1,h_j(C))$, followed by integration on $[a,b]$,
gives
\[
 \begin{pmatrix}
 A(b)-A(a)&X_{a,b}\\X_{a,b}^*&g_j(C(b))-g_j(C(a))
 \end{pmatrix}\ge0,
 \qquad X_{a,b}=\int_a^b c'g_j(C).
\]
The bottom-right entry lies between zero and $(1+j)^{-1}1$.
The Schur complement therefore yields
\[
 X_{a,b}X_{a,b}^*\le (1+j)^{-1}(A(b)-A(a))
                   \le (1+j)^{-1}(A(b)-A_0).
\]
By Lemma~\ref{lem:weighted-lower-endpoint}, $A(b)-A_0\to0$ in
measure as $b\downarrow0$. Thus $X_{a,b}\to0$ in measure,
uniformly for $0<a<b\to0$. Completeness gives the first limit,
and \eqref{eq:rational-partial-fractions} gives the second.
\end{proof}

\begin{proposition}\label{prop:rational-upper-endpoint}
If $(m+1)p>1$, then
\[
 \int_1^R c'(\lambda)(1-f_m(C(\lambda)))\,d\lambda
\]
converges in measure as $R\to\infty$.
\end{proposition}
\begin{proof}
Fix $0<r<p/2$ and $a>0$. Write $B=B(a)$ and $Q=Q(a)$.
Equations~\eqref{eq:rational-c-factor}--\eqref{eq:rational-Q-factor} express
$c'(a(1+z))Q(a(1+z))^m$ as
\[
 a^{-1/2}B^{1/2}U_a(z)
 (B^{1/2}Q^{1/2})V_a(z)Q V_a(z)\cdots
 Q V_a(z)Q^{1/2}.
\]
There are $m-1$ middle factors $Q$ and $m$ factors $V_a$.
The remaining factor in $1-f_m(C(a(1+z)))$ is
$\prod_{j=1}^m(1+jC(a(1+z)))^{-1}$, which is bounded and norm holomorphic.

Split $B^{1/2}$ and $B^{1/2}Q^{1/2}$ at $B=1$.
At $a=1$, Lemma~\ref{lem:rational-tail-moments} gives
\[
 B^{1/2}1_{\{B\le1\}}\in L_2,\quad
 B^{1/2}1_{\{B>1\}}\in L_{2r},\quad
 B^{1/2}Q^{1/2}1_{\{B\le1\}}\in L_1,\quad
 B^{1/2}Q^{1/2}1_{\{B>1\}}\in L_{2r}.
\]
Also $Q\in L_1$ and $Q^{1/2}\in L_2$.
By H\"older's inequality, the four products belong to
$L_{q_{00}},L_{q_{10}},L_{q_{01}},L_{q_{11}}$, respectively, where
\[
 \frac1{q_{00}}=m+1,\quad
 \frac1{q_{10}}=m+\frac12+\frac1{2r},\quad
 \frac1{q_{01}}=m+\frac1{2r},\quad
 \frac1{q_{11}}=m-\frac12+\frac1r.
\]
Every $q_{ij}$ is strictly less than $p$.

For $Y\in L_s(\mathcal R)$, trace scaling gives
\[
 \|\theta_{(p/2)\log a}(Y)\|_s
       =a^{-p/(2s)}\|Y\|_s.
\]
The trace-scaling identity and \eqref{eq:rational-core-covariance}
bound each of the four products in $L_{q_{ij}}$ by a constant times
$a^{-1/2-p/(2q_{ij})}$ on a smaller disk.

Apply Lemma~\ref{lem:analytic-integration} on a real subinterval
of $|z|<\rho/4$. Termwise integration, with $d\lambda=a\,dz$,
shows that the $q_{ij}$th power of the $L_{q_{ij}}$ quasi-norm of
each integral is at most
\[
                         K_{ij}a^{(q_{ij}-p)/2}.
\]
A fixed number of local intervals covers $[a,2a]$, so the bound
holds on $[a,2a]$ after changing $K_{ij}$. Since $q_{ij}<p$,
\[
 \sum_{n\ge0}K_{ij}2^{n(q_{ij}-p)/2}<\infty.
\]
The four series of integrals therefore converge in their respective
$L_{q_{ij}}$ spaces. Their sum converges in measure. The local
estimates also apply to partial intervals, which proves convergence
as $R\to\infty$ without restricting $R$ to dyadic values.
\end{proof}

\begin{theorem}\label{thm:compact-cocycles}
Let $\alpha$ be a continuous action of a compact group $G$ on a
von Neumann algebra $P$, and let $0<p<1$. Every continuous
cocycle $b:G\to L_p^H(P)$ has a primitive $k\in L_p^H(P)$:
$b_g=k-\alpha_g(k)$ for every $g\in G$.
If every $b_g$ commutes with a $C^*$-subalgebra $\mathcal D\subset P$,
then $k$ commutes with $\mathcal D$.
\end{theorem}
\begin{proof}
By taking real and imaginary parts, we may assume that $b_g=b_g^*$.
Let $c,C$ be the families in
Proposition~\ref{prop:unbounded-geometric-structure}.
Choose $m$ with $(m+1)p>1$ and define
\begin{equation}\label{eq:rational-primitive}
 k=c(1)-\int_0^1 c'(\lambda)f_m(C(\lambda))\,d\lambda
       +\int_1^\infty c'(\lambda)(1-f_m(C(\lambda)))\,d\lambda.
\end{equation}
The integrals converge in measure by
Lemma~\ref{lem:rational-lower-endpoint} and
Proposition~\ref{prop:rational-upper-endpoint}, so $k$ is measurable.
Equation~\eqref{eq:haagerup-group-covariance} shows that $c'$ and $C$
are fixed by $\alpha_g$, whereas $\alpha_g(c(1))=c(1)-b_g$.
Consequently $k-\alpha_g(k)=b_g$.

By \eqref{eq:haagerup-c-integral}, for every $a>0$,
\begin{equation}\label{eq:rational-primitive-a}
 k=c(a)-\int_0^a c'f_m(C)
          +\int_a^\infty c'(1-f_m(C)).
\end{equation}
Apply $\theta_t$ to
\eqref{eq:rational-primitive} and make the change of variable
$\mu=e^{2t/p}\lambda$. By \eqref{eq:rational-core-covariance},
the result is $e^{-t/p}$ times the right-hand side of
\eqref{eq:rational-primitive-a} with $a=e^{2t/p}$. Thus
$\theta_t(k)=e^{-t/p}k$, proving $k\in L_p^H(P)$.
If every $b_g$ commutes with $\mathcal D$, then $c(\lambda)$ and
$C(\lambda)$ commute with $\mathcal D$ by
Proposition~\ref{prop:unbounded-geometric-structure}. Their products,
derivatives, and integrals commute with $\mathcal D$ by continuity
of multiplication by bounded operators in measure. Hence $k$
commutes with $\mathcal D$. In the selfadjoint case, replacing $k$
by $(k+k^*)/2$ gives a selfadjoint primitive.
\end{proof}

\subsection{Discrete homogeneity}
\begin{lemma}\label{lem:trace-compact-discrete-correction}
Let $(\mathcal R,\tau)$ be semifinite, let $h>0$, and let
$\beta$ be an automorphism satisfying $\tau\circ\beta=e^{-h}\tau$.
Fix $p>0$ and set $V=e^{h/p}\beta$. For every
$c\in S_0(\mathcal R,\tau)$, there is $C\in S_0(\mathcal R,\tau)$
such that $(V-1)C=c$. If $c$ commutes with a $C^*$-algebra
$A$ fixed pointwise by $\beta$, then $C$ can be chosen to commute
with $A$.
\end{lemma}
\begin{proof}
Let $r(x)$ denote the right support projection of $x$. Write
\[
 c=c_>+c_\le,
 \qquad c_>=c1_{(1,\infty)}(|c|),\qquad
 c_\le=c1_{[0,1]}(|c|).
\]
Then $\tau(r(c_>))<\infty$ and $c_\le$ is bounded and trace compact.
Define
\begin{equation}\label{eq:haagerup-discrete-series}
 C_>=-\sum_{n=0}^\infty V^nc_>,\qquad
 C_\le=\sum_{n=1}^\infty V^{-n}c_\le.
\end{equation}
Since $\tau(r(V^nc_>))=e^{-nh}\tau(r(c_>))$, for $M\ge N$ the
right support of
$\sum_{n=N}^M V^nc_>$ is dominated by
$\bigvee_{n=N}^M r(V^nc_>)$,
whose trace is at most
\[
 \frac{e^{-Nh}}{1-e^{-h}}\tau(r(c_>)).
\]
Thus the series defining $C_>$ is Cauchy in measure. The right
support of its limit is dominated by $\bigvee_{n\ge0}r(V^nc_>)$,
a projection of finite trace. Hence $C_>\in S_0$.

The series defining $C_\le$ converges in operator norm, since
\[
 \|V^{-n}c_\le\|_\infty\le e^{-nh/p}\|c_\le\|_\infty.
\]
Each $V^{-n}c_\le$ is bounded and trace compact. Since the bounded
trace-compact operators form a norm-closed ideal, $C_\le\in S_0$.
The tails $V^nc_>$ tend to zero in measure and
$V^{-n}c_\le$ tend to zero in norm. Telescoping the partial sums
and using continuity of $V$ in measure give
$(V-1)C_>=c_>$ and $(V-1)C_\le=c_\le$.
Set $C=C_>+C_\le$.

If $c$ commutes with $A$, then $c^*$, $|c|$, and the spectral
projections of $|c|$ commute with $A$. Since $\beta$ fixes $A$
pointwise, every $V^nc_>$ and $V^{-n}c_\le$ commutes with $A$.
Passing to the limits in \eqref{eq:haagerup-discrete-series} proves
that $C$ commutes with $A$.
\end{proof}

\begin{corollary}\label{cor:trace-compact-discrete-implementer}
Let $(\mathcal R,\tau,\theta)$ be the continuous core of $M$,
let $A\subset M$ be a $C^*$-subalgebra, and let
$\delta:A\to L_p^H(M)$, $p>0$, be a derivation. Suppose
$\delta=[K,\cdot]$ for some $K\in S_0(\mathcal R,\tau)$.
For each $h>0$, the derivation $\delta$ has an implementer
$H\in L_{p,\infty}(\mathcal R,\tau)$ satisfying
\[
 \theta_h(H)=e^{-h/p}H.
\]
\end{corollary}
\begin{proof}
Set $V=e^{h/p}\theta_h$. The operator $c=VK-K$ is trace compact
and commutes with $A$, because $V\delta(a)=\delta(a)$.
Choose $C$ by Lemma~\ref{lem:trace-compact-discrete-correction}
and put $H=K-C$. Then $VH=H$ and
$[H,a]=\delta(a)$. Discrete homogeneity gives
\[
 \mu_{e^{nh}t}(H)=e^{-nh/p}\mu_t(H)\qquad(n\in\mathbb Z).
\]
For $t=e^{nh}u$ with $1\le u<e^h$,
\[
 t^{1/p}\mu_t(H)=u^{1/p}\mu_u(H)
                    \le e^{h/p}\mu_1(H)<\infty.
\]
Thus $H\in L_{p,\infty}$.
\end{proof}

\subsection{Completion of the proof}
\begin{proof}[Proof of Theorem~\ref{thm:haagerup-innerness}]
The derivation $\delta$ is continuous by
\cite[Theorem~3.1]{BerChilinLevitina2015}. For $1<p<\infty$,
innerness follows from Johnson's theorem for reflexive bimodules
\cite[Theorem~3.4]{Johnson1972}. For $p=1$, apply
\cite[Corollary~C]{BaderGelanderMonod2012} to $L_1^H(M)=M_*$.
Assume henceforth that $0<p<1$.

After unitization, we may assume that $1_M\in A$.
Let $(\mathcal R,\tau,\theta)$ be a continuous core of $M$.
Boundedness of $\delta$ and \eqref{eq:homogeneous-distribution} give
\[
 \sup_{u\in\mathcal U(A)}
 \tau\bigl(\operatorname{arsinh}(|\delta(u)|/2)^2\bigr)<\infty.
\]
Lemma~\ref{lem:measurable-implementer}, applied in $\mathcal R$
with exponent $2$, yields $K\in S_0(\mathcal R,\tau)$ such that
$\delta(a)=[K,a]$ for every $a\in A$.

Fix $h>0$. Corollary~\ref{cor:trace-compact-discrete-implementer}
yields an implementer $H\in L_{p,\infty}(\mathcal R)$ with
$\theta_h(H)=e^{-h/p}H$. Put
\[
 Q=\mathcal R^{\theta_h},\qquad
 D_h=\{x\in L_{p,\infty}(\mathcal R):
                   \theta_h(x)=e^{-h/p}x\}.
\]
Let $\mathcal S$ be the von Neumann algebra of essentially bounded,
weakly measurable $\mathcal R$-valued fields satisfying
$F(s+h)=\theta_h(F(s))$ almost everywhere. Define
\begin{equation}\label{eq:haagerup-suspension}
 \widetilde\tau(F)=\int_0^h e^s\tau(F(s))\,ds,
 \qquad(\gamma_tF)(s)=F(s+t).
\end{equation}
The formula for $\widetilde\tau$ defines a faithful normal semifinite
trace on positive fields, with
$\widetilde\tau\circ\gamma_t=e^{-t}\widetilde\tau$.
The fixed algebra $\mathcal S^\gamma$ is $Q$, represented by constant
fields. By Connes--Takesaki reconstruction
\cite[Theorem~8.2]{TakesakiNotes}, $(\mathcal S,\widetilde\tau,\gamma)$
is a continuous core of $Q$.
The map
\[
 Jx(s)=e^{-s/p}x
\]
is a $Q$-bimodule map from $D_h$ into $L_p^H(Q)$, and
\begin{equation}\label{eq:haagerup-J-norm}
 \|Jx\|_p^p=\int_0^h e^s
              \tau(1_{(e^{s/p},\infty)}(|x|))\,ds.
\end{equation}
Discrete homogeneity and monotonicity of the distribution give
\begin{equation}\label{eq:haagerup-J-bounds}
 (1-e^{-h})\|x\|_{p,\infty}^p
       \le\|Jx\|_p^p\le h\|x\|_{p,\infty}^p.
\end{equation}
To prove surjectivity, let $y\in L_p^H(Q)$. The field $e^{s/p}y(s)$
is translation invariant, so its bounded transform is constant.
Hence $y(s)=e^{-s/p}x$ for an affiliated operator $x$. The relation
$y(s+h)=\theta_h(y(s))$ gives $\theta_h(x)=e^{-h/p}x$.
Moreover,
\[
 d_y(u)\ge(e^h-1)\tau(1_{(ue^{h/p},\infty)}(|x|)),
\]
where $d_y$ is computed with respect to $\widetilde\tau$.
Since $y$ is measurable, $x$ is measurable.
Equation~\eqref{eq:haagerup-J-bounds} then gives $x\in D_h$, so $Jx=y$.

The operators $V_tx=e^{t/p}\theta_t(x)$ define an $h$-periodic
action on $D_h$. Under $J$, the action $(V_t)$ agrees with the canonical
Haagerup extension of the circle action $\alpha_t=\theta_t|_Q$.
Indeed, define
\[
 (\widetilde\alpha_tF)(s)=\theta_t(F(s-t)).
\]
The automorphism $\widetilde\alpha_t$ preserves $\widetilde\tau$, commutes with $\gamma$,
restricts to $\alpha_t$ on $Q$, and sends $Jx$ to $J(V_tx)$.
The trace pairing with $Q$ identifies the action on $L_1^H(Q)$
with the predual action. Functional calculus identifies the action
on $L_p^H(Q)$ with the canonical extension. Norm continuity on the
predual and continuity of the Mazur maps \cite{Ricard2018} imply
strong continuity on $L_p^H(Q)$.

Thus $b_t=J(H-V_tH)$ is a continuous circle cocycle. Since $A$ is
fixed by $\theta$ and $[H,a]=\delta(a)$ is homogeneous,
$b_t$ commutes with $A$. Theorem~\ref{thm:compact-cocycles}
gives $C\in D_h$ commuting with $A$ such that
\[
 H-V_tH=C-V_tC\qquad(t\in\mathbb R).
\]
Set $k=H-C$. Then $k$ is measurable and
\[
 \theta_t(k)=e^{-t/p}k\qquad(t\in\mathbb R),
\]
so $k\in L_p^H(M)$. Since $[C,a]=0$ for every $a\in A$,
\[
 \delta(a)=[H,a]=[k,a]\qquad(a\in A).
\]
\end{proof}

% ===== END haagerup.tex =====
% ===== BEGIN necessity.tex =====
\section{A quasi-Banach symmetric space with the Levi property admitting outer derivations}

For symmetric Banach spaces contained in $S_0$, the Levi property
characterizes universal innerness \cite[Corollary~7]{HuangSukochev2023}.
For symmetric quasi-Banach spaces the Levi property remains
necessary, but is not sufficient. The space constructed in
Theorem~\ref{thm:levi-not-sufficient} has the Fatou property
and hence the Levi property.

\subsection{Necessity}

The following argument extends the construction in
\cite[Section 5]{HuangSukochev2023}.

\begin{theorem}\label{thm:quasi-levi-necessary}
Let $E=E(0,\infty)$ be a symmetric quasi-Banach function space.
If every bounded derivation $\A\to E(\M,\tau)$ is inner for every
semifinite $(\M,\tau)$ and every $C^*$-subalgebra $\A\subset\M$,
then $E$ has the Levi property.
\end{theorem}

\begin{proof}
Suppose that $0\leq f_i\uparrow f$ and
$\sup_i\|f_i\|_E\leq B$, but $f\notin E$.
Normality of integration gives
$\mu_s(f)=\sup_i\mu_s(f_i)\leq B/\|1_{(0,s)}\|_E$ for $s>0$;
in particular $f\in S(0,\infty)$.
Put
\[
 I_j=[2^j,2^{j+1}),\qquad
 a_j=\mu_{2^{j+1}}(f),\qquad
 d=\sum_{j\in\mathbb Z}a_j1_{I_j}.
\]
Then $d\leq\mu(f)\leq D_2d$, where $D_2h(t)=h(t/2)$.
Since dilations are bounded on $E$, we have $d\notin E$.
For each finite $F\subset\mathbb Z$, directedness gives an index
$i$ such that $\mu_{2^{j+1}}(f_i)\geq a_j/2$ whenever
$j\in F$ and $a_j>0$. Hence
\[
             \left\|\sum_{j\in F}a_j1_{I_j}\right\|_E\leq2B.
\]

Take
\[
 \M=\prod_{j\in\mathbb Z}M_2,\qquad
 \tau=\sum_{j\in\mathbb Z}2^{j-1}\operatorname{Tr}_2,\qquad
 \A=c_0(\mathbb Z;M_2),
 \qquad z_j=\operatorname{diag}(a_j,-a_j).
\]
Thus $\mu(z)=d$ and $z\notin E(\M)$, whereas all finite-block
truncations $z_F$ have $E(\M)$ quasi-norm at most $2B$.
For $F_n=\{-n,\ldots,n\}$ and $n>m$,
\[
 \|[z_{F_n},x]-[z_{F_m},x]\|_{E(\M)}
 \leq C_EB\sup_{j\notin F_m}\|x_j\|\longrightarrow0
 \qquad(x=(x_j)\in\A).
\]
Completeness of $E(\M)$ and convergence on each fixed matrix block
therefore give a bounded derivation $\delta(x)=[z,x]\in E(\M)$.

If $k\in E(\M)$ implemented $\delta$, then $k-z$ would commute
with every finitely supported matrix block, so
$k_j=z_j+b_j1_2$ for scalars $b_j$. At least one singular value
of $k_j$ is at least $a_j$, since
$\max\{|a_j+b_j|,|-a_j+b_j|\}\geq a_j$.
Consequently $\mu_t(k)\geq d(2t)$. Symmetry and boundedness of
$D_2$ would imply $d\in E$, a contradiction.
\end{proof}
% ===== END necessity.tex =====
% ===== BEGIN counterexample.tex =====
\subsection{A counterexample}
\label{sec:graph-counterexample}

\begin{theorem}\label{thm:levi-not-sufficient}
There exist a symmetric quasi-Banach function space
$E\subset L_\infty(0,\infty)\cap S_0(0,\infty)$ with the Fatou
property, a semifinite atomic von Neumann algebra $\mathcal M$,
and a unital commutative von Neumann subalgebra
$\mathcal A\subset\mathcal M$ admitting a bounded outer derivation
$\delta:\mathcal A\to E(\mathcal M)$.
The quasi-norm satisfies
$\|f+g\|_E^{1/2}\leq\|f\|_E^{1/2}+\|g\|_E^{1/2}$, and
$\delta=\operatorname{ad}_T$ for some bounded $\tau$-compact $T$.
\end{theorem}

Let $G$ be the disjoint union of complete graphs $G_n$ on
$2^{8n}+1$ vertices. Enumerate the edges $e_k$ of $G$ graph by graph,
and put $b_k=n$ when $e_k\in G_n$. Choose $a_k,w_k>0$ so that
\begin{equation}\label{eq:graph-scales}
 a_1=1,\qquad a_{k+1}\leq\frac{a_k}{16b_k},\qquad
 w_k\geq1,\qquad a_kw_k\geq16b_k\sum_{l<k}a_lw_l.
\end{equation}
Set $W_k=\sum_{l\leq k}w_l$, $I_k=(W_{k-1},W_k)$, and
\[
 F=\sum_k a_k1_{I_k},\qquad
 h_n=\sum_{e_k\in G_n}a_k1_{I_k}.
\]
For a vertex set $C\subset V(G)$, write
$g_C=\sum_{e_k\in\partial C}a_k1_{I_k}$, where $\partial C$
consists of edges with exactly one endpoint in $C$.
Thus $0\leq g_C\leq F\in L_\infty\cap S_0$.

Let $U_0$ consist of functions satisfying
\begin{equation}\label{eq:cut-hull}
 |f|\leq\sum_i c_i(g_{C_i}\circ\sigma_i),\qquad
 c_i\geq0,\qquad \sum_i\sqrt{c_i}\leq1,
\end{equation}
with finite sums and measure-preserving automorphisms $\sigma_i$.
Let $U$ be the closure of $U_0$ for global convergence in measure,
and equip $E=\bigcup_{r>0}rU$ with the gauge of $U$.

\begin{lemma}\label{lem:hull-properties}
The space $E$ is complete and symmetric, has the Fatou property,
satisfies the $1/2$-triangle inequality, and obeys
$E\subset L_\infty\cap S_0$ and $\|g_C\|_E\leq1$.
\end{lemma}

\begin{proof}
For $f\in RU_0$, a representation in \eqref{eq:cut-hull} has
$\sum_i c_i\leq R$. Hence $\|f\|_\infty\leq R$.
The contribution of the levels $k\leq K$ in \eqref{eq:cut-hull}
has total integral at most $RS_K$, where $S_K=\sum_{k\leq K}a_kw_k$.
The contribution of the levels $k>K$ is bounded by $Ra_{K+1}$.
Therefore, if $Ra_{K+1}<\varepsilon/2$, then
\begin{equation}\label{eq:hull-distribution}
 m\{|f|>\varepsilon\}\leq2RS_K/\varepsilon.
\end{equation}
The bound $\|f\|_\infty\leq R$ and \eqref{eq:hull-distribution}
extend to $RU$ by taking limits in measure
and then letting the threshold increase to $\varepsilon$.
Thus $E\subset L_\infty\cap S_0$ and
\begin{equation}\label{eq:hull-embedding}
                         \|f\|_\infty\leq\|f\|_E.
\end{equation}

The set $U$ is solid, balanced, and invariant under
measure-preserving automorphisms. Solidity follows by replacing
approximants $u_j\to u$ with the prescribed phase and modulus
$\min(|u_j|,|f|)$ whenever $|f|\leq|u|$.
Concatenation of representations, followed by closure, gives
\[
              \|f+g\|_E^{1/2}
              \leq\|f\|_E^{1/2}+\|g\|_E^{1/2}.
\]
To check symmetry, let $\mu(f)\leq\mu(g)$ with $g\in RU$.
Approximate $|f|$ uniformly from below by finite-valued functions
$h=\sum_{i=1}^m t_i1_{A_i}$ of finite-measure support, where
$t_1>\cdots>t_m>0$.
Since $\sum_{i\leq j}m(A_i)\leq m\{|g|\geq t_j\}$, one can
choose disjoint $B_i\subset\{|g|\geq t_i\}$ with
$m(B_i)=m(A_i)$, successively. An automorphism maps each $A_i$
onto $B_i$, so $h\in RU$ by solidity and invariance.
Closure gives $f\in RU$.
Also, finitely many rearrangements of a nonzero generator dominate
a multiple of any finite-measure indicator.

Radial continuity and closure show that $U$ is the closed unit
ball for $\norm{\cdot}_E$. An $E$-Cauchy sequence converges uniformly by
\eqref{eq:hull-embedding}; closure of each $\varepsilon U$ then
gives convergence in $E$.
Finally, if $0\leq f_j\uparrow f$ with $\|f_j\|_E\leq R$, the
bounds $\|f_j\|_\infty\leq R$ and \eqref{eq:hull-distribution}
give $f\in L_\infty\cap S_0$.
Since $\{f-f_j>\varepsilon\}\subset\{f>\varepsilon\}$ decreases
to the empty set and has finite measure, $f_j\to f$ globally
in measure. Thus $f\in RU$ and
$\|f\|_E=\sup_j\|f_j\|_E$.
Increasing nets reduce to sequences by the countable-supremum
property of Lebesgue measure. Each $g_C$ belongs to $U_0$.
\end{proof}

\begin{lemma}\label{lem:edge-lower-bound}
For every $n\geq1$,
\begin{equation}\label{eq:uncut-large}
                            \|h_n\|_E>n.
\end{equation}
In particular, $F\notin E$.
\end{lemma}

\begin{proof}
If $h_n\in nU$, choose $f\in nU_0$ such that
\[
 m\{t\in I_k:|f(t)|<3a_k/4\}<w_k/4
                         \qquad(e_k\in G_n),
\]
and write $|f|\leq\sum_i c_i(g_{C_i}\circ\sigma_i)$ with
$\sum_i\sqrt{c_i}\leq\sqrt n$.
Fix $e_k\in G_n$. Contributions from levels $l<k$ have total
integral at most $n\sum_{l<k}a_lw_l\leq a_kw_k/16$, and so
exceed $a_k/4$ on a set of measure at most $w_k/4$.
Contributions from levels $l>k$ are bounded pointwise by $na_{k+1}\leq a_k/16$.
The $k$th level contributes at most $a_k\gamma_k$, where
$\gamma_k=\sum_{i:e_k\in\partial C_i}c_i$.
On a nonnull subset of $I_k$ we therefore have
$3a_k/4\leq a_k/4+a_k\gamma_k+a_k/16$, and hence
\begin{equation}\label{eq:cut-coverage}
                              \gamma_k\geq7/16>1/4.
\end{equation}

Arrange the $c_i$ decreasingly and append zeros. Then
$c_i\leq n/i^2$, so $\sum_{i>8n}c_i\leq1/8$.
The first $8n$ cuts give only $2^{8n}$ vertex membership patterns.
Two vertices of $G_n$ have identical membership patterns.
The edge joining the two vertices crosses none of the cuts
$C_1,\ldots,C_{8n}$ and therefore has $\gamma_k\leq1/8$,
contradicting \eqref{eq:cut-coverage}.
Since $h_n\leq F$, we also have $F\notin E$.
\end{proof}

\begin{proof}[Proof of Theorem~\ref{thm:levi-not-sufficient}]
Put
\[
 \mathcal M=\prod_kM_2,\qquad
 \tau=\sum_kw_k\operatorname{Tr}_2,\qquad T_k=a_ke_{12}.
\]
Then $T$ is bounded and $\tau$-compact, $\mu(T)=F$, and
$T\notin E(\mathcal M)$.
Orient $e_k=(v_k,z_k)$ and represent $\ell_\infty(V(G))$ by
$\pi(a)_k=\operatorname{diag}(a(v_k),a(z_k))$.
The representation $\pi$ is faithful, normal, and unital. The range
$\mathcal A=\pi(\ell_\infty(V(G)))$ is a commutative von Neumann algebra.

For $\|a\|_\infty\leq1$, binary expansions of $\Re a$ and
$\Im a$ give vertex cuts $C_r^{\mathrm R},C_r^{\mathrm I}$
such that, on every edge $(v,z)$,
\[
 |a(v)-a(z)|\leq\sum_{r\geq1}2^{1-r}
 \big(1_{\partial C_r^{\mathrm R}}(v,z)
       +1_{\partial C_r^{\mathrm I}}(v,z)\big).
\]
Put $f_a=\sum_k a_k|a(v_k)-a(z_k)|1_{I_k}$.
The series $\sum_{r\geq1}2^{1-r}(g_{C_r^{\mathrm R}}+
g_{C_r^{\mathrm I}})$ converges in $E$ and dominates $f_a$.
Solidity and the $1/2$-triangle inequality give
\[
 \|f_a\|_E
 \leq\left(2\sum_{r\geq1}2^{(1-r)/2}\right)^2<64.
\]
The function $f_a$ is equimeasurable with $|[T,\pi(a)]|$.
Hence $\delta=\operatorname{ad}_T:\mathcal A\to E(\mathcal M)$
is bounded.

If $K\in E(\mathcal M)$ implemented $\delta$, then $K-T$ would
commute with $\mathcal A$. The two endpoint values of any edge
can be chosen independently, so $K_k-T_k$ would be diagonal.
With $P=(e_{11})_k$ and $Q=(e_{22})_k$, diagonality of
$K_k-T_k$ implies $PKQ=T$. The ideal property would then give
$T\in E(\mathcal M)$, a contradiction.
\end{proof}

\begin{remark}
The space $E$ is not $r$-convex for any $r>0$.
Indeed, averaging over all cuts of $G_n$ gives
$\big(\operatorname{Ave}_C g_C^r\big)^{1/r}=2^{-1/r}h_n$,
where every $\|g_C\|_E\leq1$.
An $r$-convexity inequality would contradict
\eqref{eq:uncut-large}. Thus $E$ is not $L$-convex
\cite[Theorem 2.2]{Kalton1984}.
\end{remark}

\section*{AI Declaration}
The authors used ChatGPT 6.2 Astra to assist with the
discussion and revision of mathematical arguments and
to improve the  language  of the manuscript.  All incorporated
suggestions were critically reviewed, and the mathematical
content was independently verified by the authors, who
take full responsibility for the final manuscript.

\end{document}